\documentclass[11pt, a4paper, reqno]{amsart}
\usepackage{enumitem}
\ifdefined\pdfglyphtounicode
  \IfFileExists{glyphtounicode-cmex.tex}{\input{glyphtounicode-cmex.tex}}{}
\fi
\usepackage{amsthm,amsmath,amssymb}

\usepackage{mathrsfs}

\numberwithin{equation}{section}
\newcommand{\IR}{\mathbb{R}}

\newtheorem{theorem}{Theorem}[section]

\theoremstyle{plain}
\newtheorem{proposition}[theorem]{Proposition}
\newtheorem{lemma}[theorem]{Lemma}
\newtheorem{corollary}[theorem]{Corollary}
\newtheorem{remark}[theorem]{Remark}
\def\eps{\varepsilon}

\def\be{\begin{equation}}
	\def\ee{\end{equation}}

\def\eps{\varepsilon}

\DeclareMathOperator{\diam}{diam}
\DeclareMathOperator{\Ric}{Ric}
\DeclareMathOperator{\Rm}{Rm}

\DeclareMathOperator{\vol}{Vol}

\numberwithin{equation}{section}

\usepackage[unicode,hidelinks,bookmarksnumbered=true]{hyperref}
\hypersetup{
  pdftitle={On the classification of four-dimensional kappa-solutions to the Ricci flow},
  pdfauthor={Wen-Qi Li, Yuanyuan Qu, Xingyu Song, and Ling Wu},
  pdfsubject={Preliminary manuscript}
}
\begin{document}

\newtheorem*{conj}{Conjecture}
\newcommand{\Z}{\mathbb Z}
\newcommand{\F}{\mathbb F_2}
\newcommand{\cL}{\mathcal L}
\newcommand{\cB}{\mathcal B}
\newcommand{\cA}{\mathcal A}
\newcommand{\dd}{\mathrm d}
\newcommand{\tr}{\operatorname{tr}}
\newcommand{\SO}{\mathrm{SO}}
\newcommand{\diver}{\operatorname{div}}
\newcommand{\id}{\mathrm{id}}
\newcommand{\sph}{g_{\mathbb S^2}}
\newcommand{\bs}{\bar g}
\newcommand{\cyl}{\IR^2\times S^2}
\newcommand{\Cp}{\mathbb{CP}^2}
\newcommand{\ip}[2]{\langle #1,#2\rangle}
\newcommand{\hatN}{\widehat N}
\newcommand{\II}{\mathrm{II}}
\newcommand{\Proj}{\mathsf P}

\newcommand{\Sesum}{Šešum}
\newcommand{\arxiv}[1]{\href{https://arxiv.org/abs/#1}{arXiv:#1}}

\title[Four-dimensional $\kappa$-solutions to the Ricci flow]{On the classification of four-dimensional\\
$\kappa$-solutions to the Ricci flow}

\author{Wen-Qi Li}
\address{W.-Q. Li, School of Mathematical Sciences, Key Laboratory of MEA (Ministry of Education), Shanghai Key Laboratory of PMMP, East China Normal University, Shanghai 200241, China}
\email{\href{mailto:51255500054@stu.ecnu.edu.cn}{51255500054@stu.ecnu.edu.cn}}

\author{Yuanyuan Qu}
\address{Y.Y. Qu, School of Mathematical Sciences, Shanghai Key Laboratory of Pure Mathematics and Mathematical Practice, East China Normal University, Shanghai 200241, China}
\email{\href{mailto:51285500012@stu.ecnu.edu.cn}{51285500012@stu.ecnu.edu.cn}}

\author[Xingyu Song]{Xingyu Song$^{*}$}
\address{X.Y. Song, School of Mathematical Sciences, Key Laboratory of MEA (Ministry of Education), Shanghai Key Laboratory of PMMP, East China Normal University, Shanghai 200241, China}
\email{\href{mailto:xysong@math.ecnu.edu.cn}{xysong@math.ecnu.edu.cn}}

\author{Ling Wu}
\address{L. Wu, School of Mathematics and Statistics, Yancheng Teachers University, 50 Kaifang Avenue, Yancheng 224002, China}
\email{\href{mailto:18428000623@163.com}{18428000623@163.com}}

\thanks{$^{*}$Xingyu Song is the corresponding author (\href{mailto:xysong@math.ecnu.edu.cn}{\texttt{xysong@math.ecnu.edu.cn}}).}

\begin{abstract}
In this paper, we classify four-dimensional $\kappa$-solutions to the Ricci flow. For solutions whose tangent flow at $-\infty$ is the round shrinking cylinder $\IR^2\times S^2$, we show that the underlying manifold is compact if and only if the quadratic mode has rank two. In this case the asymptotic invariant of Bamler and Lai determines the flow up to a fixed diffeomorphism and a time translation. The uniqueness proof combines a deformation of the metrics away from the central cylinder with a weighted estimate for the Lichnerowicz heat equation. If the quadratic mode has rank one, we obtain a nonconstant solution of the heat equation whose Hessian is a constant multiple of the Ricci tensor. The flow then splits off a line or is a steady gradient Ricci soliton. For every noncompact solution with this backward tangent flow, the Tits cone of each time slice is a ray or splits off a line.
\end{abstract}
\maketitle

\section{Introduction}\label{sec:1}

Perelman introduced $\kappa$-solutions as models  for the high-curvature regions of Ricci flow.  This paper classifies such solutions in dimension four.

Let $(M^n,g(t))$, $-\infty<t\leq0$, be a complete ancient solution of the Ricci flow
\[
  \frac{\partial g}{\partial t}=-2\Ric
\]
on a connected manifold $M$. A flow of this kind is a \emph{$\kappa$-solution}
if it has nonnegative curvature operator, positive scalar curvature and
bounded curvature on each compact time interval, and is
$\kappa$-noncollapsed on all scales (see \cite{Per}).
Consider a Ricci flow on a closed three-manifold
developing a finite-time singularity. Rescaling about points
where the scalar curvature tends to infinity gives arbitrarily
long backward time intervals. In a smooth blow-up limit, the
Hamilton--Ivey pinching estimate \cite{HamSing,Ivey} gives
nonnegative curvature operator and Perelman's noncollapsing
theorem gives $\kappa$-noncollapsing at all scales. By
Perelman's canonical neighborhood theorem \cite[Theorem~12.1]{Per},
the flow near a point of sufficiently large curvature is close,
at the curvature scale, to a region in a $\kappa$-solution. This
local description allows one to identify the necks used in
surgery \cite{PerS}. For detailed accounts, see
\cite{CaoZhu,KL,MT,MTGeo}.

In dimension three, Brendle \cite{Br} classified the noncompact
solutions. Brendle, Daskalopoulos and \Sesum{} \cite{BDS} classified
the compact ones. Up to scaling, time translation and finite
quotients, the models are the round cylinder $\IR\times S^2$,
the Bryant soliton $\mathrm{Bry}^3$, the shrinking sphere $S^3$,
and Perelman's ancient oval $\mathcal O^3$ \cite[Example~1.4]{PerS}.
Precise asymptotics for Perelman's oval and for symmetric ovals
in higher dimensions were obtained by Angenent, Brendle,
Daskalopoulos and \Sesum{} \cite{ABDS} and by Daskalopoulos,
Du, \Sesum{} and Zhao \cite{DDSZ}, respectively.

Already in dimension three, the Bryant soliton and $\mathcal O^3$
have the same asymptotic shrinking soliton $\IR\times S^2$.
For $\mathcal O^3$, see \cite[Proposition~2.1]{BDS}. Their
products with a line both have backward tangent flow $\cyl$.
In dimension four this cylinder also arises without a line factor.

Lai \cite{Lai} constructed a one-parameter family of
$\kappa$-noncollapsed steady gradient solitons with positive
curvature operator, whose backward limit is $\cyl$
\cite[Theorem~5.2 and Corollary~5.4]{CMZSteady}. On the compact
side, Haslhofer \cite[Theorem~1.2]{H} obtained a one-parameter
family of ancient ovals on $S^4$ by taking limits of Ricci flows
starting from ellipsoids elongated in two directions. Every member
of his family has $\cyl$ as its backward tangent flow. Buttsworth
had earlier constructed an $\SO(2)\times\SO(3)$-symmetric ancient
oval on $S^4$ \cite{But}.

The analogous classification problem for mean curvature flow
provides a useful comparison. Hoffman, Ilmanen, Mart\'in and White
\cite{HIMW} constructed a family of translators in $\mathbb R^4$,
and Du and Haslhofer \cite{DHovals} obtained a family of ancient
ovals. Both families have backward tangent flow $\IR^2\times S^1$.
For ancient noncollapsed flows with this limit, Du and Haslhofer \cite{DHshape} showed
that full rank of the leading quadratic term implies compactness.
B.~Choi, Daskalopoulos, Du, Haslhofer and \Sesum{} \cite{CDDHS}
classified the bubble-sheet ovals. K.~Choi and Haslhofer
\cite{CHMCF} subsequently completed the classification of ancient
noncollapsed flows in $\mathbb R^4$. See also \cite{BLmcf} for
the higher-dimensional theory.

Motivated by the examples and the earlier results for mean
curvature flow, Haslhofer \cite[Conjecture~1.3]{H}
proposed a classification of all four-dimensional $\kappa$-solutions.
We prove his conjecture in the following form, with the product
case amended in view of \cite{LR}. As in Theorem~\ref{classification}
below, time translations and restrictions of the time interval
are allowed.

\begin{conj}[Haslhofer \cite{H}, with the product case amended]
Up to parabolic scaling and finite quotients, every
four-dimensional $\kappa$-solution is one of the following:
\begin{enumerate}[label=(\roman*)]
\item The shrinking solitons on $S^4$, $\Cp$, $\IR\times S^3$,
  and $\cyl$, or a product of two shrinking round $2$-spheres,
  possibly with different extinction times.
\item The four-dimensional Bryant soliton, the product of the
  three-dimensional Bryant soliton with a line, or one of
  Lai's steady solitons \cite{Lai}.
\item Perelman's four-dimensional ancient oval, the product of
  Perelman's three-dimensional ancient oval with a line,
  Buttsworth's $\mathrm O(2)\times\mathrm O(3)$-symmetric ancient
  oval \cite{But}, or one of Haslhofer's ancient ovals \cite{H}.
\end{enumerate}
\end{conj}

We call a flow Type~I if $(-t)\sup_M|\Rm_{g(t)}|$ is bounded
as $t\to-\infty$, and Type~II otherwise. The Type~I classification
is due to Li \cite{Li} and Lynch--Royo Abrego \cite{LR}. It
includes the product flow
\begin{equation}\label{introproduct}
  g(t)=(a-2t)g_1\oplus(b-2t)g_2,\qquad t\leq0,
\end{equation}
where $g_1,g_2$ are the metrics of constant sectional curvature $1$
on the two spheres and $a,b>0$. This is a Type~I $\kappa$-solution,
and it is a shrinking soliton if and only if $a=b$
(Proposition~\ref{product}). Allowing the two sphere factors to
have different extinction times is therefore necessary.

To see which cases remain, we pass to the universal cover and
consider Perelman's asymptotic shrinker \cite[Section~11.2]{Per}.
It agrees with the backward tangent flow along the same sequence
of scales \cite{CMZ}. A compact shrinker gives Type~I
(Section~\ref{sec:shrinker}). Otherwise the shrinker is, up to a
finite quotient, $\IR\times S^3$ or $\cyl$ \cite[Corollary~3.1]{LNW}. For
uniqueness of cylindrical tangent flows at $-\infty$ see
\cite{FL,BL}, and at Type~I singularities see \cite{ColMin}.

The two cylinders differ in their isotropic curvature, a key
quantity in four-dimensional Ricci flow with surgery
\cite{HamPIC,CZPIC}. For a $\kappa$-solution with asymptotic shrinker
$\IR\times S^3$, Hebbar \cite[Theorem~1.2]{He} proved that the
isotropic curvature is bounded below by a fixed positive multiple of
the scalar curvature on all sufficiently early time slices.
We derive this estimate in Section~\ref{sec:oneaxis} using the
compactness theorem of Li and Zhang \cite{LZ}. The classifications
of Brendle and Naff \cite{BN} and of Brendle, Daskalopoulos,
Naff and \Sesum{} \cite{BDNS} then leave the round shrinking
cylinder, the four-dimensional Bryant soliton and Perelman's
ancient oval.

Our main focus is the bubble-sheet case, with backward cylinder
$\cyl$. Here the isotropic curvature vanishes on any orthonormal
frame whose first two vectors span the Euclidean factor, so the
preceding estimate cannot hold. As the examples above show, the
backward cylinder alone determines neither compactness nor the
existence of a line factor. We need a finer invariant.

For a $\kappa$-solution $\mathcal M$ with this backward cylinder,
Bamler and Lai \cite[Theorem~1.5]{BL} introduced the invariant
\[
  Q(\mathcal M)=(q_1,q_2),\qquad 0\leq q_1\leq q_2.
\]
It is unchanged by time translation, and under the parabolic
rescaling $g(t)\mapsto a^2g(a^{-2}t)$ for $a>0$ it becomes $aQ$.
If $Q=0$, the solution is either $\cyl$ or a rescaling of
$\IR\times\mathrm{Bry}^3$ \cite[Theorems~1.4 and~1.5]{BL}.
Otherwise the quadratic mode dominates, with rank one when
$q_1=0<q_2$ and rank two when $0<q_1\leq q_2$. Every nonzero pair
is realized by a model $\kappa$-solution, namely a line times a
rescaled $\mathcal O^3$ in rank one and an ancient oval on $S^4$
in rank two \cite[Theorem~1.7]{BL}.

Let $g_S$ denote the round metric of sectional curvature $1/2$
on $S^2$ and put $L=\log(-t)$. For $Q\ne0$, in suitable axial
coordinates the first correction to the rescaled spherical metric
is $-(4L)^{-1}\sum_{q_i>0}(x_i^2-2)g_S$ on compact subsets
(Section~\ref{sect:gauge}). Thus the leading term records the
rank. The values of the positive entries of $Q$ enter only at
higher order.

Differential inequalities of Merle--Zaag type \cite{MZ} distinguish
between dominant unstable and neutral modes \cite{ABDS,DHshape}.
To obtain higher-order asymptotics, Bamler and Lai \cite{BLodi,BL}
use the PDE--ODI principle. Spectral projections involve the whole
cylinder, whereas the cylindrical coordinates cover only an expanding
region. Cutting off the perturbation introduces an error near the
boundary. Including a Gaussian bound for this error in the norm
of the spectral remainder gives a closed system of ordinary
differential inequalities for finitely many coefficients and the
size of the remainder. In harmonic map heat flow coordinates,
these inequalities yield the asymptotics of the quadratic
coefficients from which $Q$ is defined.

The question is therefore whether rank already determines
compactness, and whether equality of $Q$ determines the flow.

We begin with the large-scale geometry of noncompact solutions.
The \emph{Tits cone} of a time slice $(M,g(t))$ is the pointed
Gromov--Hausdorff limit of $(M,r^{-2}g(t),p)$ as $r\to\infty$,
with $p$ and $t$ fixed. For example, the Tits cones of $\cyl$
and $\IR\times\mathcal O^3$ are $\IR^2$ and $\IR$, respectively.
Motivated by the exclusion of wedge blowdowns in mean curvature
flow \cite{CHHWing}, Haslhofer \cite{H} asked whether the Tits
cone must be a ray or split off a line. For $Q\ne0$ we obtain
a more precise conclusion.

\begin{theorem}\label{maincone}
Let $(M^4,g(t))$ be a noncompact $\kappa$-solution whose tangent
flow at $-\infty$ is $\cyl$. Then the Tits cone of each time
slice is a ray or splits off a line. Moreover, if $Q\ne0$,
then the Tits cone is either a ray or a line. In the latter
case, $(M,g(t))$ splits off a line for each $t$.
\end{theorem}

For $Q\ne0$, let $\Proj$ project onto the axes corresponding to
the positive entries of $Q$. Under backward rescaling, rays from
the center subconverge to an axial ray with unit direction $v$.
Second variation and the cylindrical expansion give $\Proj v=0$
(Lemma~\ref{rays}). This rules out full rank in a noncompact
solution and leaves at most two opposite directions.

To study the Tits cone, we take the spatial limit first. Distances change by a bounded
amount on each fixed time interval, so all slices have the same
cone. By Toponogov comparison, three distinct directions in the
cone would give three rays uniformly separated at radius one in
each backward rescaling. Their limits would give three distinct
unit vectors in $\ker\Proj$, a contradiction. Two directions give
a line in the cone and, by the same comparison, in the original
slice. For $Q=0$, the line factor obtained in Section~\ref{sec:null}
persists under spatial rescaling.

We next ask whether a solution of rank one can be compact.

\begin{theorem}\label{rank}
Let $(M^4,g(t))$ be a $\kappa$-solution whose tangent flow at
$-\infty$ is $\cyl$, with $Q=(0,q)$ for some $q>0$. Then there exist
$t_*<0$, a nonconstant function $u$ on $M\times(-\infty,t_*]$,
and a constant $c$ such that
\begin{equation}\label{introheat}
  \frac{\partial u}{\partial t}=\Delta u,\qquad
  \nabla^2u=c\Ric,\qquad |\nabla u|^2+c^2R=1.
\end{equation}
In particular, $M$ is noncompact. If $c=0$, the flow splits off
a line. If $c\ne0$, it is a steady gradient Ricci soliton.
\end{theorem}

Choose the $x_1$-axis in the kernel of the quadratic form.
On the central cylinder with the rescaled metric, $\dd x_1$ is
a parallel unit covector up to an error of order $L^{-J}$ for
any prescribed $J$ (Appendix~\ref{app:comparison}).
Let $u_T$ solve the heat equation starting from a cutoff of
$\sqrt T x_1$ at time $-T$. Both $\nabla^2u_T$ and $\Ric$ solve
the Lichnerowicz heat equation. After rescaling the Hessian by
$(-t)^{-1/2}$, the only growing mode on the cylinder is $g_S$. We choose $c_T$
to cancel the $g_S$-moment of $\nabla^2u_T-c_T\Ric$ at $t_*$.
A weighted $L^1$ estimate then shows that this difference tends
to zero locally. Passing to a subsequence after subtracting
constants gives a limit $u$ with $\nabla^2u=c\Ric$. To rule out
a constant limit, we estimate $\nabla u_T$ and $\dd u_T$ at the
same point $p$. The resulting upper and lower bounds give
$|\nabla u|(p,-s)\to1$ as $s\to\infty$, which fixes the
normalization in \eqref{introheat}.

If $c=0$, then $\nabla u$ is a parallel unit vector field, giving
a line splitting. If $c\ne0$, the function $u/c$ is a steady
soliton potential. On a compact slice, integrating $\Delta u=cR$
would force $c=0$, after which $u$ would be harmonic of unit
gradient, a contradiction. Together with Lemma~\ref{rays}
and the case $Q=0$ in Section~\ref{sec:null}, this proves the
compactness criterion below.

\begin{corollary}\label{compactness}
For a $\kappa$-solution $(M^4,g(t))$ with tangent flow $\cyl$
at $-\infty$ and $Q=(q_1,q_2)$, the manifold $M$ is simply
connected. It is compact if and only if $q_1>0$.
\end{corollary}

Section~\ref{sec:7} gives a covering argument for simple connectivity
(see also \cite[Corollary~1.3]{Ba}). A second variation argument
at the boundary of a central cylinder proves compactness in full
rank and gives the diameter bound needed below.

If a line splits off in rank one, the other factor must be
compact. Otherwise the Tits cone would contain a Euclidean
half-plane, contrary to Theorem~\ref{maincone}. The backward
cylinder then forces $\IR\times\mathcal O^3$ by the three-dimensional
classification. In the irreducible case the curvature operator is
positive (Appendix~\ref{sec:rays}). The four-dimensional Bryant
soliton has a Ricci eigenvalue of multiplicity at least three
at every point. This property persists under smooth limits of
rescalings, whereas on $\cyl$ both eigenvalues have multiplicity
two. Deng's classification \cite[Theorem~1.4]{De} therefore places
the soliton in Lai's family.

Here \emph{Lai's family} consists of the nonrotational steady
solitons with positive curvature operator obtained as pointed
smooth limits along Lai's expander paths \cite{Lai}, with scalar
curvature normalized to one at the tip. For their asymptotic
geometry and symmetry see \cite{HS,FangO,HHS}, and for uniqueness
in terms of asymptotic data see \cite{De,FangPhase}. We do not use uniqueness for
a prescribed ratio of Ricci eigenvalues at the tip.

Every member of Lai's family has rank one. Noncompactness rules
out full rank and positive curvature operator excludes $Q=0$.
Thus a soliton in this family can be rescaled to share its $Q$
with $\IR\times\mathcal O^3$, although only the latter splits off
a line.

We now turn to full rank. Let $I$ denote the Euclidean metric
on $\IR^2$. In harmonic map heat flow coordinates the rescaled
metric $G=(-t)^{-1}(\Phi_{-t})_*g(t)$ satisfies
\begin{equation}\label{introexp}
  G=I+g_S+\frac1L\left(\frac12 I-\frac{|x|^2-4}{4}g_S\right)+o(L^{-1}),
  \qquad\text{on compact subsets of $\cyl$}.
\end{equation}
The coefficient of $1/L$ is independent of $Q$. On the other hand,
Bamler and Lai \cite[Theorem~1.6]{BL} show that equality of $Q$
gives agreement to any prescribed polynomial order. For every
$D,J>0$ and positive integer $m$, one can choose coordinates
and a fixed rotation of the axes so that
\begin{equation}\label{introagree}
  \|G_1-G_2\|_{C^m(B_{D\sqrt{\log L}}(0)\times S^2)}
  \leq C L^{-J}
\end{equation}
for all sufficiently large $L$. The nonisometric rank-one
examples just discussed also satisfy \eqref{introagree}. In full
rank this local agreement determines the entire flow.

\begin{theorem}\label{main}
Let $(M_i^4,g_i(t))$, $i=1,2$, be $\kappa$-solutions whose tangent
flows at $-\infty$ are $\cyl$, and suppose that
\[
  Q(\mathcal M_1)=Q(\mathcal M_2)=(q_1,q_2),
  \qquad 0<q_1\leq q_2.
\]
Then there exist a diffeomorphism $F:M_1\longrightarrow M_2$
and a constant $b_0$ such that
\[
  g_1(t)=F^*g_2(t+b_0)
\]
whenever both sides are defined.
\end{theorem}

The proof combines a geometric deformation with a parabolic
comparison. We evolve approximate spherical rotations by a vector
field heat equation and control the associated metric variations
using the Lichnerowicz estimate. This gives an isometric
$\SO(3)$-action common to all time slices of each flow. Over the
interior of the orbit disk the metric takes the form $h+u^2\sph$.

Fix $T$ large and put $U=\log T$. To join the two rescaled metrics
at time $-T$, we first use \eqref{introagree} to match them on a
central cylinder by a small interpolation. Keeping this cylinder
fixed, we deform $h$ and $u$ simultaneously outside it until the
metrics agree everywhere. The resulting path $k_\lambda$ preserves
nonnegative curvature operator and a uniform lower bound for
Perelman's entropy $\nu$. On each smooth piece we have
\begin{equation}\label{intropath}
 \|\partial_\lambda k_\lambda\|_{C^6(\mathcal C_U)}
       \leq U^{-J},\qquad
 \|\partial_\lambda k_\lambda\|_{L^1(M_1,k_\lambda)}\leq U^2,
 \qquad \mathcal C_U=B_{5D\sqrt{\log U}}(0)\times S^2.
\end{equation}
Although the second bound grows with $U$, the distance $d$ from the
center to the exterior of $\mathcal C_U$ is at least
$cD\sqrt{\log U}$. With Gaussian weight $e^{-bd^2}$ the exterior
contribution is thus at most $CU^{2-bc^2D^2}$. Choosing $D$ and
then $J$ large enough absorbs the polynomial loss in the
Lichnerowicz estimate.

We then run Ricci flow from $Tk_\lambda$ at $-T$. Adding a Lie
derivative to the variation gives a solution of the Lichnerowicz
heat equation \cite{BK}. We adjust one scale and two axial
translations to cancel the Gaussian moments of the pulled-back
variation against $g_S,x_1g_S,x_2g_S$ at a fixed time $t_*$.
The weighted estimates and the diameter bound in full rank then
show that the variation tends uniformly to zero on this slice.

At $\lambda=1$, we compare $g_1(t_*)$ with a pullback of
$a_U^{-1}g_2(t_U)$. Polynomial decay of $a_U-1$ in $U$ does not
control $t_U-t_*=(T+t_*)(a_U-1)$, since $T=e^U$. Strict volume
monotonicity determines the limiting time $t_2$ from
$\vol_{g_2(t_U)}M_2\to\vol_{g_1(t_*)}M_1$. The comparison maps
subconverge to an isometry of the two slices. Forward uniqueness
and Kotschwar's backward uniqueness theorem \cite{Ko} then
identify the flows.

By Theorem~\ref{main}, the scaling law for $Q$ and
\cite[Theorem~8.40]{BL}, the full-rank ovals are parametrized
up to parabolic scaling, time translation and diffeomorphism by
\[
  \rho=\frac{q_1}{q_2}\in(0,1].
\]
The endpoint $\rho=1$ corresponds to Buttsworth's oval \cite{But}.
In Section~\ref{sec:normalization} we compare the normalizations
of the ellipsoid flows used by Bamler and Lai and by Haslhofer.
The scale factors relating them stay bounded above and away from
zero, so each model occurs, after rescaling, in Haslhofer's
construction. We arrive at the following classification.

\begin{theorem}\label{classification}
Up to parabolic rescaling, time translation and restriction of
the time interval, the universal cover of any four-dimensional
$\kappa$-solution belongs to one of the following classes.
\begin{enumerate}[label=(\roman*)]
\item In the compact Type~I case, the flow is the shrinking round
  $S^4$, the shrinking Fubini--Study metric on $\Cp$, or a product
  of two shrinking round spheres as in \eqref{introproduct}.
\item In the compact Type~II case, it is Perelman's ancient oval
  asymptotic to $\IR\times S^3$, or an ancient oval on $S^4$ from
  \cite[Theorem~8.40]{BL} with $0<q_1\leq q_2$ and backward
  tangent flow $\cyl$.
\item In the noncompact reducible case, it is one of the products
\[
  \cyl,\qquad \IR\times S^3,\qquad
  \IR\times\mathrm{Bry}^3,\qquad \IR\times\mathcal O^3.
\]
\item In the noncompact irreducible case, it is the four-dimensional
  Bryant soliton or a steady soliton in Lai's family.
\end{enumerate}
The original solution is the quotient of its universal cover by
a finite group acting freely and isometrically at all times.
\end{theorem}

Sections~\ref{sec:shrinker} and~\ref{sec:oneaxis} treat compact
solutions asymptotic to a compact shrinker or a round neck.
For a compact bubble-sheet solution, Corollary~\ref{compactness}
gives full rank and Theorem~\ref{main} identifies the flow with
the model of Bamler and Lai with the same $Q$. A noncompact
reducible cover splits off a line, so the three-dimensional
classification applies. In the irreducible noncompact case
the heat equation argument gives a steady soliton. With one
axis we obtain Bryant, and with two axes Deng's theorem gives
a member of Lai's family. Lemma~\ref{pifinite} gives finiteness of the
fundamental group.

\begin{remark}\label{paramremark}
Haslhofer fixes the scale of the ellipsoid flows by prescribing
the reduced volume at time $-1$ \cite[(2.8)]{H}. At this time let
$w_{1,j},w_{2,j}$ denote the intrinsic diameters of the two
reflection hypersurfaces along the approximating sequence.
After passage to a subsequence the reciprocal width ratio
$w_{1,j}^{-1}/(w_{1,j}^{-1}+w_{2,j}^{-1})$ converges to some
$\mu\in(0,1)$ \cite[(2.10)--(2.11)]{H}. Interchanging the axes
replaces $\mu$ by $1-\mu$ and leaves $\rho$ unchanged. We do
not know whether $\mu$ determines $\rho$.
\end{remark}

Theorem~\ref{classification} concerns smooth $\kappa$-solutions.
Noncollapsing is necessary even on $S^4$, as shown by the collapsed
ancient solution in \cite{BBLL}. Haslhofer's Conjecture~1.7
\cite{H} concerns ancient four-dimensional metric Ricci flows
\cite{BaS} with a backward tangent flow $\IR\times S^3$ or
$\cyl$. In that setting neither smoothness nor nonnegative
curvature operator is assumed. His canonical neighborhood
theorem \cite[Theorem~1.8]{H} is conditional on this stronger
conjecture.

The outline of the paper is as follows. In Section~\ref{sec:2},
we obtain curvature-weighted Gaussian integral estimates for the
Lichnerowicz heat equation. Section~\ref{sec:3} estimates
Gaussian moments on finite time intervals.
Sections~\ref{sec:4}--\ref{sec:7} prove Theorem~\ref{main}.
Section~\ref{sec:4} establishes the rotational symmetry,
Section~\ref{sec:5} studies the resulting orbit geometry,
Section~\ref{sec:6} constructs the metric path, and
Section~\ref{sec:7} compares the associated flows and determines the time shift.
Section~\ref{sec:8} treats asymptotic shrinkers
and proves Theorem~\ref{rank}. Section~\ref{sec:9}
carries out the classification and compares the ellipsoid
normalizations. Appendix~\ref{sec:A} proves Theorem~\ref{maincone},
and Appendix~\ref{app:comparison} establishes the cylindrical
coefficient estimates.

\subsection*{Disclosure on AI assistance.} The authors used OpenAI's ChatGPT (GPT-6.2 and GPT-6.3) to explore arguments, assist with derivations in Sections~\ref{sec:3}, \ref{sec:7} and~\ref{sec:8} and Appendix~\ref{app:comparison}, check calculations and references, and revise the exposition. The authors take responsibility for the mathematical content of the paper.

\section{Preliminaries and weighted integral estimates}\label{sec:2}

\subsection{The asymptotic expansion on the cylinder}\label{sect:gauge}
We use two different consequences of cylindrical convergence. The first is the expansion of the rescaled metric in harmonic map heat flow coordinates. The second is a bound on the curvature at the center, which allows us to estimate solutions of the Lichnerowicz heat equation even outside the coordinate region. Section~\ref{sec:shrinker} relates the tangent flow defined by the conjugate heat kernel to smooth limits at reduced distance centers \cite{CMZ}. Appendix~\ref{app:comparison} derives the expansions below from \cite[Propositions~6.49 and~8.1]{BL}.

Set $s=-t$, $L=\log s$ and $\tau=-L$. On $\cyl$ we use the notation
\[
 g_S=2\sph,\qquad \bs=I+g_S,\qquad
 Z=x^i\partial_i,\qquad Y=\tfrac12 Z,\qquad f_0=\tfrac14|x|^2,
\]
where $I$ is the Euclidean metric and $\sph$ is the unit round metric. Write $\bar\nabla$ for the Levi-Civita connection of $\bs$. In the rescaled harmonic map heat flow coordinates $\Phi_s$ set $G=s^{-1}(\Phi_s)_*g(-s)$. Let $W[G]=\Delta_{G,\bs}\id$ be the tension field of the identity from the cylinder with metric $G$ to the cylinder with metric $\bs$. By \cite[(1.11)--(1.13)]{BL} the coordinate velocity is $(\partial_\tau\Phi_s)\circ\Phi_s^{-1}=Y+W[G]$.

Fix $D,J>0$ and an integer $m\ge1$. If $0<q_1\le q_2$, we can choose a family $\Phi_s$ on a backward half-line such that, on $|x|\le D\sqrt{\log L}$,
\begin{equation}\label{exp}
 \begin{aligned}
 G&=\bs+\frac1L\left(\frac12 I-\frac{|x|^2-4}{4}g_S\right)+E,\\
 |\bar\nabla^j E|&\le C(1+|x|)^d(1+\log L)L^{-2},\qquad 0\le j\le m .
 \end{aligned}
\end{equation}
Here $C$ and $d$ may depend on the chosen orders. In rank one, i.e., $q_1=0<q_2$, replace the term in parentheses in \eqref{exp} by
\begin{equation}\label{partial}
 \frac12\Proj_{ij}\dd x^i\dd x^j
       -\frac{|\Proj x|^2-2\tr\Proj}{4}\,g_S,
\end{equation}
where $\Proj$ projects orthogonally onto the axis corresponding to $q_2$. In full rank $\Proj=I$. For the one-dimensional axis in Section~\ref{sec:oneaxis}, the coefficient of the axial term in \eqref{partial} is $3/4$ and $g_S$ is the round metric of sectional curvature $1/4$ on $S^3$ or its quotient.

To see the origin of these coefficients, let $k$ be the axial dimension and let $-u_i<0$ be the nonzero eigenvalues of the exact matrix $A(L)$ of Appendix~\ref{app:comparison}. In dimension four its equation is $A'=\sqrt2 A^2-\tr(A^2)A-kA^3$, where the prime denotes differentiation in $L$ \cite[(8.2)]{BL}. The right-hand side is a polynomial in $A$ with scalar coefficients, so a fixed orthonormal basis diagonalizes $A(L)$ for all $L$. The reciprocals $v_i=1/u_i$ satisfy
\[
       v_i'-\Big(\sum_j u_j^2\Big)v_i=\sqrt2+k u_i .
\]
Since $v_i'\ge\sqrt2$, each $u_i$ is $O(L^{-1})$. The coefficient $\sum_j u_j^2$ is therefore integrable. An integrating factor gives $v_i=O(L)$, and substitution gives $v_i=\sqrt2 L+O(1+\log L)$. Inserting this asymptotic into \eqref{eq:blleading} and \eqref{eq:blsecond} yields \eqref{exp} and \eqref{partial}.

For two solutions with the same nonzero $Q$, choose a truncation order $N>\max\{D^2,J+2,12\}$ and at least $\max\{m,10\}$ spatial derivatives. Take $t_0=0$ and a common sufficiently large final scale $r_0$. A fixed orthogonal change of axial coordinates then aligns the exact matrices. The coefficient comparison in Appendix~\ref{app:comparison} gives $\|G_1-G_2\|_{C^m}\le CL^{-J}$ on $|x|\le D\sqrt{\log L}$. For a single solution, the same approximation gives a symmetry estimate on this cylinder. Every infinitesimal spherical rotation $K$ satisfies
\begin{equation}\label{rots}
                 \|\cL_K G\|_{C^{m-1}}\le C_K L^{-J}
\end{equation}
since the tensor polynomial $B$ in \eqref{eq:blspace} is invariant under spherical rotations.

If $q_1=q_2>0$, the exact matrix is scalar. Averaging over axial rotations as in Appendix~\ref{app:blmatch} gives \eqref{rots} for the axial rotation field as well. We take two extra orders of decay to absorb its linear growth and one extra spatial derivative for the Lie derivative.

By Section~\ref{sec:shrinker} and the coordinate theorem there is a fixed point $p\in M$ whose rescaled axial coordinates stay in the unit ball. The chart contains the cylinder in \eqref{eq:blspace} for all sufficiently large $L$. For a cylinder of radius $5D\sqrt{\log L}$ we replace $D$ by $5D$ at the outset and keep the resulting family of coordinates for all earlier times. Since $L\|E\|_{C^m}\to0$ on this cylinder, $|\bar\nabla^j(G-\bs)|\le C_j(1+|x|^2)/L$ for $j\le m$. The constants $C_j$ depend only on $j$ and the leading term. The threshold for $L$ may depend on $D,m,J$.

\subsection{Evolution of the Hessian}
Our conventions are $\Delta=\tr\nabla^2$ and $\Rm(g)=\Ric$. Let $u_t=\Delta u$ and $H=\nabla^2u$. Differentiating the connection in time and commuting spatial derivatives in $\Delta H_{ij}$ give the same terms
\[
 \nabla_i\nabla_j\Delta u+
 (\nabla_iR_j{}^p+\nabla_jR_i{}^p-\nabla^pR_{ij})\nabla_pu .
\]
They cancel in $(\partial_t-\Delta)H$, leaving the evolution equation (see also \cite[Lemma~2.1]{BK})
\begin{equation}\label{hessevol}
 \partial_t H=\Delta H+2\Rm(H)-\Ric^\sharp H-H\Ric^\sharp
                  =\Delta_LH .
\end{equation}
{\emergencystretch=1.5em
The Ricci tensor also satisfies \eqref{hessevol}. For $g'=s^{-1}g$, $u'=s^{-1/2}u$, we have $|\nabla^j u'|_{g'}=s^{(j-1)/2}|\nabla^j u|_g$ for $1\le j\le4$. Constants denoted by $C$ may vary from line to line.\par}

\subsection{Volume and curvature estimates}\label{sec:vol}
The estimates below must apply to the intermediate flows in Section~\ref{sec:7}, which start at a finite time, as well as to the ancient solutions in Section~\ref{sec:null}. We consider two classes of four-dimensional flows. The first consists of Ricci flows on closed connected manifolds with nonnegative curvature operator and initial entropy $\nu(g(t_i))\ge-A$ at $t_i<0$. The second consists of $\kappa$-solutions. Set $a(t)=t-t_i$ in the first case and $a(t)=\infty$ in the second, with $1/\infty=0$. Constants may depend on $A$ or $\kappa$, respectively. Write $B_t(x,r)$ for the ball in $g(t)$. In either case
\begin{equation}\label{volinput}
 \sup_{B_t(x,r)} R(\cdot,t)\le B r^{-2}
 \quad\Longrightarrow\quad \vol_t B_t(x,r)\ge c(B)r^4.
\end{equation}
For a closed flow, Perelman's monotonicity formula \cite{Per} gives $\nu(g(t))\ge-A$. Choose a nonnegative cutoff function supported in $B_t(x,r)$, equal to one on the concentric ball of half the radius, with gradient bounded by $3/r$. Denote its $L^2$ normalization by $\phi$. Volume comparison and Jensen's inequality give
\[
 r^2\!\int_M(4|\nabla\phi|^2+R\phi^2)\,\dd\mu_t\le C(B),\qquad
 \int_M\phi^2\log\phi^2\,\dd\mu_t\ge-\log\vol_t B_t(x,r).
\]
Thus $-A\le\mathcal W(g(t),\phi,r^2)\le C(B)+\log(r^{-4}\vol_t B_t(x,r))$ by smooth approximation, proving \eqref{volinput}.

For $a(t)>0$ and any vector field $X$, Hamilton's trace Harnack inequality \cite{Ham} gives
\begin{equation}\label{traceh}
 R_t+R/a(t)+2\langle\nabla R,X\rangle+2\Ric(X,X)\ge0.
\end{equation}
For a $\kappa$-solution, setting $X=0$ in \eqref{traceh} gives $R_t\ge0$. Hence the scalar curvature bound on $B_t(x,r)$ holds on the same set at all earlier times. Since $g(t')\ge g(t)$ for $t'\le t$ and $|\Rm|\le CR$, noncollapsing at a radius reduced by a factor depending only on $B$ gives \eqref{volinput}.

\begin{lemma}\label{finitecur}
Suppose that $a(t)>0$. Then for any $p\in M$ and $r>0$, we have
\begin{equation}\label{minvol}
 \vol_t B_t(p,r)\ge c\min\{r,\sqrt{a(t)},R(p,t)^{-1/2}\}^{4},
\end{equation}
where $0^{-1/2}=\infty$. Conversely, if $a(t)\ge a_0r^2$ and $\vol_t B_t(p,r)\ge w_0r^4$ for some $a_0,w_0>0$, then for any $D\ge1$ and any integer $j\ge0$, we have
\begin{equation}\label{terminalcurv}
 \sup_{B_t(p,Dr)}\big(r^{2+j}|\nabla^j\Rm|+r^4|R_t|\big)
 \le C_j(a_0,w_0,D).
\end{equation}
The constant in \eqref{terminalcurv} is independent of $A$ and $\kappa$.
\end{lemma}

\begin{proof}
We prove \eqref{terminalcurv} first, since the proof of \eqref{minvol} uses it. Let $y\in B_t(p,(D+1)r)$. Since $B_t(p,r)$ is contained in $B_t(y,(D+2)r)$, volume comparison gives $\vol_t B_t(y,\rho r)\ge w'(\rho r)^4$ for $0<\rho\le1$, where $w'=w_0/(D+2)^4$. For $\tau_0=\tau_0(w')$ in \cite[Corollary~45.1(b)]{KL}, take $\rho=\min\{1,\sqrt{a_0/\tau_0}\}$. The flow exists on $[t-\tau_0\rho^2r^2,t]$, so (45.3) in \cite{KL} gives $R(y,t)\le(C(w')+B(w')/\tau_0)(\rho r)^{-2}$.

By \eqref{traceh}, $R(y,t')\le2R(y,t)$ on $[t-a_0r^2/2,t]$. For $x\in B_t(p,Dr)$, the balls $B_{t'}(x,r)$ lie in the fixed larger ball. Applying Shi's local derivative estimates \cite{Shi} and using $R_t=\Delta R+2|\Ric|^2$, we obtain \eqref{terminalcurv}.

For \eqref{minvol}, let $r_*=\min\{r,\sqrt{a(t)}\}$ and $w_1=\min\{c(1),\omega_4\}/2$, with $c(1)$ from \eqref{volinput} and $\omega_4$ the volume of the Euclidean unit ball. Unless $\vol_t B_t(p,r_*)\ge w_1r_*^4$, continuity gives $0<\rho<r_*$ with $\vol_t B_t(p,\rho)=w_1\rho^4$. We rescale the metric by $g^\#(u)=\rho^{-2}g(t+\rho^2u)$ on $[-1,0]$, writing $B_d^\#$ for the time-zero ball of radius $d$ about $p$. Then $\sup_{B_1^\#}R^\#(\cdot,0)>1$ by \eqref{volinput}. By \eqref{terminalcurv} and \eqref{traceh}, $R^\#\le C$ on $B_3^\#\times[-1/2,0]$. Local derivative estimates give $|\partial_u R^\#|\le C_1$ on $B_1^\#\times[-1/4,0]$.

Choose $0<h\le1/4$ with $hC_1\le1/2$. For any $y\in B_1^\#$, let $\gamma$ be a minimizing geodesic from $y$ to $p$ with respect to $g^\#(0)$, parametrized with constant speed on $[-h,0]$. Along $\gamma$, we have $g^\#(u)\le e^{2Ch}g^\#(0)$. Taking $X=\dot\gamma/2$ in \eqref{traceh} and using $\Ric\le Rg$ yields
\[
 \frac{\dd}{\dd u}R^\#(\gamma(u),u)
 \ge-\big((1+u)^{-1}+\tfrac12|\dot\gamma|_{g^\#(u)}^2\big)R^\#(\gamma(u),u).
\]
Integration yields $R^\#(y,-h)\le C_h R^\#(p,0)$, where $C_h=2\exp(e^{2Ch}/(2h))$. By the choice of $h$ and the time derivative bound,
\[
 1<\sup_{B_1^\#}R^\#(\cdot,0)\le1/2+C_h\rho^2R(p,t).
\]
Combining this with $\vol_t B_t(p,r)\ge w_1\rho^4$ gives \eqref{minvol}.
\end{proof}

\subsection{A curvature weight}
The zeroth-order term in the inequality for $|H|\,\dd\mu_t$ is controlled by the difference between the scalar curvature and twice the largest Ricci eigenvalue (see \eqref{dual} below). This difference can vanish even on a nonflat cylinder. We construct a weight that restores a positive multiple of $R$ in regions of large rescaled curvature.

For $s=-t>0$, let $\lambda$ be the largest Ricci eigenvalue. Then $\mathcal G=R-2\lambda\ge0$, since $\mathcal G/2$ is the sum of the coordinate sectional curvatures perpendicular to a unit $\lambda$-eigenvector. Put
\begin{equation}\label{effective}
 \ell=\begin{cases}
 s(t-t_i)/(-t_i),&\text{for a flow starting at }t_i,\\
 s,&\text{for an ancient solution},
 \end{cases}\qquad z=\ell R.
\end{equation}
For $a(t)>0$, we have $\ell^{-1}=s^{-1}+a(t)^{-1}$ and $\ell_s/\ell=s^{-1}-a(t)^{-1}$. In applying \eqref{effective} to a subinterval, we always keep the same initial time $t_i$.

\begin{lemma}\label{weight}
There exist constants $B_0\ge4$, $\delta,c>0$ and a smooth positive function $w=w(z)$ such that $w=1$ for $z\le B_0$, $w\le1$ and $w\asymp (1+z)^{-\delta}$. Moreover, letting $\mathcal D=\partial_s-\Delta+\mathcal G$, we have
\begin{equation}\label{weq}
 W:=w^{-1}\mathcal D w\ge0,\qquad
 W\ge cR\ \ (z\ge2B_0),\qquad |\nabla\log w|\le C_w\sqrt R.
\end{equation}
In particular, $w\ge c'(1+sR)^{-\delta}$. If $a(t)\ge a_0s$ for some $a_0>0$, then $w\asymp_{a_0}(1+sR)^{-\delta}$ and $W\ge cR-C(a_0)/s$.
\end{lemma}

\begin{proof}
For $z\ge1$, we have $a(t)R\ge1$. Applying \eqref{minvol} and \eqref{terminalcurv} with $r=R^{-1/2}$, we derive
\begin{equation}\label{roughR}
 |R_t|+|\Delta R|\le C R^2,\qquad |\nabla R|\le CR^{3/2}.
\end{equation}
We claim that there exist $\eta>0$ and $B_0\ge4$ such that at any point with $z\ge B_0$ and $\mathcal G\le\eta R$,
\begin{equation}\label{gap}
 R_t+\Delta R\ge \tfrac34 R^2,\qquad |\nabla R|^2\le R^3/8.
\end{equation}
Suppose otherwise. Then there exist points $(p_j,t_j)$ on a sequence of solutions such that $\ell_jR_j\to\infty$, $\mathcal G_j/R_j\to0$ and at least one of the inequalities in \eqref{gap} fails, where $R_j=R(p_j,t_j)$. Let
\[
 g_j^\#(u)=R_jg_j(t_j+u/R_j),\qquad
 a_j=R_j a(t_j)\ge \ell_j R_j\longrightarrow\infty.
\]
For an ancient solution, we understand $a_j/(a_j+u)$ to be one.

Since $R_j^\#(p_j,0)=1$, Lemma~\ref{finitecur} gives a lower bound for the volume of the unit ball and an upper bound for the curvature on each fixed ball at time zero. For $-D\le u\le0$ and $a_j\ge2D$, \eqref{traceh} gives $R_j^\#(x,u)\le a_j(a_j+u)^{-1}R_j^\#(x,0)\le2R_j^\#(x,0)$. Local derivative bounds and the injectivity radius bound give pointed smooth compactness at time zero. In these charts metric equivalence and integration of the connection evolution control spatial derivatives on smaller balls for $-D\le u\le0$. The flow equation controls time derivatives. Diagonal extraction as in \cite{HamComp} gives a pointed ancient limit, complete at zero and hence at all earlier times by metric monotonicity, with $R=1$ and $\mathcal G=0$ at $(p_\infty,0)$.

On the limit flow, if $u\le0$ and $r^2R(y,u)\le B$, then
\begin{equation}\label{passlocal}
 \vol_u B_u(y,r)\ge c(B)r^4,\qquad
 \sup_{B_u(y,r)} R(\cdot,u)\le C(B)r^{-2}.
\end{equation}
Indeed, at the corresponding points $a_j+u\ge r^2$ and $r^2R_j^\#\le B+1$ for large $j$. Smooth convergence near $\overline B_u(y,2r)$ implies that every curve leaving the image of $B_u(y,r)$ from its center has length at least $(1-o(1))r$ up to the first exit time. Thus the image contains the concentric ball of half the radius. Applying \eqref{minvol} to this ball and \eqref{terminalcurv} with $D=2$, and then passing to the limit, we obtain \eqref{passlocal}.

At points of positive scalar curvature, the same argument with $r=R^{-1/2}$ gives $|\partial_u R|\le CR^2$. Hence $R(p_\infty,u)\ge(1+C|u|)^{-1}$ throughout the positivity interval containing zero, which therefore extends to $-\infty$.

Let $e$ be a unit $\lambda$-eigenvector at $(p_\infty,0)$. Since $\mathcal G=0$ and $\Rm\ge0$, the kernel of $\Rm$ contains $\Lambda^2e^\perp$. Its image lies in $e\wedge e^\perp$ and is a Lie subalgebra by Hamilton's strong maximum principle \cite[Theorem~A.7]{KL}. Two independent elements $e\wedge v,e\wedge w$ would have a Lie bracket $\pm v\wedge w$ outside this space. Since $R=1$, the curvature operator has rank one.

By the same theorem on $[-D-1,0]$, the image of the curvature operator is contained in this line bundle of two-forms for $-D\le u\le0$. The two bundles coincide by parallelism and the positivity of the scalar curvature at $p_\infty$. The kernel $E$ of a local generating two-form is a fixed parallel two-plane distribution. Since $\Ric(E,\cdot)=0$, the pairing of $E$ with every vector is constant in time, so $E^\perp$ is fixed as well.

The de Rham splitting at time zero thus persists. Indeed, lifted fields from the two factors commute, so their mixed derivatives agree and lie in complementary distributions, hence vanish. Since the $E$-factor is flat, for all $u\le0$, we have
\[
       (\widetilde M_\infty,\tilde g_\infty(u))
           =(\IR^2,g_{\rm Euc})\times(\Sigma^2,h(u)).
\]

We next show that $\Sigma$ is compact. Otherwise, there exists a unit-speed ray in $(\Sigma,h(0))$ starting at the projection of a lift of $p_\infty$. On $[d/2,3d/2]$, let $\phi$ be the piecewise linear function equal to one on $[3d/4,5d/4]$, vanishing at the endpoints and linear on the remaining two intervals. By the second variation formula, we have
\[
 \frac12\int_{3d/4}^{5d/4}R_h\,\dd r
 \le\int_{d/2}^{3d/2}\phi^2 K_h\,\dd r
 \le\int_{d/2}^{3d/2}|\phi'|^2\,\dd r=\frac8d.
\]
Hence there exists a point on the middle interval with $R_h\le32/d^2$. Keeping the Euclidean coordinate fixed and projecting to $M_\infty$, we obtain a point $y$ with $d_0(p_\infty,y)\le5d/4$. Applying \eqref{passlocal} at $y$ with $r=2d$ and $B=128$, we get $1=R(p_\infty,0)\le C/d^2$, which is impossible as $d\to\infty$.

For any $y\in\Sigma$ with $r^2R_h(y,u)\le1$, the covering map takes the ball centered at $(0,y)$ of radius $r$ onto the ball of the same radius centered at its image. By \eqref{passlocal}, we have
\[
 c r^4\le\vol_{\tilde g_\infty(u)} B((0,y),r)
          \le\pi r^2\,\operatorname{Area}_{h(u)}B_h(y,r).
\]
The compact simply connected surface $\Sigma$ is therefore noncollapsed at all scales, and the rank-one property gives positive curvature. By \cite[Corollary~40.1 and Section~43]{KL}, it is a shrinking round sphere. In particular $R_u=R^2$ and $\nabla R=0$ on the limit, contradicting the failure of \eqref{gap}.

Now let $\chi$ be a smooth nondecreasing function which is zero on $(-\infty,0]$ and one on $[\log2,\infty)$. Put $\Psi(x)=\int_0^x\chi(v)\,\dd v$. For $z>0$, let
\[
 x=\log(z/B_0),\quad w=\exp(-\delta\Psi(x)),\quad
 \alpha=\delta\chi(x),\quad \dot\alpha=\delta\chi'(x),
\]
and set $w(0)=1$. In particular, $w$ is identically one at the initial time of a flow starting at $t_i$. For $z>B_0$, using $R_s=-R_t$, we get by direct computation
\begin{equation}\label{weightidentity}
 W=\mathcal G+\alpha\left(\frac{R_t+\Delta R}{R}
 -\frac{\ell_s}{\ell}-(1+\alpha)\frac{|\nabla R|^2}{R^2}\right)
 +\dot\alpha\,\frac{|\nabla R|^2}{R^2}.
\end{equation}
Since $\dot\alpha\ge0$ and $\ell_s/\ell\le1/s\le R/B_0$, if $\mathcal G\le\eta R$ and $0<\delta\le1$, by \eqref{gap} the term in parentheses is bounded below by $(3/4-1/4-2/8)R=R/4$. If $\mathcal G>\eta R$, by \eqref{roughR} the same term is bounded below by $-C_2R$. Taking $\delta\le\min\{1,\eta/(2+2C_2)\}$, in the latter case we have $W\ge\eta R/2$. Since $\alpha=\delta$ for $z\ge2B_0$ and $W=\mathcal G$ for $z\le B_0$, we obtain the first two inequalities in \eqref{weq}. The gradient estimate follows from $\nabla\log w=-\alpha\nabla R/R$ for $z>B_0$. Finally, if $a(t)\ge a_0s$, then $\ell\ge a_0s/(1+a_0)$, which gives the desired estimates.
\end{proof}

\subsection{An estimate for the Gaussian integral}\label{sec:gauss}
Let $H$ be a symmetric covariant two-tensor satisfying the Lichnerowicz heat equation
\begin{equation}\label{lich}
 \partial_t H=\Delta_L H=\Delta H+2\Rm(H)-\Ric^\sharp H-H\Ric^\sharp,\qquad \Rm(g)=\Ric.
\end{equation}
Let $p(t)$ be a piecewise smooth curve satisfying $sR(p(t),t)\le C_0$ and $|p'(t)|\le C_0/\sqrt{s}$. Denote $r_s(y)=d_{-s}(p(-s),y)$ and $L=\log s$. For $b>0$, put
\begin{equation}\label{norm}
 N(L)=N_b(H,L)=s^{-2}\int_M |H|_{g(-s)} w\,e^{-br_s^2/s}\,\dd\mu_{-s}.
\end{equation}
We denote by $N_b^{>D}(H,L)$ the same weighted integral over $\{r_s>D\sqrt{s}\}$ and put $\hatN_b(H,L)=\sqrt{s}\,N_b(H,L)$. In the noncompact case, we assume that $H$ is bounded on $M$ on each compact time interval. No uniform bound as $t\to-\infty$ is required.

\begin{proposition}\label{tail}
Suppose that the flow and $p(t)$ are defined on $[-T,-s]$, where $0<s\le T$. We allow $-T=t_i$ for a flow starting at $t_i$. Then there exist positive constants $b_*$ and $C$ depending only on $C_0$ and on $A$ or $\kappa$, respectively, such that for any $0<b\le b_*$ and $D\ge0$, we have
\begin{equation}\label{dyad}
 N_b^{>D}(H,\log s)\le (T/s)^2
 \exp\!\left(Cb-\frac{T-s}{2(T+s)}\,b D^2\right)N_b(H,\log T).
\end{equation}
When $D=0$, the integral on the left-hand side can be taken over $M$. The same estimate holds for $\hatN_b$ with the exponent $2$ of $T/s$ replaced by $3/2$. In particular, if the flow and the curve are defined on $[-T,-T/2]$, then
\begin{equation}\label{onebound}
 \sup_{T/2\le s\le T}N_b(H,\log s)\le4e^{Cb}N_b(H,\log T).
\end{equation}
For $T=2s$, the factor involving $D$ in \eqref{dyad} is $e^{-bD^2/6}$.
\end{proposition}

\begin{proof}
\begingroup\emergencystretch=1.5em
In an orthonormal eigenbasis of $H$ with eigenvalues $h_i$, we have $\ip{\Rm(H)}H=\sum K_{ij}h_i h_j\le\sum\Ric_{ii}h_i^2\le\lambda|H|^2$ since $K_{ij}\ge0$. The metric variation cancels the Ricci terms in \eqref{lich}, giving
\[
 (\partial_t-\Delta)|H|^2=-2|\nabla H|^2+4\langle\Rm(H),H\rangle.
\]
Thus $h_\epsilon=(|H|^2+\epsilon^2)^{1/2}$ satisfies $(\partial_t-\Delta)h_\epsilon\le2\lambda h_\epsilon$ since $|\nabla h_\epsilon|\le|\nabla H|$. Testing the inequality against a smooth nonnegative function $B$ with compact spatial support, using $\partial_t\dd\mu_t=-R\,\dd\mu_t$ and letting $\epsilon\to0$, we obtain the following inequality in the weak sense.
\begin{equation}\label{dual}
 \frac{\dd}{\dd t}\int_M |H|B\,\dd\mu_t
 \le-\int_M |H|(\partial_{s'}-\Delta+\mathcal G)B\,\dd\mu_t,\qquad s'=-t.
\end{equation}
\endgroup
When $M$ is compact, taking $B=1$ gives the monotonicity of $\int_M|H|\,\dd\mu_t$. For $s<T$, we construct a supersolution of the adjoint inequality in \eqref{dual}.

\medskip
\noindent\textit{Step 1.} At time $t=-s'$, $s\le s'\le T$, let $q=T-s'$ and consider the heat equation $v_t=\Delta v$ with $v(\cdot,-T)=r_T$. Put $P_0=R+2/q$ and $\xi=\Delta v/P_0$. Since $(\partial_t\Delta)v=2\ip{\Ric}{\nabla^2 v}$ and $(\partial_t-\Delta)P_0=2|\Ric|^2-2/q^2$, a direct computation gives
\begin{align*}
 (\partial_t-\Delta)\left(|\nabla v|^2+\frac{(\Delta v)^2}{P_0}\right)
 &=-2|\nabla^2 v-\xi\Ric|^2+2\xi^2/q^2-2P_0|\nabla\xi|^2\\
 &=-2|(\nabla^2 v-\xi\Ric)^\circ|^2-2P_0|\nabla\xi|^2,
\end{align*}
where $\circ$ denotes the trace-free part. The cancellation holds in dimension $n$ with $P_0=R+n/(2q)$ since $\tr(\nabla^2v-\xi\Ric)=n\xi/(2q)$. In dimension four we obtain a solution $v\ge0$ satisfying
\begin{equation}\label{vheat}
 |\nabla v|\le1,\qquad |v_t|=|\Delta v|\le\sqrt R+\sqrt{2/q}.
\end{equation}

On the fixed time interval, the metrics are uniformly equivalent. In the noncompact case, bounded curvature on a slightly larger interval, noncollapsing and Shi's estimates give an injectivity radius bound and uniform local coordinates. We bound the difference of the connections at two times by integrating the evolution equation of the connection.

We first approximate $\min\{r_T,m\}$ to within $\epsilon$ by nonnegative smooth data with gradient at most $1+\epsilon$ and then divide the approximation by $1+\epsilon$. To do this, we mollify in small nearly Euclidean normal balls with bounded overlap. When differentiating the partition of unity, we subtract the original value at the point, so the resulting error tends uniformly to zero with the mollification radius. All derivatives are bounded for fixed $m,\epsilon$.

On an exhaustion by relatively compact domains, we solve the heat equation with zero boundary values and initial data cut off near the boundary. The maximum principle and local estimates give a bounded solution in the limit. Uniform interior and initial estimates in the above charts bound $\nabla v,\Delta v$ for each approximation, so $(\Delta v)^2/P_0\to0$ uniformly at $q=0$.

The quantity $|\nabla v|^2+(\Delta v)^2/P_0-1$ is bounded, hence square integrable against a Gaussian by volume comparison. The maximum principle \cite[Theorem~A.3]{KL} (the usual one for compact $M$) gives $|\nabla v|^2+(\Delta v)^2/P_0\le1$. The approximations satisfy \eqref{vheat} and differ from the initial data by at most $q\sqrt{\sup R}+2\sqrt{2q}$ on the fixed interval. By local estimates, we can now let $\epsilon\downarrow0$ and then $m\to\infty$ to obtain a solution with initial value $r_T$.

\medskip
\noindent\textit{Step 2.} Denote by $w_{s'}$ the value of $w$ at time $-s'$. Let
\begin{equation}\label{shiftgauss}
 Z=v+K(\sqrt q+\sqrt T-\sqrt{s'}),\quad
 d=\frac{T+s'}{8b},\quad \gamma=\frac{Z}{2d},\quad
 B=w_{s'}e^{-Z^2/(4d)},
\end{equation}
where $K>0$ will be chosen later. Since $\partial_{s'}v=-\Delta v$ and $d'=1/(8b)$, we have, with $\mathcal D=\partial_{s'}-\Delta+\mathcal G$,
\begin{align}
 B^{-1}\mathcal D B
 &=W+\gamma\left[2\Delta v+\frac K2\left(q^{-1/2}+(s')^{-1/2}\right)
      +2\langle\nabla\log w_{s'},\nabla v\rangle\right]\notag\\
 &\quad+d'\gamma^2+(1/(2d)-\gamma^2)|\nabla v|^2. \label{shiftident}
\end{align}
By \eqref{vheat} and \eqref{weq}, we have
\[
 2\Delta v+2\langle\nabla\log w_{s'},\nabla v\rangle
 \ge-C_1\sqrt R-2\sqrt{2/q},\qquad C_1=2+2C_w.
\]
Choose $K/2\ge2\sqrt2+C_1\sqrt{2B_0}$. For $z\le2B_0$, we have $\sqrt R\le\sqrt{2B_0}((s')^{-1/2}+q^{-1/2})$ since $a(-s')\ge q$, so the bracket in \eqref{shiftident} is nonnegative. For $z\ge2B_0$, it follows from $\gamma\ge0$ and \eqref{weq} that the right hand side is bounded below by $cR-C_1\gamma\sqrt R+(d'-1)\gamma^2$. Taking $1/(8b_*)-1\ge C_1^2/(4c)$ gives $\mathcal D B\ge0$ in both cases for $0<b\le b_*$. Neither $K$ nor $b_*$ depends on $s,T$.

\medskip
\noindent\textit{Step 3.} On the fixed interval, $|v-r_T|\le C_{s,T}$. By \eqref{weq}, \eqref{vheat} and \eqref{shiftgauss}, $B+|\nabla B|\le C_{s,T,b}e^{-c_{s,T,b}r_T^2}$, with constants allowed to depend on the curvature bound. When $M$ is noncompact, we use the compactly supported cutoff function $\zeta_m=\vartheta(v/m)$, with $\vartheta$ smooth, $0\le\vartheta\le1$, equal to one on $[0,1]$ and zero on $[2,\infty)$. For $q>0$, a direct computation gives
\[
 (\partial_{s'}-\Delta)\zeta_m
 =-2m^{-1}\vartheta'(v/m)\Delta v
   -m^{-2}\vartheta''(v/m)|\nabla v|^2 .
\]
By \eqref{vheat}, $|\nabla\zeta_m|+|(\partial_{s'}-\Delta)\zeta_m| \le C_{s,T}(1+q^{-1/2})/m$. Applying \eqref{dual} with $\zeta_m B$, we can bound the cutoff errors by the space-time integral of $|H|(B|(\partial_{s'}-\Delta)\zeta_m|+2|\nabla B||\nabla\zeta_m|)$. This is $O_{s,T,b,H}(m^{-1})$ by boundedness of $H$, Gaussian decay, volume comparison and $\dd\mu_t\le\dd\mu_{-T}$. We first let $m\to\infty$ on compact subintervals of the interior. Passing to both endpoints by dominated convergence and the continuity of $v$, we obtain
\begin{equation}\label{weightedmono}
 \int_M |H(-s)| B(s)\,\dd\mu_{-s}
 \le\int_M |H(-T)| B(T)\,\dd\mu_{-T}.
\end{equation}
When $M$ is compact, no cutoff is needed. At the initial time, we have $B(T)=w_Te^{-br_T^2/T}$. Integration of \eqref{vheat} along $p(t)$ gives $v(p(-s),-s)\le2(\sqrt{C_0}+C_0)(\sqrt T-\sqrt s)+2\sqrt{2(T-s)}$. Thus $Z\le r_s+C_*\sqrt{T-s}$ by $|\nabla v|\le1$. Using
\[
 (r_s+C_*\sqrt{T-s})^2\le
 \left(1+\frac{T-s}{4s}\right)r_s^2+C_*^2(T+3s)
\]
and $1/(4d(s))=2b/(T+s)$, we obtain
\begin{equation}\label{endgauss}
 B(s)\ge w_s e^{-4C_*^2b}\,e^{-b(1-\mu)r_s^2/s},\qquad
 \mu=\frac{T-s}{2(T+s)}.
\end{equation}
Restricting the integral on the left hand side of \eqref{weightedmono} to $r_s>D\sqrt s$ (all of $M$ for $D=0$), applying \eqref{endgauss} and multiplying by $s^{-2}$, we obtain \eqref{dyad}. For $\hatN_b$, the extra factor $\sqrt{s/T}$ changes the power to $3/2$.
\end{proof}

\section{Gaussian moments and estimates on a finite time interval}\label{sec:3}

Proposition~\ref{tail} controls the norm over a time interval on which $s$ changes by a bounded factor. On a long interval, direct iteration would give a power of $T/s$. For the applications we need a power of $\log T/\log s$. Lemma~\ref{momfinite} gives this improvement when the positive modes vanish at the final time.

Set $T=e^U$ and consider $-T\le t\le-e^{L_0}$ with $L_0$ large. We retain the hypotheses of Sections~\ref{sec:vol}--\ref{sec:gauss}, including the boundedness of $H$ on compact time intervals in the noncompact case. For closed flows with a fixed initial entropy bound we take $t_i=-T$ in \eqref{effective}. For $\kappa$-solutions we take $\ell=s$. After pullback by time-dependent diffeomorphisms, the metric and tensor, still denoted by $g,H$, satisfy
\begin{equation}\label{pull}
 \partial_t g=-2\Ric+\cL_Vg,\qquad
 \partial_t H=\Delta_LH+\cL_VH.
\end{equation}
Here $V$ is the velocity of the diffeomorphisms pulled back to the domain. In the coordinates $\Phi_s$ of a fixed reference flow with rescaled metric $G_*$, let $G=s^{-1}(\Phi_s)_*g$ and $h=s^{-1}(\Phi_s)_*H$. On $|x|\le50\sqrt{\log L}$ assume
\begin{equation}\label{boot}
 \|G-G_*\|_{C^2}+\|s(\Phi_s)_*V\|_{C^1}\le L^{-2}.
\end{equation}
Fix $p$ with uniformly bounded axial coordinates. By \eqref{boot}, its image under the diffeomorphisms in \eqref{pull} satisfies the center bounds of Proposition~\ref{tail}. The norm $N(L)=N_b(H,L)$ is the same whether computed along this curve in the original flow or at $p$ in the pullback.

\subsection{Gaussian moments}\label{sec:moments}

By \eqref{pull} and the equation for $\Phi_s$, we have
\[
 \partial_\tau h=\Delta_{L,G}h+h-\cL_{Y+W[G_*]-s(\Phi_s)_*V}h.
\]
On the round cylinder, we have $\cA=\bar\Delta-\bar\nabla_Y+2\overline{\Rm}$. Its curvature term vanishes on the axial and mixed blocks and acts by $-1$ and $1$ on the trace-free and pure trace parts of the spherical block, respectively. Products of Hermite polynomials and spherical eigentensors form an orthogonal basis in $L^2(\dd\gamma_0)$, $\dd\gamma_0=e^{-f_0}\dd\mu_{\bs}$. The spectral gap can be read off on each block \cite[Lemma~3.15]{BL}.

A Hermite polynomial of degree $m$ contributes $-m/2$. Scalar harmonics of degree $l$ on $(S^2,g_S)$ contribute $-l(l+1)/2$. For the mixed components, the spherical one-forms are spanned by the differentials of the nonconstant harmonics and their Hodge duals. The rough Laplacian adds $1/2$ to the scalar eigenvalue by the Ricci commutation formula, giving at most $-1/2$. On spherical trace-free tensors the curvature term alone gives an upper bound of $-1$. Thus every negative eigenvalue is at most $-1/2$ and the positive eigenspaces are spanned by
\[
 \psi_0=g_S,\qquad \psi_i=x_i g_S\quad (i=1,2),
 \qquad \lambda_0=1,\quad \lambda_1=\lambda_2=\tfrac12 .
\]
The kernel of $\cA$ has dimension nine. It consists of the constant symmetric tensors on $\IR^2$, the centered quadratic polynomials on $\IR^2$ times $g_S$ and the first spherical harmonics times $g_S$.

Let $\zeta_L(x)=\zeta(x/\sqrt{\log L})$, where $\zeta$ is a smooth radial cutoff function which is one on $|x|\le20$ and zero on $|x|\ge40$. For each eigentensor $\psi\in L^2(\dd\gamma_0)$ of $\cA$ with eigenvalue $\lambda_\psi$, put
\[
 a_\psi(L)=\frac{\int\ip{h}{\zeta_L\psi}_{\bs}\,\dd\gamma_0}
                   {\int|\psi|_{\bs}^2\,\dd\gamma_0},\qquad
 a_+(h,L)=(a_{\psi_0},a_{\psi_1},a_{\psi_2}).
\]
We claim that for $0<b\le\min\{b_*,10^{-3}\}$,
\begin{equation}\label{mom}
 |a_\psi|\le C_\psi N,\qquad
 |a_\psi'+\lambda_\psi a_\psi|\le C_\psi N/L,
\end{equation}
where the prime denotes differentiation with respect to $L$.

Indeed, by \eqref{boot}, $sR\le C$ and $r_s/\sqrt s\le C+2|x|$ on the coordinate cylinder. Hence, by Lemma~\ref{weight}, we have
\[
 \int_{|x|\le 50\sqrt{\log L}}|h|e^{-|x|^2/16}\dd\mu_{\bs}\le CN,
\]
which gives the first estimate in \eqref{mom}. For the derivative estimate write $\partial_\tau h=\cA h+\sum_{k=0}^2P_k*\bar\nabla^k h$, where $*$ denotes a linear combination of contractions. Here $P_2=G^{-1}-\bs^{-1}$ acts on the derivative indices. Since the connection difference is $G^{-1}*\bar\nabla G$, for $k=0,1$, $P_k$ involves at most $2-k$ derivatives of $G$ and $1-k$ derivatives of $W[G_*]$ and $s(\Phi_s)_*V$. By \eqref{exp} and \eqref{boot}, $\sum_{j\le k\le2}|\bar\nabla^jP_k|\le C(1+|x|)^d/L$, with the uniform constants of Section~\ref{sect:gauge} after increasing $L_0$.

Integrating each term by parts $k$ times against $\zeta_L\psi\,\dd\gamma_0$ bounds its adjoint on $\zeta_L\psi$ by $C_\psi(1+|x|)^{d_\psi}/L$. Both $[\cA,\zeta_L]\psi$ and $(\partial_L\zeta_L)\psi$ are supported where $|x|\ge20\sqrt{\log L}$, so the remaining Gaussian $e^{-3|x|^2/16}$ times any fixed polynomial is $O_\psi(L^{-10})$. Thus \eqref{mom} follows from the self-adjointness of $\cA$ and $L=-\tau$.

For the Hessian normalization set $\hat h=\sqrt{s}\,h$ and $\hatN_b=\sqrt{s}\,N_b$. Since $\sqrt s=e^{L/2}$, the eigenvalues in \eqref{mom} shift by $-1/2$. After the shift only $g_S$ is positive, and $x_1g_S,x_2g_S$ are neutral. In either normalization every negative eigenvalue is at most $-1/2$. We use $\mathcal N$ for the corresponding norm and $\mu_\psi$ for the eigenvalue. The argument uses only the $O(L^{-1})$ bounds with polynomial spatial growth and therefore applies to the rank-one expansion \eqref{partial} as well.

\begin{lemma}\label{momfinite}
Fix $0<b\le\min\{b_*,10^{-3}\}$. Let $a_+$ denote the vector of moments for the strictly positive eigenvalues in either normalization.
There is $P_0\ge2$, depending only on $b$, the uniform bounds in
\eqref{dyad} and \eqref{mom} and the local coefficient bounds in
\eqref{boot}, such that for fixed $P\ge P_0$, $L_0\ge4P$ sufficiently
large and $U\ge L_0$,
\begin{equation}\label{zeroterm}
 a_+(L_0)=0\quad\Longrightarrow\quad
 \sup_{L_0\le L\le U}(L/U)^P\mathcal N(L)\le C\mathcal N(U).
\end{equation}
Under the same condition,
\begin{equation}\label{zlast}
                     |a_+(U)|\le C\mathcal N(U)/U .
\end{equation}
\end{lemma}
\begin{proof}
Set $F(L)=(U/L)^P$ and $Y=\max_{[L_0,U]}(\mathcal N/F)$. Gaussian domination implies continuity on this finite interval. We may suppose $Y>0$. Integrate \eqref{mom} from $L_0$ for positive eigenvalues and from $U$ for the others. For each fixed eigentensor $\psi$ we obtain
\[
 \frac{|a_\psi(L)|}{F(L)}
 \le C_\psi\begin{cases}
 Y/L,&\mu_\psi>0,\\
 \mathcal N(U)+Y/P,&\mu_\psi\le0 .
 \end{cases}
\]
After division by $YF(L)$ the two error integrals are bounded, up to the factor $C_\psi$, by
\[
 \int_{L_0}^L e^{-(L-l)/2}(L/l)^P\frac{\dd l}l\le C/L,\qquad
 \int_L^U (L/l)^P\frac{\dd l}l\le1/P.
\]
For the first inequality use $(L/l)^P\le e^{(L-l)/4}$, since $P/L_0\le1/4$, and $L/l\le1+(L-l)/L_0$.

Suppose \eqref{zeroterm} fails for arbitrarily large $P$. Then $P\to\infty$ and $\mathcal N(U)/Y\to0$ along a sequence.
Let $m$ be a maximizing scale. If $U-m\le2$, \eqref{dyad} with
$D=0$ gives $Y\le C\mathcal N(U)$, a contradiction. For $0\le v\le2$
divide the normalized tensor at $m+v$ by $YF(m)$ and call it $B(v)$.
Its weighted norm $n(v)$ satisfies $n(0)=1$, $n(v)\le1$.
For each fixed $\psi$, along this sequence,
\begin{equation}\label{vanishmoment}
 \sup_{0\le v\le1}|a_\psi(B(v),m+v)|
 \le C_\psi\big(\mathcal N(U)/Y+1/P\big)\longrightarrow0 .
\end{equation}
No uniformity in the eigenvalue is needed.

For $0\le v\le1$, \eqref{dyad} from $m+v$ to $m$ gives $n(v)\ge c$.
From $m+v+\log2$ to $m+v$ it bounds the mass beyond $D\sqrt s$ by
$Ce^{-bD^2/6}$. Every curve from the center has length at least $\sqrt{s}(R-C_0)/2$
before leaving $\mathcal C_R=B_R\times S^2$. Choosing $R$ sufficiently large gives
\[
 \inf_{0\le v\le1}\int_{\mathcal C_R}|B(v)|\,\dd\mu_{\bs}\ge c'>0 .
\]
On larger fixed cylinders the lower bound on the weight gives spatial
$L^1$ bounds for $0\le v\le2$. In forward time $-v$ the system is uniformly parabolic by \eqref{pull} and \eqref{boot}. The principal coefficients have bounded first spatial derivatives. The lower-order coefficients and the time derivative of the metric are bounded as well. For nested cylinders of bounded radii, Kato's inequality and the parabolic mean value inequality in dimension four give $\sup_{Q_r}|B|\le C(r'-r)^{-3}\|B\|_{L^2(Q_{r'})}$. Interpolation bounds this by $\epsilon\sup_{Q_{r'}}|B|+C_\epsilon(r'-r)^{-6}\|B\|_{L^1(Q_{r'})}$. Iteration with successively halved gaps and $\epsilon<2^{-6}$ bounds $|B|$ for $0\le v\le3/2$. Test the equation with $B$ times the square of a spatial cutoff and a time cutoff vanishing at $v=3/2$. Absorbing the first derivatives by Young's inequality gives
\begin{equation}\label{energy42}
              \int_0^1\|B(v)\|_{H^1(\mathcal C_{R+1})}^2\,\dd v\le C_R .
\end{equation}

Choose $v_j\in[0,1]$ so that the integrand in \eqref{energy42} is at most $2C_R$. By Rellich compactness, a subsequence of $B_j(v_j)$ converges strongly in $L^2(\mathcal C_R)$ to a nonzero limit. On the other hand, extend the tensor measures
\[
 \dd\Lambda_j=\zeta_{m_j+v_j}B_j(v_j)\,\dd\gamma_0
\]
by zero to the full cylinder. The weighted bound used to prove \eqref{mom} gives $\int e^{3|x|^2/16}\,\dd|\Lambda_j|\le C$. We can therefore take a weak limit $\Lambda$ along a further subsequence, with convergence of every polynomial moment. Pairing $\Lambda$ with a spherical eigentensor and integrating over the sphere gives a measure on $\IR^2$ whose Fourier transform is entire. By \eqref{vanishmoment} every derivative of this transform vanishes at the origin. Uniform spectral approximation of smooth spherical tensors implies $\Lambda=0$. This contradicts the strong limit on $\mathcal C_R$, where $\zeta_{m_j+v_j}=1$ for large $j$. We have proved \eqref{zeroterm}. The positive-mode estimate at $L=U$ gives \eqref{zlast}.
\end{proof}

\begin{remark}\label{expchange}
The initial norm in \eqref{zeroterm} cannot be replaced by the moments of the nonnegative modes at $U$. For example, in the unshifted normalization let $h(U)=\chi(x)(x_1^3-3x_1x_2^2)g_S$, where $\chi$ is a nonzero smooth radial cutoff supported in the unit disk, and extend $h(U)$ by zero. By angular orthogonality all twelve moments vanish, although $N(U)>0$. This already excludes such an estimate when $L_0=U$.
\end{remark}

\subsection{Estimates with conditions at both ends of the interval}
\begin{proposition}\label{shoot}
Fix one of the normalizations of Lemma~\ref{momfinite} and denote its norm by $N$. Let $U\ge2L_0$, and let $d$ be the number of positive modes ($d=3$ before the shift and $d=1$ after it). On a fixed background, consider a linear family of solutions indexed by $z\in\IR^d$ and the family obtained by adding a fixed solution. Write their terminal moments $a_+(L_0)$ as $Mz$ and $a_+^{\rm in}+Mz$, respectively. Suppose that both families satisfy, for every $z$,
\begin{align}
 N(U)&\le C_0(E+|z|),\label{init1}\\
 |a_+(U)-D_0z|&\le C_0E+\epsilon_U|z|,\qquad\epsilon_U\to0,
 \label{init2}
\end{align}
with $E=0$ in the homogeneous problem and $\|D_0^{-1}\|$ uniformly
bounded. Then $M$ is invertible for large $U$, and the unique choice
giving $a_+(L_0)=0$ satisfies
\begin{equation}\label{linear}
         |z|+\sup_{L_0\le L\le U}(L/U)^P N(L)\le CE .
\end{equation}
\end{proposition}
\begin{proof}
For any $z$ with $a_+(L_0)=0$, estimates \eqref{zlast} and \eqref{init1}--\eqref{init2} give
\[
 |z|\le CE+C(\epsilon_U+U^{-1})|z|.
\]
For large $U$ we absorb the last term on the left. Taking $E=0$ shows that $\ker M=0$. Since $M$ is square, there is a unique $z$ cancelling the terminal moments in the inhomogeneous problem. The same inequality bounds $|z|$ by $CE$, and \eqref{init1} and \eqref{zeroterm} yield \eqref{linear}.
\end{proof}

\subsection{Estimates near the initial time}\label{sec:initial}

We work on the closed Ricci flow before pullback. The last estimate in this subsection is local and also applies on complete noncompact flows. Let $D_U=D\sqrt{\log U}$, $r=(t+T)/T$ and $h_i=T^{-1}H(-T)$. We divide the metric and $H$ by $T$ and denote the rescaled tensor by $h$. Assume that in the initial coordinates on $|x|\le4D_U$ the rescaled metric is uniformly equivalent to $\bs$ and its coefficients in unit coordinate charts are uniformly bounded up to order four. Assume also that the axial coordinates of the initial center are bounded. For fixed $B_{\rm in},d\ge0$, $J_{\rm in}>0$ and $d_0\ge0$, suppose that
\begin{equation}\label{initial}
 \begin{aligned}
 \int_M |h_i|\,e^{-b r_T^2/(2T)}\,\dd\mu_{T^{-1}g(-T)}
 &\le U^{B_{\rm in}}(d_0+|z|),\\
 |\nabla^j h_i|&\le U^{-J_{\rm in}}d_0+C|z|(1+|x|)^d
                 \quad (|x|\le3D_U,\ 0\le j\le2).
 \end{aligned}
\end{equation}
Fix $M_0>0$. Estimating the length of a curve up to its first exit time, we obtain $r_T/\sqrt T\ge c|x|-C$ on $|x|\le3D_U$ and $r_T/\sqrt T\ge cD_U$ outside this cylinder. On the complement we use half the Gaussian exponent to bound the tail. Since $w\le1$, \eqref{initial} gives
\begin{equation}\label{inexplicit}
 N(U)\le C_b(U^{-J_{\rm in}}d_0+|z|)
       +U^{B_{\rm in}}e^{-cbD_U^2}(d_0+|z|).
\end{equation}
For $cbD^2>B_{\rm in}+M_0$ and $J_{\rm in}>M_0$, this gives \eqref{init1} with $E=U^{-M_0}d_0$ for large $U$. Under the center bounds, Proposition~\ref{tail} propagates the estimate over $[U-\log2,U]$ while the flow exists. These integrals are invariant under pullback.

For each $|x|\le3D_U$, the initial ball of a fixed small radius $\rho$ about this point lies in the larger cylinder, with $|\Rm|\le\rho^{-2}$ and volume at least $c\rho^4$. Apply \cite[Theorem~1.2]{Lu} there with $r_0=\rho$. For $2\theta\le(\epsilon_0\rho)^2$, the bound $(\epsilon_0\rho)^{-2}$ on the time-$r$ ball of radius $\epsilon_0\rho$ holds through $2\theta$, or up to any earlier smooth time. Since the metrics decrease in forward time, these balls contain the corresponding smaller initial balls. Integrating the Ricci flow equation there gives uniform metric equivalence for $0\le r\le2\theta$ while the flow exists, with $0<\theta<1/10$ independent of $D,J_{\rm in}$. The bound uses the same $\epsilon_0$ for $0<\epsilon\le\epsilon_0$, hence applies on shorter intervals.

The initial $C^4$ metric bound controls $\nabla^j\Rm$ for $j\le2$. These bounds persist on smaller balls by the Bernstein argument below with distance cutoffs, using the curvature bound to control their Laplacian and time derivative in the barrier sense. Indeed, the evolution equations for the squared norms have the leading term $-2|\nabla^{j+1}\Rm|^2$ and a remainder bounded above by $C(1+|\nabla^j\Rm|^2)$ once lower orders are controlled. Integrating $\partial_r\Gamma=g^{-1}*\nabla\Ric$ controls the connection.

For the derivative estimate, assume the center curve satisfies the bounds in Proposition~\ref{tail} and starts at bounded axial coordinates. With respect to the rescaled metric, its speed is bounded for $0\le r\le2\theta$, so a first exit argument keeps it in a fixed central region. For fixed $A_{\rm in}\ge1$ and $D\ge2A_{\rm in}+10$, each small coordinate ball centered at $|x|\le A_{\rm in}\sqrt{\log U}$ stays within distance $C(1+A_{\rm in}\sqrt{\log U})$ of this curve. Since $sR\le C$ there, $w e^{-br_s^2/s}\ge c U^{-B_3}$ with $B_3$ independent of $D,J_{\rm in}$. By \eqref{onebound} and \eqref{inexplicit}, the local $L^1$ norm of $h$ is bounded by $C U^{B_3}(U^{-M_0}d_0+|z|)$ on each slice.

In particular, the exponent coming from this weight is at most $C b(1+A_{\rm in})^2$. Indeed $s/T\ge1-2\theta$ and the length bound is in the metric divided by $T$. If this exponent is at most $1/2$, we may take $B_3=1$ in \eqref{initialstrong}, since any fixed power of $1+\sqrt{\log U}$ is $o(U^{1/2})$.

Let $A_i=\sup|h_i|$ on this ball. For large $C$, $(e^{-Cr}|h|-A_i)_+$ is a weak heat subsolution with zero initial trace. Its zero extension to $r<0$ with the metric fixed is still a weak subsolution, since the initial trace vanishes. By the local mean value inequality on a fixed time interval and the bound for $A_i$ in \eqref{initial}, we obtain the case $j=0$ of the following estimate, enlarging $B_3$ if needed to absorb logarithms.
\begin{equation}\label{initialstrong}
 \sum_{j=0}^2|\nabla^jh|\le C U^{B_3}(U^{-M_0}d_0+|z|),
 \qquad |x|\le A_{\rm in}\sqrt{\log U},\quad 0\le r\le 2\theta .
\end{equation}
The estimate holds as long as the flow and the center curve are defined. For $j=1,2$, commuting covariant derivatives with the heat operator gives
\[
 (\partial_r-\Delta)|\nabla^jh|^2
 \le -2|\nabla^{j+1}h|^2+C_j\sum_{i=0}^j|\nabla^ih|^2 .
\]
This also holds for $j=0$. For $j\ge1$, we apply the maximum principle to $\xi^2|\nabla^jh|^2+A|\nabla^{j-1}h|^2$ with a spatial cutoff $\xi$. The cross terms are bounded above by $\xi^2|\nabla^{j+1}h|^2+C|\nabla^jh|^2$. For large $A$, the negative term at order $j-1$ absorbs all remaining terms of order $j$. Hence \eqref{initialstrong} follows by induction. For the interior estimates, we also use a cutoff function in time and apply the mean value inequality at order zero.

Suppose $G=G_*$ and $V=0$. Work in the variable $\tau$ and allow multiplication of $h$ by a positive function of time with bounded logarithmic derivative. On two fixed cylinders $\mathcal C'\Subset\mathcal C$, write $v$ for the resulting tensor. If $G$ is uniformly equivalent to $\bs$ with uniform spatial bounds through order $j+2$, then
\[
 \sup_{\tau_i\le\tau\le\tau_f}\|v(\tau)\|_{C^j(\mathcal C')}
 \le C\left(\|v(\tau_i)\|_{C^j(\mathcal C)}
       +\sup_{\tau_i\le\tau\le\tau_f}\|v(\tau)\|_{L^1(\mathcal C)}\right).
\]
Here $C$ is independent of the length of the interval. Indeed, the principal part is $G^{ab}\bar\nabla_a\bar\nabla_b$ and the lower-order coefficients have uniform spatial bounds through order $j$. On the first unit interval, the scalar mean value estimate used in Lemma~\ref{momfinite} applies to the positive part of $e^{-C(\tau-\tau_i)}|v|-\|v(\tau_i)\|_\infty$ extended by zero to earlier times. On subsequent intervals use the interior estimate on backward time cylinders of fixed length. The cutoff derivative argument above on nested spatial cylinders then gives the result. The same local argument applies to the shifted normalization on a noncompact flow in Section~\ref{sec:null}.

The region in \eqref{initialstrong} is defined by the initial chart. In Section~\ref{sec:7.3} we locate the points of the moving cylinder in this chart before applying the estimate and pulling back the covariant derivatives.

\section{Common Killing fields of the ancient solution}\label{sec:4}

\begin{proposition}\label{sym}
Let $(M^4,g(t))$ be a compact $\kappa$-solution asymptotic to the standard shrinking cylinder $\cyl$ and let $Q=(q_1,q_2)$, where $0<q_1\le q_2$. There is an $\SO(3)$-action on $M$ that preserves every $g(t)$ and is conjugate on the central cylinder to the standard action on the spherical factor. If $q_1=q_2$, there is also a commuting $\SO(2)$-action by axial rotations.

Moreover, for any given $D,m$ and $J$, we can choose the coordinates $\Phi_s$ in Section~\ref{sect:gauge} and change them by $O_{C^m}(L^{-J})$ on $|x|\le D\sqrt{\log L}$ so that the new coordinates are equivariant under the action of $\SO(3)$.
\end{proposition}

We cut off the approximate rotations in \eqref{rots} and evolve them from $-T$. We must make their Lie derivatives tend to zero without losing the prescribed rotation in the limit. We use the original harmonic map heat flow coordinates for the evolution and equivariant coordinates only on individual slices.

\subsection{Rotations and translations on the cylinder}
On $\mathcal C=\{|x|\le3\}\times S^2$, we define $\Pi A=(B,C_0)$ for $A=(A^x,A^\omega)$. Here $B$ is the spherical mean of the skew part of $\partial_x A^x(0,\omega)$ and $C_0\omega$ is the $L^2$ projection of $A^\omega(0,\cdot)$ onto spherical Killing fields. We identify $(B,C_0)$ with $(Bx,C_0\omega)$. The dilation field $Z$ satisfies
\begin{equation}\label{projkill}
 [Z,A]^x=x\cdot\partial_x A^x-A^x,\quad
 [Z,A]^\omega=x\cdot\partial_x A^\omega,\quad
 \Pi[Z,A]=0.
\end{equation}
In fact, at $x=0$ the derivative of the first component with respect to $x$ and the second component itself vanish.

We claim that for sufficiently large $L$,
\begin{equation}\label{korn}
 \|A\|_{C^2(\mathcal C)}\le
 C\big(|\Pi A|+L\|\cL_A G\|_{C^1(\mathcal C)}\big),
\end{equation}
with norms taken in $\bs$. Set $D_A=\cL_A G$. Differentiating $\nabla_i A_j+\nabla_j A_i=(D_A)_{ij}$, permuting the indices and commuting the covariant derivatives, we obtain
\begin{equation}\label{prolong}
 \nabla^2 A=\Rm*A+G^{-1}*\nabla D_A,
\end{equation}
with the contraction notation of Section~\ref{sec:moments}. For any block metric $G^\flat=H(x)+(1+w(x))g_S$ and any field $A$, write $\langle\,\cdot\,\rangle_S$ for the spherical average. Then
\begin{equation}\label{verticalmean}
 \tfrac12\langle\tr_{g_S}(\cL_A G^\flat)_{SS}\rangle_S
       =\langle A^x\rangle_S\cdot\partial_x w .
\end{equation}
Indeed, the remaining term is the average of $(1+w)\diver_{g_S}A^\omega$, which is zero.

Suppose that $L_j\to\infty$, $\|A_j\|_{C^2}\le1$ and $L_j\|D_{A_j}\|_{C^1}\to0$. A subsequence converges in $C^1$, hence in $C^2$ by \eqref{prolong}, to a Killing field of the round cylinder. Its flow preserves the two Ricci eigenspaces. Hence the Killing field is of the form $(Bx+a,C_0\omega)$ with $B,C_0$ skew-symmetric. We apply \eqref{verticalmean} to the leading metric in \eqref{exp}. The $C^1$ error is $o(L_j^{-1})$, and $L_j\partial_xw=-x/2$. Multiplying by $L_j$ and letting $j$ tend to infinity, we get $0=-x\cdot a/2$, so $a=0$.

If \eqref{korn} failed, we could take $\|A_j\|_{C^2}=1$ with $\Pi A_j\to0$, contradicting this convergence. The same argument and \eqref{korn} give
\begin{equation}\label{weakkorn}
 \Pi A_j\to b,\quad L_j\|D_{A_j}\|_{C^1}\to0
 \quad\Longrightarrow\quad A_j\to\mathcal R_b\quad\text{in }C^2(\mathcal C),
\end{equation}
where $\mathcal R_b$ is the rotation determined by $b$. For $T_a=(a,0)$, \eqref{exp} gives $\|\cL_{T_a}G\|_{C^1}\le C|a|/L$. Thus $L$ in \eqref{korn} cannot be replaced by $o(L)$.

Suppose that $\partial_t X=\cB_g H$, where $\cB_g H=(\diver_g H-\tfrac12\dd\tr_g H)^\sharp$. Denote $\widehat X=(\Phi_s)_*X$, $h=s^{-1}(\Phi_s)_*H$ and $\mathfrak r(L)=\Pi\widehat X$. Since $\dd t/\dd\tau=s$ and $s(\Phi_s)_*\cB_g H=\cB_G h$, we have
\[
 \partial_L\widehat X=[Y+W[G],\widehat X]-\cB_G h.
\]
By \eqref{exp} and $DW_{\bs}[k]=-\cB_{\bs}k$, we have
\[
 W[G]=-Z/(2L)+E_W,\qquad
 \|E_W\|_{C^2(\mathcal C)}\le C(1+\log L)L^{-2}.
\]
Applying $\Pi$ to the equation for $\widehat X$ and using \eqref{projkill} and \eqref{korn}, we get
\begin{equation}\label{rotprop}
 \begin{aligned}
 |\mathfrak r'(L)|&\le d(L)|\mathfrak r(L)|+Ld(L)\|\cL_{\widehat X}G\|_{C^1}
                       +C\|h\|_{C^2},\\
 d(L)&=C(1+\log L)/L^2.
 \end{aligned}
\end{equation}
The coefficient $d$ is integrable on $[L_0,\infty)$ and $Ld(L)$ is bounded.

\subsection{The heat equation for vector fields}\label{sec:vector}
Fix a generator $K$ as in \eqref{rots}. We use Brendle's evolution equation for vector fields \cite[Corollary~5.2]{Br}. A cutoff of $K$ alone may produce growing modes. We add translations to the initial vector field and a scaling variation to its Lie derivative so that Proposition~\ref{shoot} cancels the three positive moments.

Choose $\delta,b$ by Lemma~\ref{weight} and Proposition~\ref{tail}, then $P\ge2$ by Lemma~\ref{momfinite}. Fix $M_0>P+10$ and $J\ge M_0+3$. Take $D>100$ large enough for the Gaussian tail bound below. Use \eqref{exp} and \eqref{rots} with at least eight derivatives and two extra orders of decay in \eqref{rots}. Fix these coordinates and a sufficiently large $L_0$ before sending $U\ge2L_0$ to infinity. With $T=e^U$, $t_*=-e^{L_0}$ and $D_U=D\sqrt{\log U}$, prescribe
\[
 \widehat X(U)=\chi\left(d_0K+U\sum_{i=1}^2z_i\partial_i\right),
 \qquad d_0\in\{0,1\},\quad z=(z_0,z_1,z_2).
\]
We take coordinates up to radius $5D_U$ and extend the vector field by zero. Here $\chi$ is smooth, one on $|x|\le3D_U$ and zero on $|x|\ge4D_U$, with $|\bar\nabla\chi|\le C/D_U$. On $[-T,t_*]$, let
\begin{equation}\label{vf}
 \partial_tX=\Delta X+\Ric^\sharp X,\qquad
 S_T=(t+T)\partial_tg-g,\qquad H=\cL_Xg+z_0S_T.
\end{equation}
The scale variation $S_T$ (cf. \eqref{variationfull}) satisfies $(\partial_t-\Delta_L)S_T=0$ and $\cB_g S_T=0$ by $\Delta_L g=0$, $\partial_t\Ric=\Delta_L\Ric$ and the contracted Bianchi identity.

The following variation formula also applies to the path of metrics in Section~\ref{sec:7}. Let $k$ solve the linearized Ricci flow and $X$ solve $\partial_t X=\cB_g(k+\cL_Xg)$ with a prescribed initial value. This equation is strictly parabolic since $\cB_g\cL_Xg=\Delta X+\Ric^\sharp X$. Let $B=k+\cL_Xg$. Since the Ricci tensor commutes with pullback, we have
\[
 \partial_t B=-2D\Ric_g[B]+\cL_{\partial_tX}g
 =\Delta_LB-\cL_{\cB_gB}g+\cL_{\partial_tX}g=\Delta_LB.
\]
For $k=0$, this applies to $X$ in \eqref{vf}. Adding $z_0S_T$ gives $\partial_t H=\Delta_L H$ and $\partial_t X=\cB_g H$. Since $S_T(-T)=-g(-T)$, on $|x|\le3D_U$ we have
\[
 h(U)=d_0\cL_K G-z_0G+U\sum_{i=1}^2z_i\partial_iG.
\]
By \eqref{rots} and \eqref{exp}, the first term is bounded in $C^2$ by $U^{-M_0-1}d_0$ and the $C^2$ norms of the other terms are bounded by $C(1+|x|)^d|z|$. The first exit argument in the proof of \eqref{inexplicit} gives $r_T/\sqrt T\ge c|x|-C$ up to $4D_U$. On the annulus where the cutoff function varies, we have $|H(-T)|\le C_D(d_0+U|z|)$ since $|K|\le C(1+D_U)$, and beyond it $|H(-T)|=2|z_0|$.

By volume comparison, the normalized Gaussian mass of $r_T\ge A\sqrt T$ is at most $C_be^{-bA^2/2}$ for $A\ge1$. Thus the annulus contributes at most $C_D(d_0+U|z|)e^{-cbD^2\log U}$. Taking $cbD^2>M_0+3$ and using $w\le1$ and \eqref{onebound}, we obtain
\begin{equation}\label{ancientstart}
 \sup_{T/2\le s\le T}N_b(H,\log s)
 \le C N_b(H,U)\le C(U^{-M_0}d_0+|z|).
\end{equation}
On the support of the cutoff defining the moments, \eqref{exp} gives the leading columns $-\bs,\allowbreak -x_1 g_S/2,\allowbreak -x_2g_S/2$. The constant axial part is orthogonal to the three positive modes, so \eqref{init2} holds with $E=U^{-M_0}d_0$ and $D_0=\operatorname{diag}(-1,-1/2,-1/2)$. Proposition~\ref{shoot} gives invertibility of the terminal matrix for $d_0=0$. For $d_0=1$ it gives a unique $z$ with $a_+(L_0)=0$ and
\begin{equation}\label{symshot}
 |z|\le CU^{-M_0},\qquad N(L)\le CU^{-M_0}(U/L)^P.
\end{equation}

The scale variation contains a factor of $T$, so a polynomial bound in $U$ for $|z_0|$ alone does not control $\cL_Xg$. Let $V_*=\vol_{g(t_*)}M$ and $\mathcal R_*=\int_M R\,\dd\mu_{t_*}>0$. Taking the trace of $H$ at $t_*$ and integrating over $M$, we have
\begin{equation}\label{tracescale}
 \int_M\tr_g H\,\dd\mu_{t_*}
 =-z_0\big(4V_*+2(T-e^{L_0})\mathcal R_*\big),
\end{equation}
where we have used $\int_M\diver X\,\dd\mu_{t_*}=0$. Since the weight in \eqref{norm} has a positive lower bound on the fixed compact time slice, we obtain
\begin{equation}\label{ricremove}
 |z_0|T\le C(L_0)N(L_0)\le C(L_0)U^{P-M_0}.
\end{equation}

Denote $\varepsilon_U=U^{P-M_0}$. We next show that on $\mathcal C$ and a slightly larger cylinder,
\begin{equation}\label{smalllie}
 \|h\|_{C^2}+\|\cL_{\widehat X}G\|_{C^2}
       \le C(L_0)\varepsilon_U L^{-2}.
\end{equation}
Set $\tilde h=U^{M_0-P} L^2 h$. On the cylinder of radius twelve, by \eqref{symshot} and the initial estimates, we have
\[
 \|\tilde h(\tau)\|_{L^1}\le CL^{2-P}\le C,\qquad
 \|\tilde h(-U)\|_{C^2}\le CU^{2-P}\le C
\]
for $-U\le\tau\le-L_0$. The equation for $\tilde h$ has the additional term $-2\tilde h/L$ since $\partial_\tau L=-1$. Here $G=G_*$ and $V=0$. By \eqref{exp}, the coefficients and their spatial derivatives up to order two are bounded. Applying the fixed-cylinder estimate in Section~\ref{sec:initial} with $j=2$ gives the first estimate in \eqref{smalllie}. Since $s^{-1}(\Phi_s)_* S_T=-G-2(t+T)s^{-1}\Ric_G$, it follows from \eqref{ricremove} that
\[
 |z_0|\|s^{-1}(\Phi_s)_*S_T\|_{C^2}
 \le C(L_0)\varepsilon_U(T^{-1}+s^{-1})
 \le C'(L_0)\varepsilon_U L^{-2}.
\]
Combining the two bounds yields \eqref{smalllie}.

Let $D^U_K=\widehat X-K$ and $d_K=\Pi D^U_K$. Since the projection of the initial translation is zero, $d_K(U)=0$. Since $[Y,K]=0$, we have
\[
 \partial_L D^U_K=[Y+W[G],D^U_K]+[W[G],K]-\cB_G h.
\]
As $K$ is a Killing field of $\bs$, we have $[K,W[G]]=DW_G[\cL_KG]$. Thus, by \eqref{rots}, $\|[W[G],K]\|_{C^1}\le CL^{-J}$. Also, $\|\cL_{D^U_K}G\|_{C^2}\le CL^{-J}+C(L_0)\varepsilon_U L^{-2}$. Using \eqref{projkill} and \eqref{korn} as in the proof of \eqref{rotprop}, we get
\[
 |d_K'(L)|\le d(L)|d_K(L)|+CL^{-J}
                        +C(L_0)\varepsilon_U L^{-2},
\]
where we have used $Ld(L)\le C$. Integrating from $U$ to $L$ and using $\int_{L_0}^\infty d(l)\,\dd l<\infty$, we obtain $|d_K(L)|\le CL^{1-J}+C(L_0)\varepsilon_U/L$. Applying \eqref{korn} to $D^U_K$ gives
\begin{equation}\label{nonvanishrot}
 \|\widehat X(L)-K\|_{C^2(\mathcal C)}
 \le CL^{1-J}+C(L_0)\varepsilon_U/L,\qquad L_0\le L\le U.
\end{equation}

Write $X_U=X$, $H_U=H$ and $g^\dagger=g(t_*)$. For fixed $L_1>L_0$ and any integer $j\ge0$, we have
\begin{equation}\label{fixedglobal}
 \sup_{-e^{L_1}\le t\le t_*}
 \big(\|H_U\|_{C^{j+1}}+\|\partial_t X_U\|_{C^j}
           +\|\cL_{X_U}g(t)\|_{C^j}\big)
 \le C_{j,L_0,L_1}\varepsilon_U,
\end{equation}
with norms in $g^\dagger$. Indeed, for $U>L_1+2$, the weight in \eqref{norm} is bounded below on $M\times[-e^{L_1+1},t_*]$. Thus \eqref{symshot} bounds the slice-wise $L^1$ norm of $H_U$ by $C_{L_0,L_1}\varepsilon_U$. The mean value inequality and interior estimates give the first bound. The others follow from $\partial_tX_U=\cB_gH_U$, $\cL_{X_U}g=H_U-z_0S_T$ and \eqref{ricremove}.

At $t_*$, \eqref{nonvanishrot} bounds $X_U,\nabla X_U$ at one fixed point. By \eqref{prolong}, \eqref{fixedglobal} and Gronwall's inequality along minimizing geodesics from this point, both fields are uniformly bounded on the compact manifold. Differentiating \eqref{prolong} gives all higher bounds, hence smooth subsequential convergence to $X_K$ at $t_*$. Integration of $\partial_tX_U$ in \eqref{fixedglobal} gives the same limit on every fixed $[-e^{L_1},t_*]$. Thus $X_K$ is a Killing field for $t\le t_*$. Its flow exists by compactness and preserves the later metrics by Ricci flow uniqueness. Letting $U\to\infty$ at fixed $L\ge L_0$ in \eqref{nonvanishrot} gives $\|(\Phi_s)_*X_K-K\|_{C^2(\mathcal C)} \le CL^{1-J}$, whence
\begin{equation}\label{limitrot}
 \lim_{L\to\infty}\Pi(\Phi_s)_*X_K=K.
\end{equation}
In particular, $X_K$ is nonzero whenever $K$ is nonzero.

\subsection{The common isometry group and equivariant coordinates}\label{sec:group}
\begin{proof}[Proof of Proposition~\ref{sym}]
Fix a coordinate family of the order used in Section~\ref{sec:vector}. Denote the identity component of the common isometry group by $G_0$. Its Lie algebra consists of the time-independent common Killing fields, with the convention that $X$ generates its time-one flow by exponentiation. For such a field \eqref{rotprop} with $H=0$ gives $|\mathfrak r'|\le d(L)|\mathfrak r|$. Since $d$ is integrable, $\mathfrak r$ is bounded and converges. If its limit is zero, then
\[
 |\mathfrak r(L)|\le |\mathfrak r(l)|\exp\Big(\int_L^l d(r)\,\dd r\Big)\longrightarrow0
 \qquad(l\to\infty).
\]
By \eqref{korn} the field vanishes on an open set and hence everywhere. Thus the limiting rotation determines the field uniquely, and $X_K$ depends linearly on $K$. Convergence in $C^2(\mathcal C)$ follows from \eqref{weakkorn}. It extends to each fixed cylinder by applying \eqref{prolong} along axial segments to the difference from the limiting rotation, whose Lie derivative of $G$ tends to zero in $C^1$ there.

The common isometry group is closed in $\operatorname{Isom}(M,g^\dagger)$, so $G_0$ is a compact Lie group. We can write each element as a finite product of exponentials. In the charts each exponential converges in $C^1$ on fixed cylinders to the exponential of the limiting rotation, by continuous dependence of flows. Taking limits gives a homomorphism
\begin{equation}\label{grouprho}
 \rho:G_0\longrightarrow\SO(2)\times\SO(3).
\end{equation}
For a fixed finite product the intermediate limiting trajectories lie in a fixed cylinder. The coordinate expression of the product therefore converges there, independently of the factorization. For a basis $X_1,\ldots,X_d$ of the Lie algebra, products $\prod_i\exp(t_iX_i)$ give coordinates near the identity. Their images are products of the corresponding limiting rotations, proving smoothness and identifying $\dd\rho$ with the injective linear map just obtained.

The kernel of $\rho$ is therefore discrete and, by compactness, finite. Denote it by $K_0$. Choose three nested coordinate balls with convex coordinate images on the central cylinder. For large $L$ all elements of $K_0$ carry the middle ball into the largest and the smallest into the middle, and tend to the identity in $C^1$. On the middle ball the coordinate average $F(y)=|K_0|^{-1}\sum_{a\in K_0}a(y)$ is injective since $\|\dd F-I\|<1/2$. For $y$ in the smallest ball and $b\in K_0$, $F(by)=F(y)$. Injectivity forces $b$ to fix the smallest ball pointwise, hence to be the identity. By \eqref{limitrot} the image contains all spherical rotations and, for $q_1=q_2$, all axial rotations as well.

Fix $D,m,J$. Increase the radius and orders used in Section~\ref{sec:vector} so that \eqref{rots} holds with at least $m+5$ derivatives and exponent $J'\ge J+5$. Apply the construction in this one family of charts for all sufficiently large $L$, obtaining $\rho_\Phi$. For every such choice,
\[
 \rho_\Phi([G_0,G_0])=\{1\}\times\SO(3).
\]
Indeed the axial factor is abelian, and the image contains the full spherical factor, which equals its own commutator subgroup. Since $\rho_\Phi$ is injective, this identifies the same closed connected subgroup $S=[G_0,G_0]$ on $M$. Its identification with $\SO(3)$ differs from a prescribed one by an inner automorphism. One constant spherical rotation of the chart therefore suffices. This leaves its harmonic map heat equation unchanged and preserves two-flow estimates even for different choices of rotation, since each polynomial approximation is spherically invariant. When $q_1=q_2$, the identity component of the center of $G_0$ gives the axial circle.

In the aligned chart let $X_K$ be the field with $\dd\rho_\Phi(X_K)=(0,K)$ and put $D_K=(\Phi_s)_*X_K-K$. The limiting rotation determines $X_K$ uniquely by the injectivity of $\dd\rho_\Phi$. Taking $U\to\infty$ at fixed $L$ in \eqref{nonvanishrot} gives
\[
 \|D_K\|_{C^2(\mathcal C)}\le CL^{1-J'},\qquad
 \cL_{D_K}G=-\cL_K G .
\]
Choose a parallel frame along an axial segment. By \eqref{prolong}, the rate of increase of $|D_K|+|\nabla D_K|$ per unit length is at most $C(|D_K|+|\nabla D_K|)+CL^{-J'}$ for $|K|\le1$ on the sphere. The length of the segment is bounded by $C(D+1)\sqrt{\log L}$. Since $\exp(C(D+1)\sqrt{\log L})=L^{o(1)}$, applying Gronwall's inequality and differentiating \eqref{prolong} successively, we obtain
\begin{equation}\label{growingrot}
 \|D_K\|_{C^{m+2}(|x|\le D\sqrt{\log L}+4)}
 \le C_{D,m,J} L^{-J-1}.
\end{equation}
Every spherical rotation is generated in unit time by a field of angular speed at most $\pi$, for which \eqref{growingrot} is uniform by linearity. The order zero estimate keeps trajectories in the larger cylinder. Differentiating the flow equations successively and applying Gronwall's inequality at each order gives a difference $O_{C^{m+1}}(L^{-J-1})$ between the two actions on $|x|\le D\sqrt{\log L}+3$.

Let $O$ be the preimage of the open cylinder of radius $D\sqrt{\log L}+2$. Then $O'=\bigcap_{a\in\SO(3)}aO$ is open since its complement is the image of the compact set $\SO(3)\times(M\setminus O)$. It contains the preimage of the cylinder of radius $D\sqrt{\log L}+1$. Embedding $S^2$ in $\IR^3$, define the averaged map on $O'$
\[
 \Psi_s(y)=\int_{\SO(3)}a^{-1}\Phi_s(ay)\,\dd a,
\]
where the rotations on $M$ are identified using $\rho_\Phi$ and the measure is normalized Haar measure. In the original chart the averaged map is $O_{C^{m+1}}(L^{-J-1})$ from the inclusion into $\IR^2\times\IR^3$ throughout $O'$, by the uniform action estimate on the larger cylinder. The spherical component therefore has length at least $1/2$. Normalization to length one commutes with the action, so Haar invariance gives an equivariant map.

Write $R=D\sqrt{\log L}$. Any preimage in $O'$ of the radius-$R$ cylinder has original coordinates of radius less than $R+1/2$. The larger cylinder of radius $R+1$ still lies in $O'$. Around any target point take a product coordinate ball of fixed small radius inside $|x|<R+1$. In this ball the new chart composed with the old inverse has the form $z\mapsto z+e(z)$ with $\|e\|_{C^1}=o(1)$. The equation for a preimage of the center is a contraction on the concentric half ball, and every preimage lies there by the order zero estimate. Differentiating the inverse identity gives the same $O_{C^m}(L^{-J})$ bound for the inverse change.

For equal parameters we may also average over $\SO(2)\times\SO(3)$, with the axial action prescribed by $\rho_\Phi$. The preceding field and flow estimates apply to both generators since \eqref{rots} holds for the axial rotation as well.
\end{proof}

\subsection{Axial rotations when the two parameters are different}\label{sec:rotations}
\begin{proposition}\label{axgap}
Under the assumptions of Proposition~\ref{sym}, let $\lambda_1\le \lambda_2$ be the two smallest eigenvalues of $G^{-1}\Ric_G$ at $(0,\omega)$. Then there exists a constant $\delta_\infty\ge0$ such that
\begin{equation}\label{splitric}
 \lim_{L\to\infty}L^2(\lambda_2-\lambda_1)
 =\frac{\delta_\infty}{2\sqrt2},\qquad
 \delta_\infty=0\quad\Longleftrightarrow\quad q_1=q_2.
\end{equation}
Let $J_0$ be the rotation through $\pi/2$ in the axial plane. If $q_1<q_2$, then for $k=1,2$ and sufficiently large $L$, we have
\begin{equation}\label{axinf}
 cL^{-2}\le \inf_{\Pi A=(J_0,0)}\|\cL_A G\|_{C^k(\mathcal C)}
                  \le CL^{-2},
\end{equation}
where the infimum is taken over all smooth vector fields in a neighborhood of $\mathcal C$. Moreover,
\[
 G_0\simeq
 \begin{cases}
 \SO(3),&0<q_1<q_2,\\
 \SO(2)\times\SO(3),&0<q_1=q_2.
 \end{cases}
\]
\end{proposition}

\begin{proof}
In a fixed orthonormal basis, we write the matrix solution of Appendix~\ref{app:comparison} as $\mathcal U(-L)=-\operatorname{diag}(u_1,u_2)$. Let $v_i=1/u_i$ as in Section~\ref{sect:gauge}. Subtracting the two equations, we have
\begin{equation}\label{vgap}
 (v_1-v_2)'=(u_1^2+u_2^2)(v_1-v_2)+2(u_1-u_2)
            =(u_1-u_2)^2(v_1-v_2).
\end{equation}
Since $u_i=O(L^{-1})$, the coefficient is integrable. Hence $v_1-v_2$ has a finite limit $d_\infty$, which vanishes if and only if $u_1\equiv u_2$. By the equivariance and injectivity of $Q_2$ in Appendix~\ref{app:comparison}, this is equivalent to $q_1=q_2$. Set $\delta_\infty=|d_\infty|$. Since $v_i/L\to\sqrt2$, we get
\[
 L^2(u_1-u_2)=-L^2u_1u_2(v_1-v_2)\longrightarrow-d_\infty/2.
\]

Use the spherically symmetric polynomial approximation $G^\flat=H+(1+w)g_S$ from \eqref{eq:blspace}, with error $O_{C^3}(L^{-5})$ on $\mathcal C$. Equation~\eqref{eq:blsecond} and the negative mode computed immediately after it give
\begin{equation}\label{spherequad}
 w=c_L+\ell_L\cdot x+\frac{x^{\mathsf T}C x}{2\sqrt2}
      +O_{C^3}(L^{-3}),\qquad
 C=\mathcal U(-L)+O(L^{-3}).
\end{equation}
Indeed, the positive spherical trace modes have degree at most one, and the second-order contribution from the negative modes is purely axial. Here $\ell_L=O(L^{-2})$. Also $H=I-C/\sqrt2+O_{C^3}(L^{-2})$ by the same expansion. Since $C^\circ=C-\tfrac12(\tr C)I=O(L^{-2})$, the field $K=(J_0x,0)$ gives the upper bound in \eqref{axinf}.

At $x=0$, we have $\dd w=O(L^{-2})$ and $\partial H=O(L^{-2})$. By the warped product formula, the axial block of the Ricci endomorphism satisfies
\begin{equation}\label{axialblock}
 \left(K_H I-\frac{H^{-1}\nabla_H^2w}{1+w}
 +\frac{H^{-1}(\dd w\otimes\dd w)}{2(1+w)^2}\right)^\circ
 =-\mathcal U(-L)^\circ/\sqrt2+o(L^{-2}) .
\end{equation}
The mixed blocks of the Ricci endomorphism of $G$ are $O(L^{-5})$ and the spherical block tends to $I/2$. Passing to an orthonormal frame changes the leading trace-free term by $o(L^{-2})$, giving \eqref{splitric}.

For the lower bound let $\Pi A=(J_0,0)$ and
$e=\|\cL_A G\|_{C^1}\le L^{-2}$, since larger errors already suffice.
By \eqref{korn}, $\|A\|_{C^2}\le C$. Set $V=\langle A^x\rangle_S$.
The averaged axial block gives $\|\cL_V H\|_{C^1}\le C(e+L^{-5})$.
Since $H$ differs from a spatially constant scalar multiple of $I$ by
$O_{C^2}(L^{-2})$, we get $\|\cL_V I\|_{C^1}=O(L^{-2})$.
Flat prolongation \eqref{prolong} bounds $\partial^2 V$ by the
same order. The skew part of $\partial V(0)$ is $J_0$, whence
\[
                V=J_0x+V(0)+O(L^{-2}).
\]
By \eqref{verticalmean}, $\|V\cdot\partial w\|_{C^0}\le C(e+L^{-5})$.
To extract the mixed coefficient apply the functional
\[
  \mathcal D f=\tfrac14\sum_{\epsilon_1,\epsilon_2=\pm1}
       \epsilon_1\epsilon_2 f(\epsilon_1,\epsilon_2)
\]
to $V\cdot\partial w$. It annihilates affine functions and the squares $x_1^2,x_2^2$, and sends $x_1x_2$ to one. By \eqref{spherequad}, the term $V(0)\cdot\partial w$ is affine up to $O(L^{-3})$. The $O(L^{-2})$ remainder in $V$ also contributes only $O(L^{-3})$. The mixed term from $J_0x\cdot Cx/\sqrt2$ therefore gives
\[
             |C_{22}-C_{11}|/\sqrt2\le C_* e+O(L^{-3}).
\]
The left side times $L^2$ tends to $\delta_\infty/(2\sqrt2)>0$ when
$q_1<q_2$, as required in \eqref{axinf}.

Finally, suppose that a common Killing field $X$ has a nonzero limiting axial rotation. Write $\Pi\widehat X=(b_1J_0,B_2)$. Then $|b_1|$ is bounded away from zero and $B_2$ is bounded for large $L$. In coordinates satisfying \eqref{rots} with $J\ge5$, the field $A=(\widehat X-(0,B_2\omega))/b_1$ satisfies $\Pi A=(J_0,0)$ and $\|\cL_A G\|_{C^2}=O(L^{-5})$, contradicting \eqref{axinf} when $q_1<q_2$.
Now \eqref{grouprho} and Proposition~\ref{sym} give the asserted group.
\end{proof}

The axial reflections are discrete symmetries when $q_1<q_2$. Their existence follows from full-rank uniqueness in Section~\ref{sec:9}.

\section{Geometry of the spherical orbits}\label{sec:5}
\subsection{The orbit space}
For the deformation in Section~\ref{sec:6} we need to show that the orbit space is a disk, with spherical orbits over the interior and a circle of fixed points over the boundary. We first exclude exceptional $\mathbb{RP}^2$ orbits. The same obstruction excludes a quotient of the asymptotic cylinder in Section~\ref{sec:shrinker}.

\begin{lemma}\label{rp}
Let $M$ be a closed four-dimensional manifold with $H^2(M;\F)=0$. Then there is no smooth embedding of $\mathbb{RP}^2$ in $M$ with normal bundle $\mathbf1\oplus\gamma$, where $\gamma$ is the tautological line bundle over $\mathbb{RP}^2$.
\end{lemma}
\begin{proof}
Suppose that such an embedding exists. Let $A$ be a closed tubular neighborhood, $Y=\partial A$, $B=M\setminus\operatorname{int}A$. We use coefficients in $\F$. Let $x$ be the pullback of $w_1(\gamma)$ to $Y$, and $u$ the Poincar\'e dual of the positive unit section of the trivial summand. Its normal bundle in $Y$ is $\gamma$, so both $u$ and $x$ restrict to $w_1(\gamma)$ on the section. It follows that $x^3=0$ and $u^3,xu^2,x^2u$ each evaluate to one on $[Y]$.

The Mayer--Vietoris sequence gives a surjection $H^1(A)\oplus H^1(B)\to H^1(Y)$. Since the first image is spanned by $x$, either $u$ or $u+x$ extends to $B$. Both cubes evaluate to one on $[Y]$, which is impossible since $Y=\partial B$.
\end{proof}

Consider a four-dimensional $\kappa$-solution on $M$ with backward tangent flow $\cyl$ and full-rank quadratic mode. By Corollary~\ref{compactness}, $M$ is closed and simply connected. We first prove a lower bound for the curvature operator that will also be used in the deformation of Section~\ref{sec:6}.

In the original harmonic map heat flow coordinates, let $\lambda_1\le\cdots\le\lambda_6$ be the curvature operator eigenvalues of $G(\tau)$. For fixed $D>0$ and $R_0=D\sqrt{\log U}$ we claim that
\begin{equation}\label{centralpos}
 \lambda_1(-U)\ge c U^{-2}\qquad (|x|\le R_0)
\end{equation}
for sufficiently large $U$. To see this, we use \eqref{exp} on the larger cylinder $|x|\le 6R_0/5$ for $-U-1\le\tau\le-U$. The leading metric there is a warped product with flat horizontal part. Differentiating the square root of the spherical coefficient twice, we see that the four mixed eigenvalues are $(1+o(1))/(4U)$. The vertical curvature tends to $1/2$. The remainder is $o_{C^2}(U^{-1})$ uniformly. Thus $0\le\lambda_1=o(U^{-1})$ and $\lambda_2\ge1/(8U)$. In particular, $\lambda_1$ is smooth.

Set $Z_*=Y+W[G]$. By Hamilton's curvature evolution equation in the normalization of \cite[(2.3)]{BCW}, in an orthonormal eigenbasis $E_1,\ldots,E_6$ of $\mathfrak{so}(4)$ we have
\begin{align*}
 (\partial_\tau-\Delta_G+Z_*+1)\lambda_1
 &\ge 2\lambda_1^2+\sum_{a,b}\lambda_a\lambda_b
             \langle [E_1,E_a],E_b\rangle^2
 \ge c_0 U^{-2}.
\end{align*}
Here $Z_*$ acts by directional differentiation. The transport and zeroth-order terms on the left come from $-\cL_{Z_*}G+G$ in the rescaled metric equation. In a metric-compatible frame, the smallest eigenvalue is a concave function of the matrix, giving the stated direction of the first inequality.

The terms with $a=1$ or $b=1$ vanish by invariance of the inner product. The sum of squares without the eigenvalue factors is $\|\operatorname{ad}_{E_1}\|_{\rm HS}^2$. For the inner product $-\operatorname{tr}(XY)/2$ this sum equals four. Indeed, the bilinear form $\sum_a\langle[X,E_a],[Y,E_a]\rangle$ is invariant under orthogonal conjugation. Conjugating by diagonal sign matrices shows that distinct coordinate rotations are orthogonal for this form. Each coordinate rotation has a bracket of norm one with four of the six coordinate rotations and commutes with the other two. We may therefore take $c_0=1/16$.

Let $\chi(x/R_0)$ be a nonnegative smooth cutoff equal to one on $|x|\le R_0$ and supported in $|x|<6R_0/5$. The quantity $(-\Delta_G+Z_*)\chi(x/R_0)$ is bounded independently of $U$ since $|Z_*|\le C(1+|x|)$. For a sufficiently small fixed $\delta>0$, the function $\delta U^{-2}(\tau+U+1)\chi(x/R_0)$ is a lower barrier with zero initial and lateral boundary data. Comparison gives \eqref{centralpos}. By \cite[Theorem~A.7]{KL}, the image of the curvature operator is parallel on each time slice and its rank is nondecreasing in time. Letting $U\to\infty$, we conclude that the curvature operator is positive everywhere at each time.

For a harmonic two-form $\xi$ on a closed four-manifold with nonnegative curvature operator, the integrated Weitzenb\"ock formula reads
\[
 0=\int_M\left(|\nabla\xi|^2+
     \sum_{a=1}^6\lambda_a |E_a\cdot\xi|^2\right)\dd\mu,
\]
where the dot denotes the infinitesimal orthogonal action on forms. In particular, $\xi$ is parallel. If the curvature operator is positive at one point, then $\xi$ there is fixed by $\SO(4)$, so it vanishes. It follows in our case that $b_2(M)=0$. As $H_1(M;\mathbb Z)=0$, integral duality and the universal coefficient theorem imply that $H_2(M;\mathbb Z)$ is free of rank $b_2(M)$, hence $H^2(M;\F)=0$.

Let $G=\SO(3)$ be the group in Proposition~\ref{sym} and let $K=\SO(2)$ be the stabilizer of a point on a central spherical orbit. The central cylinder identifies $K$ as the principal isotropy group. Every stabilizer contains a conjugate of $K$. Since $\mathfrak{so}(2)$ is maximal in $\mathfrak{so}(3)$, the other possibilities up to conjugacy are $N_G(K)\simeq\mathrm O(2)$ and $G$.

An $N_G(K)$-orbit would be $\mathbb{RP}^2$. The $K$-action on the normal slice must be trivial, since otherwise nearby orbits would have dimension three. A half turn about a perpendicular axis represents the nontrivial coset of $N_G(K)/K$ and acts on $\mathfrak{so}(3)/\mathfrak{so}(2)$ by reflection. It preserves the orientation of $M$ by connectedness of $G$, so it also acts by reflection on the normal slice. The normal bundle is therefore $G\times_{N_G(K)}(\mathbf1\oplus\operatorname{sgn})\simeq\mathbf1\oplus\gamma$ via the double cover $G/K\to G/N_G(K)$, contrary to Lemma~\ref{rp}.

At a fixed point, the tangent representation is faithful since an isometry is determined by its value and differential at one point. Thus the representation is $\IR\oplus\IR^3$ with the standard action on $\IR^3$, the only nontrivial irreducible real representation of dimension at most four. By the slice theorem, the quotient is a smooth surface with boundary near the image of the fixed point. On the principal part, by invariance, we can write the metric locally as
\begin{equation}\label{warp}
 g=h+u^2\sph,\qquad u>0,
\end{equation}
where $h$ is the quotient metric and $u$ is the orbit radius. The horizontal, mixed and vertical blocks of the curvature operator are given by
\begin{equation}\label{curv}
 K_h,\qquad -u^{-1}\nabla_h^2u\quad\text{(twice)},\qquad
 (1-|\nabla_hu|^2)/u^2,
\end{equation}
respectively. In particular, $K_h>0$, $\nabla_h^2u<0$ and $|\nabla_hu|<1$.

The boundary is nonempty since $u$ has no interior minimum. Local sections exist by the slice theorem, using a fixed normal ray at the boundary. We lift a loop piecewise, matching consecutive lifts by group elements, and join the endpoints in their common connected orbit. A contraction of the resulting loop in $M$ projects to a contraction of the original loop. The quotient is thus a compact simply connected surface with boundary, hence a disk $\Omega$, whose boundary is the fixed circle.

The bundle of principal orbits over the contractible interior is trivial. Its equivariant transitions in $N_G(K)/K\simeq\Z/2$ act by the identity or the antipodal map, so \eqref{warp} holds globally with the prescribed central coordinates. Equivariant normal frames along the fixed circle differ by $\pm I$, since their transitions commute with $\SO(3)$. Since both $M$ and the circle are orientable, so is the normal bundle. Oriented frames remove the sign ambiguity, and one antipodal change if needed matches the spherical coordinates on the connected overlap.

Let $\vartheta$ be a local coordinate on the fixed circle, $R$ the normal distance and $Y=R\omega$ the normal coordinates. By the Gauss lemma and rotation invariance, we have
\begin{equation}\label{axisparity}
 \begin{aligned}
 h&=\dd R^2+\beta(R^2,\vartheta)\dd\vartheta^2,\qquad &&\beta(0,\vartheta)>0,\\
 u&=R\,b(R^2,\vartheta), &&b(0,\vartheta)=1.
 \end{aligned}
\end{equation}
A half turn reverses a signed normal axis. The coefficients along the circle and in a transverse unit Cartesian direction are therefore smooth and even. The latter coefficient is $u^2/R^2$ and equals one at zero, which gives \eqref{axisparity}. Thus $h$ doubles smoothly across its geodesic boundary, $u$ extends oddly and $\int_\Omega K_h\,\dd\mu_h=2\pi$ by Gauss--Bonnet.

\subsection{An area estimate on the orbit space}\label{sec:strip}

\begin{lemma}\label{strip}
Let $(\Omega,H)$ be a smooth compact surface with boundary and let $v$ be continuous on $\Omega$, zero on $\partial\Omega$ and smooth and positive in the interior. Fix $0<v_*<\max v$. On $0<v\le v_*$ suppose that
\[
     0<|\nabla_H v|\le1,\qquad \nabla_H^2v(E,E)\le0\quad\text{for }E\perp\nabla_Hv .
\]
If every component of $\{v=v_*\}$ has length at least $v_*/4$, then for $0<v(y)\le v_*$ we have
\begin{equation}\label{striparea}
 |B_H(y,v(y)/4)|_H\ge v(y)^2/64 .
\end{equation}
\end{lemma}
\begin{proof}
On the specified band let $N=-\nabla_Hv/|\nabla_Hv|$ and let $E$ be a unit tangent vector to a regular level curve. Since $|N|=1$, we have
\begin{equation}\label{stripdiv}
 \diver_H N=\ip{\nabla_E N}{E}_H
       =-\frac{\nabla_H^2v(E,E)}{|\nabla_Hv|}\ge0 .
\end{equation}
The flow of $N/|\nabla_Hv|$ decreases $v$ at unit speed and identifies any two regular levels through the compact band between them. Each component is a circle by compactness and regularity, and this flow matches the components at different heights. By \eqref{stripdiv}, the logarithmic derivative of the length element along this flow is $\diver_H N/|\nabla_Hv|\ge0$. Hence each component of every level $0<a\le v_*$ has length at least $v_*/4$.

Let $a=v(y)$ and choose a unit-speed arc $\beta$ on the corresponding level curve such that $\beta(0)=y$, $|\ell|\le a/16$. Denote by $\phi_r$ the flow of $N$ for $0\le r\le a/8$. The map $(\ell,r)\mapsto\phi_r(\beta(\ell))$ is well defined since $v\ge7a/8$ along the flow and is injective since uniqueness of integral curves and strict decrease of $v$ preclude a second intersection with the starting level. Its Jacobian equals one initially and satisfies $\partial_rJ=(\diver_HN)J\ge0$. The image lies within $a/16+a/8<a/4$ of $y$ and has area at least $(a/8)^2$, proving \eqref{striparea}.
\end{proof}

\begin{remark}\label{stripcenter}
Take $v_*=\sqrt2$. If $\{v>v_*\}\subset\{|x|<3\}$ and $I/4\le H\le4I$, $v\le2$ on $|x|\le4$, then for $v(y)>v_*$ the ball $B_H(y,v(y)/4)$ contains the Euclidean disk of radius $v(y)/8$ about $y$. Its area is thus at least $c\,v(y)^2$, independently of any lower bound for $|\nabla_Hv|$.
\end{remark}

\subsection{Estimates on the central cylinder}
Let $U=\log T$ and divide the metric at time $-T$ by $T$. For any fixed $D>0$, in the equivariant coordinates of Proposition~\ref{sym} on $|x|\le D\sqrt{\log U}$, it follows from \eqref{exp} that
\begin{equation}\label{mixed}
 \begin{aligned}
 u&=\sqrt2\left(1-\frac{|x|^2-4}{8U}\right)
 +O_{C^3}\bigl((1+|x|)^d(1+\log U)/U^2\bigr),\\
 -\nabla_h^2 u&\ge cU^{-1}h .
 \end{aligned}
\end{equation}
The spherical action is standard in these coordinates, so $h$ is the horizontal block in \eqref{warp}. The coordinate changes are made on individual slices only. Applying \eqref{centralpos} on a slightly larger cylinder before this change of coordinates and then using \eqref{curv}, we obtain
\begin{equation}\label{Klower}
 K_h\ge c_0 U^{-2}.
\end{equation}
We have decreased $c_0>0$ if necessary.

Comparing the value of $u$ at the origin with its values on $|x|=1/4$ in \eqref{mixed}, we see that $u$ has a local maximum at some point $o$ with $|x(o)|<1/4$. Any two interior points can be joined by a minimizing geodesic in the interior. To see this, take a minimizing geodesic in the double. If it crosses the boundary transversely, folding it back gives a minimizing curve with a corner. If it is tangent to the boundary, it lies entirely in the boundary by uniqueness of geodesics. Both cases are impossible. By the strict concavity of $u$, $o$ is the unique critical point of $u$ and $u$ attains its maximum at $o$.

Since the Hessian at $o$ is negative definite, the level curves near the maximum are circles. The same is true of all the regular level curves in the interior by the normalized gradient flow.

\section{A deformation preserving the central cylinder}\label{sec:6}

\begin{proposition}\label{path}
Let $(M_i,g_i(t))$, $i=1,2$, be compact simply connected $\kappa$-solutions with standard tangent cylinder $\cyl$ and the same full-rank invariant $Q$. For any fixed $D,J>0$ and $U=\log T$ sufficiently large, there exist a diffeomorphism $I_U:M_1\to M_2$ and a continuous, piecewise smooth path of metrics $k_\lambda$, $0\le\lambda\le1$, on $M_1$ joining $T^{-1}g_1(-T)$ to $T^{-1}I_U^*g_2(-T)$. The subdivision of $[0,1]$ can be chosen independently of $T$. On each closed subinterval, with one-sided derivatives at the endpoints, the following conclusions hold.
\begin{enumerate}
\item The curvature operator is nonnegative and is positive on the central cylinder. Moreover, $\nu(k_\lambda)\ge-A$, where $A$ is independent of $U,D$ and $J$.
\item In the initial cylindrical coordinates of the first solution, on $|x|\le5D\sqrt{\log U}$ we have $\|\partial_\lambda k_\lambda\|_{C^6}\le U^{-J}$, and all the metrics have the same first-order term as in \eqref{exp}.
\item $\|\partial_\lambda k_\lambda\|_{L^1(k_\lambda)}\le U^2$.
\end{enumerate}
\end{proposition}

On each orbit disk we decrease the orbit radius near the boundary, moving the fixed circle to an interior level curve of the original radius. At the end of the deformation the metric depends only on the geometry of a slightly larger central cylinder. It therefore suffices to match the two metrics on this cylinder before deforming them.

\subsection{Deformation of the orbit radius}\label{sec:deform}
Increasing $D$ if necessary, we may assume that $D\ge2$. On each of the two orbit spaces, let $\Lambda=200(D+1)^2$ and set
\[
b^2=2-\Lambda(\log U)/U,\qquad \epsilon=\Lambda(\log U)/(10U).
\]
We take the cylindrical coordinates on $|x|\le5\sqrt{\Lambda\log U}$, increasing the order of approximation if necessary. Let $U$ be sufficiently large so that $0<\epsilon<1/10$. Denote by $\psi$ the convolution of $(b^2-z)_+$ with a nonnegative smooth even function of integral one, obtained by rescaling a fixed mollifier to have support in $[-\epsilon,\epsilon]$. Then $-1\le\psi'\le0$ and $\psi''\ge0$.

Write $f=u$ for the original orbit radius and $v$ for the new one. For $0\le\eta\le1-\epsilon$, define
\begin{equation}\label{F}
 \begin{aligned}
 f&=F_\eta(v)=\sqrt{v^2+\eta\psi(v^2)},\qquad &c_\eta&=F_\eta(0),\\
 h_\eta&=h+\dd v^2-\dd f^2, &k_\eta&=h_\eta+v^2\sph ,
 \end{aligned}
\end{equation}
where $\dd v^2=\dd v\otimes\dd v$ and similarly for $\dd f^2$. We retain $\{f\ge c_\eta\}$ and collapse each boundary orbit to a point. The metric is fixed where $f^2\ge b^2+\epsilon$.

For $v^2\le b^2-\epsilon$ we have $F_\eta(v)^2=\eta b^2+(1-\eta)v^2$. This explains the change in the base metric. For $\eta>0$ the level $f=c_\eta$ is regular and $F_\eta'(v)\to0$ as $v\downarrow0$. Keeping $h$ fixed would give $|\nabla_hv|=|\nabla_h f|/F_\eta'(v)\to\infty$, making the vertical sectional curvature negative by \eqref{curv}.

For $\rho=\sqrt{\Lambda\log U}$, \eqref{mixed} gives $f^2=2-(|x|^2-4)/(2U)+o(U^{-1})$ on $|x|\le4\rho$. Hence $f^2>b^2+\epsilon$ on $|x|\le6D\sqrt{\log U}$ and $f^2<c_{1-\epsilon}^2=(1-\epsilon)b^2$ on $|x|=3\rho$. Since $f$ is strictly decreasing along minimizing geodesics from $o$, the disk retained at the end of the deformation is contained in $|x|<3\rho$. Also $\partial_r f\le-cr/U$ for $r=|x|\asymp\rho$ in this cylinder.

For $F=F_\eta$ and $v>0$, a direct computation gives
\[
 F'=\frac{v(1+\eta\psi')}{F},\qquad
 F''=\frac{\eta(1+\eta\psi')(\psi-v^2\psi')+2\eta v^2F^2\psi''}{F^3},
\]
where $\psi$ and its derivatives are evaluated at $v^2$. It follows that $0<F'\le1$ and $F''\ge0$. For fixed $v$, $F$ is nondecreasing and $F'$ is nonincreasing in $\eta$. Writing $v=V(f)$, we have $V'\ge1$ and $V''\le0$. Denote
\[
 P=V'^2-1,\qquad d=|\nabla_h f|^2,\quad
 \mathcal D=1+Pd,\qquad H_f=\nabla_h^2 f .
\]
On $\{P>0\}$ realize $h_\eta=h+P\dd f^2$ as the metric induced by the graph of $q=w(f)$ in $(\Omega,h)\times\IR$, with $w'=\sqrt P$. Since $V''\le0$,
\[
 \nabla_h^2q=\sqrt{P}\,H_f+\frac{V'V''}{\sqrt P}\dd f^2\le0 .
\]
The unit normal $(-\nabla_h q,1)/\sqrt{\mathcal D}$ gives second fundamental form $\nabla_h^2q/\sqrt{\mathcal D}$. The Gauss equation yields
\[
 K_{h_\eta}=\frac{K_h}{\mathcal D}
       +\frac{\det_h\nabla_h^2q}{\mathcal D^2}
       \ge\frac{K_h}{\mathcal D}.
\]
Restricting the ambient function $V(f)$ to the graph gives
\[
 \nabla_{h_\eta}^2 v=V'H_f+V''\dd f^2
       -\frac{V'\sqrt P\,d}{\mathcal D}\nabla_h^2q,\qquad
 |\nabla_{h_\eta}v|^2=\frac{V'^2d}{\mathcal D}.
\]
Substitution gives
\begin{equation}\label{Hess}
 \nabla_{h_\eta}^2 v
 =\frac{V'}{\mathcal D}\nabla_h^2 f
 +\frac{V''(1-d)}{\mathcal D}\dd f^2,\qquad
 1-|\nabla_{h_\eta}v|^2=\frac{1-d}{\mathcal D}.
\end{equation}
These identities and the curvature bound hold directly in the interior of $\{P=0\}$ and by continuity at its boundary for $v>0$. Since $0\le d<1$ and $H_f<0$, we have $\nabla_{h_\eta}^2v<0$ in the interior and $\Rm(k_\eta)\ge0$ by \eqref{curv}.

We now put all the metrics on a fixed manifold. Fix $\sqrt{b^2+\epsilon}<b_+<\max f$ and extend an angular coordinate $\vartheta$ on the fixed circle along the flow of $\nabla_h f/|\nabla_h f|^2$ up to $f=b_+$. On the original band use $v=f$ as the radial coordinate. The map
\[
 (v,\vartheta,\omega)\longmapsto (F_\eta(v),\vartheta,\omega),\qquad 0<v<b_+,
\]
identifies this band with $c_\eta<f<b_+$ and is the identity near $b_+$. At the collapsed circle use $(\vartheta,Y)$ with $Y=v\omega\in\IR^3$. At $\eta=0$ these coordinates agree with the original smooth structure. Indeed, $f/R$ is smooth in $(R^2,\vartheta_{\rm old})$ and equals one at $R=0$ by \eqref{axisparity}. Reflection in the double preserves the unoriented gradient curves, so $\vartheta$ is smooth in the same variables and equals $\vartheta_{\rm old}$ at $R=0$. The identification thus extends by the identity in $(\vartheta,Y)$.

Writing $F=F_\eta(v)$, the original and pulled-back base metrics on the open band are
\[
 \begin{aligned}
 h&=a(f,\vartheta)^2\dd f^2+B(f,\vartheta)^2\dd\vartheta^2,\\
 h_\eta&=A_\eta^2\dd v^2+B(F,\vartheta)^2\dd\vartheta^2,\\
 A_\eta^2&=1+(a(F,\vartheta)^2-1)F'^2 .
 \end{aligned}
\]
Since $a=|\nabla_h f|^{-1}$, we have $a\ge1$. By the concavity of $f$ and the identities
\[
 \partial_f|\nabla_h f|^2=\frac{2H_f(\nabla_h f,\nabla_h f)}{|\nabla_h f|^2},
 \qquad
 \partial_f(B^2)=\frac{2H_f(\partial_\vartheta,\partial_\vartheta)}{|\nabla_h f|^2},
\]
we obtain $a_f\ge0$ and $B_f\le0$.

By the same reflection symmetry, $a^2$ and $B^2$ are smooth even functions of the signed variable $f$, with $a(0,\vartheta)=1$. Set
\[
 \mathfrak a(z,\vartheta)=\frac{a(\sqrt z,\vartheta)^2-1}{z},\qquad
 \mathfrak b(z,\vartheta)=B(\sqrt z,\vartheta)^2 .
\]
Both functions extend smoothly to $z=0$ since every smooth even function of $f$ is smooth in $f^2$ and $a^2-1$ vanishes at zero. Moreover, $\mathfrak a\ge0$ and $\mathfrak b>0$.

Put $Q_\eta(z)=z+\eta\psi(z)$. In the coordinates $(\vartheta,Y)$ we have
\begin{equation}\label{fixedcap}
 \begin{aligned}
 k_\eta={}&|\dd Y|^2+\mathfrak b(Q_\eta(|Y|^2),\vartheta)\,\dd\vartheta^2\\
 &+\mathfrak a(Q_\eta(|Y|^2),\vartheta)
          Q_\eta'(|Y|^2)^2\left(\sum_{i=1}^3Y_i\dd Y_i\right)^2 .
 \end{aligned}
\end{equation}
Indeed, $FF'=vQ_\eta'(v^2)$ gives $A_\eta^2-1=v^2 Q_\eta'(v^2)^2\mathfrak a(Q_\eta(v^2),\vartheta)$. Together with $\dd v^2+v^2\sph=|\dd Y|^2$, this identity gives \eqref{fixedcap}. Although $F_\eta(0)=b\sqrt\eta$, the coefficients in \eqref{fixedcap} are jointly smooth in $(\eta,\vartheta,Y)$ even at $\eta=0$, $Y=0$. The metric is positive definite at $Y=0$ since $\mathfrak b>0$. Nonnegativity of the curvature operator there follows by continuity.

\subsection{The length of the path}
Put $b_c=\sqrt{b^2+\epsilon}$. On the support of the deformation, we have $v\le F_\eta(v)\le b_c$. We claim that, for $0<f\le b_c$,
\[
 a\le C U/\rho,\qquad \mathcal L(f):=\int B(f,\vartheta)\,\dd\vartheta
                 \le C U/\rho .
\]
Indeed, $f>b_c$ on $|x|\le\rho$ by \eqref{mixed}. A minimizing geodesic from the maximum point to $\{f\le b_c\}$ travels at least $c\rho$ in this disk. Integrating $-\nabla_h^2 f\ge c h/U$ there and using concavity afterwards proves the first bound. The level $f=b_c$ lies between radii $\rho$ and $2\rho$ and is a radial graph. In polar coordinates on this annulus, \eqref{mixed} gives $\partial_r f\le-c\rho/U$ and $|\partial_\theta f|\le C\rho^2/U$. Hence the radial graph has derivative bounded by $C\rho$, so that $\mathcal L(b_c)\le C\rho$. The inward geodesic curvature of $\{f=z\}$ bounding the disk $\{f\ge z\}$ is $k_z=-B_f/(aB)\ge0$. Gauss--Bonnet gives
\[
 0\le-\mathcal L'(z)=\int_{\{f=z\}}a k_z\,\dd l
       \le 2\pi\sup_{\{f=z\}}a .
\]
Integration gives the second estimate since $\rho^2\le U$ for large $U$.

At fixed $0<v\le b_c$ and $\vartheta$, let $\operatorname{Var}$ denote total variation in $\eta$. The function $A_\eta$ is the Euclidean norm of $(1,\sqrt{a(F)^2-1}\,F')$. The first factor in this product is nondecreasing and bounded by $CU/\rho$, while $F'$ is nonincreasing and takes values in $[0,1]$. Hence $\operatorname{Var} A_\eta\le CU/\rho$. Also $\operatorname{Var} B(F)\le B(v,\vartheta)$. In the fixed coordinates, the density of $|\partial_\eta k_\eta|\,\dd\mu_{k_\eta}$ relative to $\dd v\,\dd\vartheta\,\dd\mu_{\sph}$ is $2v^2(B(F)^2\dot A_\eta^2+A_\eta^2(\partial_\eta B(F))^2)^{1/2}$. Consequently, we have
\begin{equation}\label{length}
 \int\|\partial_\eta k_\eta\|_{L^1(k_\eta)}\,\dd\eta
 \le C(U/\rho)\int_0^{b_c}v^2\mathcal L(v)\,\dd v
 \le C U^2/\rho^2 .
\end{equation}

\subsection{A uniform lower bound for the entropy}\label{entropy56}
Let $k=H+v^2\sph$ be a metric which extends smoothly across the fixed circle and satisfies $\Rm(k)\ge0$. Under the assumptions of Lemma~\ref{strip} and Remark~\ref{stripcenter}, we have, for any interior point $y$,
\begin{equation}\label{area}
                |B_H(y,v(y)/4)|_H\ge c\,v(y)^2 .
\end{equation}

For $k_\eta$, \eqref{Hess} gives $|\nabla_Hv|\le1$ and $\nabla_H^2v<0$ with $H=h_\eta$. The only critical point is $o$ since $V'>0$ and the metric is fixed near $o$. On $|x|\le4$, $H=h$, $v=f$ and $U(v^2-2)\to2-|x|^2/2$ in $C^1$. Since zero is a regular value of the limiting function, the level curve $\{v=\sqrt2\}$ converges there in $C^1$ to $|x|=2$ and its length tends to $4\pi$. On the retained disk, any minimizing $h$-geodesic from $o$ to a point outside $|x|\le3$ crosses $|x|=3$ where $f<\sqrt2$. The function $f$ decreases along the geodesic and $v\le f$. Thus the level has no other components. This verifies the hypotheses uniformly in $D,J$.

For any $z\in B_H(y,v(y)/4)$, one has $3v(y)/4\le v(z)\le5v(y)/4$. Moving first along the base with the spherical variable fixed and then along the sphere through an angle at most $1/6$, we obtain a curve of length less than $v(y)/2$. Integrating over the product of the above ball with the corresponding spherical cap and using \eqref{area}, we have
\begin{equation}\label{volfour}
 \vol_k B_k((y,\omega),v(y)/2)\ge c\,v(y)^4.
\end{equation}

To apply Theorem~3.1 in \cite{SC}, we choose a maximal disjoint family of balls $B_i=B(x_i,r_i)$ off the fixed set with $r_i=v(x_i)/100$. Since $v$ is $1$-Lipschitz, any two intersecting balls of this form have radii whose ratio is at most $101/99$. By maximality, the balls $4B_i$ cover the complement of the fixed point set. If $x\in8B_i$, then $92r_i\le v(x)\le108r_i$. Such $B_i$ lie in a ball of radius $Cv(x)$ and each has volume at least $cv(x)^4$ by \eqref{volfour} and volume comparison. Thus the balls $8B_i$ have bounded overlap.

Applying the local Sobolev inequality on $8B_i$ to $\varphi$ times a cutoff function equal to one on $4B_i$ with gradient bounded by $C/r_i$, we obtain
\[
 \left(\int_{4B_i}|\varphi|^4\right)^{1/2}
 \le C\int_{8B_i}(|\nabla\varphi|^2+r_i^{-2}\varphi^2).
\]
Here the factor $r_i^2\vol(8B_i)^{-1/2}$ is uniformly bounded. Since $v^{-2}$ is locally integrable across the fixed circle of codimension three, summing over the balls gives
\begin{equation}\label{prehardy}
 \|\varphi\|_4^2\le C\int_M\left(|\nabla\varphi|^2+v^{-2}\varphi^2\right)\dd\mu_k,
\end{equation}
where $C$ depends only on the dimension and the constant in \eqref{volfour}.

On the other hand, with respect to the four-dimensional metric $k$, we have
\[
 \diver\left(\frac{\nabla v}{v}\right)
 =\frac{|\nabla v|^2}{v^2}+\frac{\Delta_{H}v}{v}
 \ge v^{-2}-R/2 .
\]
Indeed, since $R=2K_H-4\Delta_Hv/v+2(1-|\nabla_Hv|^2)/v^2$, the difference between the two sides of the inequality is $K_H-\Delta_Hv/v\ge0$. Multiplying by $\varphi^2$ and integrating by parts on $\{v>\rho\}$, we see that the boundary term is nonpositive, since its integrand is $-\varphi^2|\nabla v|/v$. Using $2|\varphi||\nabla\varphi|/v\le\varphi^2/(2v^2)+2|\nabla\varphi|^2$ and letting $\rho$ decrease to zero through regular values, we obtain
\begin{equation}\label{hardy}
 \int\varphi^2/v^2\le \int(4|\nabla\varphi|^2+R\varphi^2).
\end{equation}
Substitution into \eqref{prehardy} yields
\begin{equation}\label{sob}
 \|\varphi\|_4^2\le C\int(4|\nabla\varphi|^2+R\varphi^2).
\end{equation}
For $\|\varphi\|_2=1$, by Jensen's inequality, we have $\int\varphi^2\log\varphi^2\le2\log\|\varphi\|_4^2$. Denote $E_\varphi=\int(4|\nabla\varphi|^2+R\varphi^2)$ and let $C_S$ be the constant in \eqref{sob}. For any $a>0$, Perelman's functional satisfies
\[
 \mathcal W(k,\varphi,a)\ge aE_\varphi-2\log(aE_\varphi)-2\log(4\pi C_S)-4 .
\]
The minimum of $x-2\log x$ on $(0,\infty)$ is $2-2\log 2$. Taking the infimum over $\varphi$ and $a$ gives $\nu(k)\ge-2-2\log(8\pi C_S)$.

\subsection{Matching the two metrics before the deformation}\label{sec:match}
In this subsection the indices $0,1$ refer to $M_1,M_2$, respectively. Let $(h_i,f_i)$ be the quotient metric and orbit radius in the $i$-th equivariant chart. Fix $N>\max\{J+2,5\}$. We need the equivariance estimate of Proposition~\ref{sym} and the comparison estimate of Appendix~\ref{app:comparison} in the same coordinates.

For the $C^7$ coordinate estimate of Section~\ref{sec:group} take target order $N+2$ and radius factor $5\sqrt{\Lambda}$. First choose the exponents and the cutoff radius factor $D_{\rm rot}$ in Section~\ref{sec:vector} for each of the two flows. Take $D_c>\max\{5\sqrt{\Lambda},5D_{\rm rot}\}$ for both, and let $J'$ be at least $N+7$ and at least as large as the exponents required for the two flows.

In Appendix~\ref{app:comparison} take approximation order $J_c+2$ with $J_c>\max\{D_c^2,J'+4,12\}$ and at least $16$ spatial derivatives. Section~\ref{sec:shrinker} gives the neck condition at all sufficiently large backward scales. Choose a common final scale $r_0$ at reference time zero. Equation~\eqref{eq:blspace} applies throughout this cylinder.

In the resulting harmonic map heat flow coordinates a fixed axial rotation makes the two rescaled metrics $G_0,G_1$ differ by $O_{C^7}(U^{-N-2})$ on $|x|\le4\rho+2$ for all large $U$. Let $\Xi_i$ take the original chart to its equivariant replacement. After the constant choice of spherical frames in Section~\ref{sec:group}, both $\Xi_i$ and $\Xi_i^{-1}$ differ from the identity by $O_{C^7}(U^{-N-2})$. On the smaller cylinder,
\[
 \|(\Xi_i^{-1})^*G_i-G_i\|_{C^6}
 \le C\|\Xi_i^{-1}-\id\|_{C^7},
\]
by the uniform $C^7$ bound on $G_i$. The spherical frames may be chosen independently since the spherical blocks in the equivariant charts are multiples of $\sph$. Taking their positive square roots gives, together with the horizontal blocks,
\begin{equation}\label{centredata}
 \|h_1-h_0\|_{C^6}+\|f_1-f_0\|_{C^6}\le C_{D,N}U^{-N}
 \qquad (|x|\le 4\rho).
\end{equation}
For fixed $U$ the map $\Xi_0$ is independent of the path parameter. Its $C^7$ bound therefore suffices to pull the variation back to the original coordinates of the first flow, which we use in Section~\ref{sec:7}. We never differentiate the equivariant charts in time.

\begin{proof}[Proof of Proposition~\ref{path}]
Let $\zeta$ be a smooth function with $0\le\zeta\le1$, equal to one on $[0,3]$ and zero on $[7/2,\infty)$. Put $\chi_{\rm int}(x)=\zeta(|x|/\rho)$. On the first orbit disk, set
\[
 h^\lambda=h_0+\lambda\chi_{\rm int}(h_1-h_0),\qquad
 f^\lambda=f_0+\lambda\chi_{\rm int}(f_1-f_0),\qquad
 k^\lambda=h^\lambda+(f^\lambda)^2\sph,\quad 0\le\lambda\le1 .
\]
We extend the metric by the original one, leaving the fixed circle unchanged. By \eqref{centredata}, both the perturbation of $(h_0,f_0,k^0)$ and its $\lambda$-derivative are $O_{C^6}(U^{-N})$. On $\operatorname{supp}\chi_{\rm int}$, \eqref{mixed} and \eqref{Klower} give $-\nabla^2_{h_0}f_0\ge cU^{-1}h_0$, $K_{h_0}\ge c_0U^{-2}$, $f_0\to\sqrt2$ and $|\nabla_{h_0}f_0|\to0$ uniformly. Ellipticity bounds the change in each block in \eqref{curv} by $C_{D,N}U^{-N}$, so
\[
 K_{h^\lambda}\ge c_0/(2U^2),\quad
 -\nabla^2_{h^\lambda} f^\lambda\ge c' U^{-1}h^\lambda,\quad
 |\nabla_{h^\lambda} f^\lambda|^2\le 1/2
\]
on the support. Elsewhere, the original curvature operator is positive. The support has volume at most $C\rho^2$, giving $\|\partial_\lambda k^\lambda\|_{L^1(k^\lambda)}\le C_{D,N}\rho^2 U^{-N}$.

The boundary geometry, strict concavity and leading expansion \eqref{mixed} on $|x|\le4\rho$ persist for $k^\lambda$. The maximum point remains near the origin and the level curve corresponding to $\sqrt2$ converges in $C^1$ to the circle of radius two, with no further components by strict concavity. Hence the estimates of Sections~\ref{sec:strip} and~\ref{sec:deform}--\ref{entropy56} apply. In particular, Section~\ref{entropy56} gives the same entropy bound for the interpolation and the deformation of $k^1$, independently of $D,J$, provided that $U$ is sufficiently large depending on $D,J,N$.

Apply \eqref{F} to $k^1$ and to the second metric with the same $b,\epsilon$. At $\eta_m=1-\epsilon$ both retained disks lie in $|x|<3\rho$ by Section~\ref{sec:deform}. There $(h^1,f^1)=(h_1,f_1)$, so the condition $f\ge c_{\eta_m}$ selects the same disk, and \eqref{F} gives identical metrics on its interior.

Choose a common angular coordinate on $f=c_{\eta_m}$ and extend it along the common gradient curves. This changes the angle on either side by a smooth circle diffeomorphism independent of $v$. The identification is the identity in the resulting $(\vartheta,Y)$ coordinates of \eqref{fixedcap}, so it extends smoothly across the fixed circles with smooth inverse. We obtain $I_U:M_1\to M_2$, equal to the identity in the equivariant charts on $|x|\le6D\sqrt{\log U}$ since $f^2>b^2+\epsilon$ there.

Concatenate the interpolation, the deformation of $k^1$ and the reverse of the second deformation pulled back by $I_U$. Each deformation fixes the central cylinder and has $L^1$ length at most $CU^2/\log U$ by \eqref{length}. For each choose a smooth density $m$ between $1+\|\partial_\eta k_\eta\|_1$ and $2+\|\partial_\eta k_\eta\|_1$. Using $\int_0^\eta m/\int_0^{\eta_m}m$ as parameter bounds the speed by $2+CU^2/\log U$. Assigning each of the three pieces one third of $[0,1]$ now gives $L^1$ speed at most $U^2$ for large $U$.

The only central variation comes from the interpolation, with $C^6$ norm at most $C_{D,N}U^{-N}$ on $|x|\le6D\sqrt{\log U}$ in the equivariant chart. The image under $\Xi_0$ of the original cylinder of radius $5D\sqrt{\log U}$ lies in this region. Pulling back by $\Xi_0$ and using $N>J+2$ gives the required bound there and preserves the leading term.
\end{proof}

\section{Comparison of two ancient solutions}\label{sec:7}

The comparison of two flows requires a diameter bound at the terminal time. A single direction of positive outward normal acceleration at each boundary point of the central region suffices. Applied to \eqref{exp}, the same estimate proves compactness in full rank.

\begin{lemma}\label{tube}
Let $(M,k)$ be a complete connected Riemannian manifold with nonnegative sectional curvature and let $A$ be a compact domain in $M$ with smooth boundary. Suppose that at each point of $\partial A$ there exists a unit tangent vector $E$ such that
\[
                 \ip{\nabla_EE}{\nu}\ge\beta>0,
\]
where $\nu$ is the outward unit normal and $E$ is extended locally to a vector field tangent to $\partial A$. Then $d(y,A)\le\beta^{-1}$ for all $y\in M$. In particular,
\[
                  \diam M\le\diam_M A+2\beta^{-1}.
\]
\end{lemma}

\begin{proof}
Let $\gamma:[0,\ell]\to M$ be a unit-speed minimizing geodesic from $A$ to $y\notin A$. Then $\dot\gamma(0)=\nu$. Let $E(t)$ be the parallel translation of $E$ along $\gamma$. Taking $V(t)=(1-t/\ell)E(t)$ in the second variation formula with the initial point free to vary on $\partial A$, we obtain
\[
 0\le\int_0^\ell\left(|\nabla_t V|^2-\Rm(V,\dot\gamma,\dot\gamma,V)\right)\dd t
      -\ip{\nabla_EE}{\nu}\le\ell^{-1}-\beta,
\]
which gives the desired estimate.
\end{proof}

In the full-rank coordinates of \eqref{exp}, denote by $A_r$ the inverse image of $\{|x|\le r\}\times S^2$ and let $\varrho=|x|$. For any unit vector $E$ tangent to the spherical factor on $\partial A_r$, we have, with respect to the rescaled metric,
\begin{equation}\label{tubecurv}
 \ip{\nabla_EE}{\nu}
     =-\frac{\nabla^2\varrho(E,E)}{|\nabla\varrho|}
     =\frac{r}{4L}+o(r/L)
\end{equation}
for $1\le r\le D\sqrt{\log L}$, where $D$ is fixed. In fact, if we omit the remainder in \eqref{exp}, the metric becomes $(1+1/(2L))I+a g_S$, where $a=1+(4-\varrho^2)/(4L)$. In this case, the middle term in \eqref{tubecurv} is $-\partial_r a/(2a\sqrt{1+1/(2L)})$. Since the first and second derivatives of $\varrho$ are bounded for $\varrho\ge1$, the contribution of the remainder is $o(L^{-1})$. In particular, for $r=1$, \eqref{tubecurv} holds uniformly for any family of metrics with the same leading term and a uniform $o_{C^1}(L^{-1})$ remainder. No symmetry assumption is needed here.

\begin{proof}[Proof of Corollary~\ref{compactness}]
First we prove simple connectivity for every $Q$. This is a special case of \cite[Corollary~1.3]{Ba}. We give a direct argument using smooth convergence to the standard cylinder along a fixed worldline $p$ at all sufficiently large backward scales, as recalled in Section~\ref{sec:shrinker}.

Lift $p$ to $\tilde p$ in the universal cover, fix a deck transformation $a$, and put $d(s)=d_{\tilde g(-s)}(\tilde p,a\tilde p)$. For all large $s$, the Ricci tensor has norm at most $C/s$ on the balls of radius $\sqrt s$ about both lifts. Indeed, both balls project into the same cylindrical chart. If $d(s)>2\sqrt s$, take a unit-speed minimizing segment between the lifts. Multiply three parallel orthonormal normal fields by a function equal to one except on the two end segments of length $\sqrt s$, on which it decreases linearly to zero at the endpoints. The index form and first variation give
\[
 d'(s)\le\int_0^{d(s)}\Ric(\dot\gamma,\dot\gamma)\,\dd r
             \le (6+2C)/\sqrt s
\]
at differentiability points. Here $\Ric$ and arc length refer to $\tilde g(-s)$. The term $6/\sqrt s$ bounds the integral with the squared cutoff and the two end segments contribute at most $2C/\sqrt s$. The distance is locally Lipschitz by bounded curvature on compact time intervals. Integrating on each component of $\{s\ge s_0:d(s)>2\sqrt s\}$ for fixed large $s_0$ gives $d(s)\le C_a\sqrt s$ for large $s$. By smooth pointed convergence and a first exit estimate, a simply connected chart modeled on a sufficiently large disk times $S^2$ contains $B_{-s}(p,(C_a+1)\sqrt s)$. The projected segment is a loop in that chart. Its lift must close, so $a$ is the identity.

In full rank, \eqref{tubecurv} with $r=1$ and Lemma~\ref{tube} give $\diam_{g(-s)}M/\sqrt s\le C+16L$. Completeness gives compactness.

If $q_1=0$, Theorem~\ref{rank} and its zero-matrix extension in Section~\ref{sec:null} give noncompactness.
\end{proof}
\begin{proposition}\label{criterion}
Let $(M_i^4,g_i(t))$, $i=1,2$, be ancient Ricci flows on connected closed manifolds, defined for $t\le0$. For each $A>0$ and $B_{\rm ext}\ge0$ there exist $D,J,\sigma>0$ with the following property.

Assume the first flow admits harmonic map heat flow coordinates $\Phi_s$ with the velocity specified in Section~\ref{sect:gauge} and the first line of the full-rank expansion \eqref{exp} with $\|E\|_{C^4}=o(L^{-1})$ on $|x|\le5D\sqrt{\log L}$ for all large $L$. Fix these coordinates and a point $p\in M_1$ whose axial coordinates stay in the unit ball. Suppose that along a sequence $U=\log T\to\infty$ there are diffeomorphisms $I_U:M_1\to M_2$ and continuous, piecewise smooth paths $k_\lambda$, $0\le\lambda\le1$, of metrics on $M_1$ with
\[
 k_0=T^{-1}g_1(-T),\qquad k_1=T^{-1}I_U^*g_2(-T),
\]
such that $\Rm(k_\lambda)\ge0$ and $\nu(k_\lambda)\ge-A$ for all $\lambda$. Each path is smooth on finitely many closed subintervals, with one-sided derivatives at the endpoints. Denote by $\mathcal C_U$ the cylinder $\{|x|\le5D\sqrt{\log U}\}\times S^2$ in the coordinates of the first solution at time $-T$. Put
\[
 \mathcal I_\sigma(k,B)=\int_{M_1}e^{-\sigma d_k(p,y)^2}|B|_k(y)\,\dd\mu_k(y).
\]
Suppose the paths admit parametrizations for which, on each smooth piece, including one-sided derivatives at its endpoints,
\begin{equation}\label{budget}
U^{-B_{\rm ext}}\mathcal I_\sigma(k_\lambda,\partial_\lambda k_\lambda)
       +U^J\|\partial_\lambda k_\lambda\|_{C^4(\mathcal C_U)}\le K,
\end{equation}
where $K$ is independent of $U$ and of the piece, and the $C^4$ norm is taken with respect to $\bs$. Then there are a diffeomorphism $F:M_1\to M_2$ and a constant $b_0$ such that $g_1(t)=F^*g_2(t+b_0)$ whenever both sides are defined.
\end{proposition}

Only the first flow needs a prescribed expansion. Proposition~\ref{path} gives \eqref{budget} directly with $B_{\rm ext}=2$ and $K=2$. More generally, it suffices that the left side $\ell_U$ of \eqref{budget} have uniformly bounded integral. Indeed, $\ell_U$ is continuous on each piece, and the reparametrization used in Proposition~\ref{path}, with $1+\ell_U\le m\le2+\ell_U$, gives speed at most $2+\int_0^1\ell_U\,\dd\lambda$.

For fixed $U$ we adjust the scale and two axial translations to preserve three Gaussian moments at $t_*$. Existence up to $t_*$ for the intermediate rescaled flows is part of the argument. Lemma~\ref{tube} gives a diameter bound allowing us to compare the entire terminal slices and continue the parameters along the path. As $U\to\infty$, the terminal volumes determine the time translation.

\subsection{The variation of the Ricci flow along the path}\label{sec:7.1}
Integrating the second term of \eqref{budget} in the fixed coordinates of the first flow gives
\begin{equation}\label{reparam}
\sup_{0\le\lambda\le1}\|k_\lambda-k_0\|_{C^4(\mathcal C_U)}
       \le K U^{-J}.
\end{equation}
Thus both endpoint metrics converge on a fixed unit cylinder to $\bs$. Their scalar curvature is positive somewhere for all large $U$. Since the endpoints have nonnegative curvature operator at times tending to $-\infty$, preservation of this condition and the strong maximum principle give $\Rm\ge0$ and $R>0$ on both ancient flows. In the comparison below it is the entropy bound for the intermediate metrics that supplies the uniform noncollapsing estimate.

Let $s_*=e^{L_0}$, $t_*=-s_*$ and $T=e^U$. Denote by $\widetilde g_\lambda$ the maximal Ricci flow with initial metric $Tk_\lambda$ at time $-T$. For $a>0$, let
\begin{equation}\label{scal}
 \gamma(t)=a^{-1}\widetilde g_\lambda(t_a),\qquad
 t_a=-T+a(t+T),\qquad -T\le t\le t_*,
\end{equation}
provided that $\widetilde g_\lambda$ exists up to $t_a(t_*)$. We shall choose $a=a(\lambda)$ with $a(0)=1$ and write $\alpha=a'/a$. Differentiating \eqref{scal} with respect to $a$ while keeping $\lambda$ fixed, we obtain
\begin{equation}\label{variationfull}
 S_a=a\partial_a\gamma=(t+T)\partial_t\gamma-\gamma
                  =-\gamma-2(t+T)\Ric_\gamma.
\end{equation}
As in \eqref{vf}, $\cB_\gamma S_a=0$ and $S_a$ solves \eqref{lich}.

For fixed $\lambda,a$, put $D_U=D\sqrt{\log U}$ and $P_i=U\chi\partial_i$, $i=1,2$, in the initial coordinates. As in Section~\ref{sec:vector}, $\chi=1$ on $|x|\le3D_U$, $\chi=0$ on $|x|\ge4D_U$, and $|\bar\nabla\chi|\le C/D_U$. Extend $P_i$ by zero. For $j=0,1,2$, solve
\begin{equation}\label{native}
 \partial_t H^j=\Delta_{L,\gamma}H^j,\qquad
 \partial_t X^j=\cB_\gamma H^j
\end{equation}
with initial values
\[
 \begin{aligned}
 H^0(-T)&=a^{-1}T\partial_\lambda k_\lambda,& X^0(-T)&=0,\\
 H^i(-T)&=\cL_{P_i}\gamma(-T),& X^i(-T)&=P_i,\quad i=1,2.
 \end{aligned}
\]
For $d_0=0,1$ and $z=(\alpha,\beta_1,\beta_2)$, set
\[
 \mathfrak h=d_0H^0+\alpha S_a+\sum_i\beta_iH^i,\qquad
 X=d_0X^0+\sum_i\beta_iX^i.
\]
Then $\partial_t X=\cB_\gamma\mathfrak h$ and
\begin{equation}\label{idata}
 T^{-1}\mathfrak h(-T)=a^{-1}
 \left(d_0\partial_\lambda k_\lambda-\alpha k_\lambda+
             \cL_{X(-T)}k_\lambda\right).
\end{equation}

On the other hand, keeping $a$ fixed, we see that $k^0=a^{-1}(\partial_\lambda\widetilde g_\lambda)(t_a)$ solves the linearized Ricci flow. We apply the computation following \eqref{vf} to $(k,X(-T))=(k^0,0)$ and $(0,P_i)$. By uniqueness in \eqref{native}, $H^0=k^0+\cL_{X^0}\gamma$ and $H^i=\cL_{X^i}\gamma$. For $d_0=1$ and $a'=\alpha a$, the chain rule and \eqref{variationfull} give $\mathfrak h=\partial_\lambda\gamma+\cL_X\gamma$ along $a=a(\lambda)$.

Along a parameter curve with $d_0=1$ and $a^{\prime}=\alpha a$, let $F_\lambda(t)$ solve
\begin{equation}\label{Fflow}
 \partial_\lambda F_\lambda(t)=X_\lambda(t)\circ F_\lambda(t),\qquad F_0(t)=\id.
\end{equation}
Denote $g=F_\lambda^*\gamma$, $H=F_\lambda^*\mathfrak h$ and $V=(\dd F_\lambda)^{-1}\partial_t F_\lambda$. Interchanging the derivatives with respect to $t$ and $\lambda$, we obtain
\begin{equation}\label{Vlambda}
 \partial_\lambda g=H,\qquad
 \partial_\lambda V=F_\lambda^*(\partial_t X)=\cB_g H,\qquad V|_{\lambda=0}=0.
\end{equation}
Indeed, differentiating $\partial_t F_\lambda=\dd F_\lambda V$ in $\lambda$ and \eqref{Fflow} in $t$ gives the same term $(\dd X_\lambda\circ F_\lambda)\dd F_\lambda V$ on each side. The remaining terms give $\dd F_\lambda\,\partial_\lambda V=(\partial_t X_\lambda)\circ F_\lambda$. Thus $(g,H,V)$ satisfies \eqref{pull}. As long as $U\int_0^\lambda|\beta|\,\dd\lambda'\le1$, $F_\lambda(-T)$ is a translation by $b_\lambda=U\int_0^\lambda\beta\,\dd\lambda'$ on $|x|\le2D_U$, since the trajectories starting in this region stay in $\{\chi=1\}$.

\subsubsection*{The Gaussian moments at the terminal time}
We use the coordinates $\Phi_s$ of the first solution to compute the Gaussian moments. Let $F_*=F_\lambda(t_*)$. For $d_0=1$, we require that
\begin{equation}\label{normal}
                 a_+(F_*^*\mathfrak h(t_*),L_0)=0.
\end{equation}
Denote $\mathcal P_{F_*}(H)=a_+(F_*^*H(t_*),L_0)$, where the definition of $a_+$ includes division by $s_*$ and the pushforward by $\Phi_{s_*}$. Then \eqref{normal} is equivalent to $Mz=\mathbf d$, where
\begin{equation}\label{matrix}
 \begin{aligned}
 M&=\big(\mathcal P_{F_*}(S_a),\mathcal P_{F_*}(H^1),\mathcal P_{F_*}(H^2)\big),\\
 \mathbf d&=-\mathcal P_{F_*}(H^0).
 \end{aligned}
\end{equation}
For any smooth family $F(t)$ of diffeomorphisms, the identity
\[
 \partial_t(F^*B)=F^*(\partial_t B)+\cL_V(F^*B),\qquad
 V=(\dd F)^{-1}\partial_tF,
\]
applied to $\gamma$ and $\mathfrak h$ gives \eqref{pull}. In the homogeneous problem we therefore hold $\lambda,a$ and the entire family $F(t)$ fixed while varying $z$. For $d_0=0$ the terminal moments are $Mz$, and the columns of $M$ are independent of $\partial_\lambda k_\lambda$. For $d_0=1$ along \eqref{Fflow} with $a'=\alpha a$, equation \eqref{Vlambda} gives
\[
 \partial_\lambda\big(\mathcal P_{F_*}(\gamma)\big)
       =\mathcal P_{F_*}(\mathfrak h)=Mz-\mathbf d .
\]
Thus $Mz=\mathbf d$ keeps the three terminal moments constant across all smooth pieces.

Whenever $M$ is invertible, let $z=M^{-1}\mathbf d$ and solve
\[
 a'=\alpha a,\qquad \partial_\lambda F_*=X(t_*)\circ F_*,
 \qquad a(0)=1,\quad F_*|_{\lambda=0}=\id.
\]

Fix $U$. On each smooth piece, let $\mathcal T_\lambda$ be the maximal time of $\widetilde g_\lambda$. Consider the triples $(\lambda,a,F_*)$ with
\[
 a>0,\quad -T+a(T-s_*)<\mathcal T_\lambda,\quad
 F_*\in\operatorname{Diff}^{\,2}(M_1),\quad \det M\ne0.
\]
The strict time inequality is open by smooth dependence of the Ricci flow on its initial data, obtained in DeTurck gauge on finitely many short intervals. On each smooth piece, $\gamma,H^j,X^j$ therefore depend smoothly on $(\lambda,a)$ through $t_*$. The moment integrals use only $F_*$ and $\dd F_*$ on a fixed compact set. Thus the indicated set is relatively open and $M^{-1}\mathbf d$ is locally Lipschitz in $(a,F_*)$ in the $C^2$ topology. So is $X(t_*)\circ F_*$, by the local $C^3$ bounds for the vector fields in \eqref{native}. Picard iteration in a $C^2$ chart gives a local solution. With $z$ determined along this curve, integrate \eqref{Fflow} at every $t$ from the given smooth family of initial maps. Uniqueness recovers $F_*$ at $t=t_*$, and smooth dependence on $(t,y)$ gives the required regularity.

\subsection{Uniform estimates for the parameters}\label{sec:7.2}
In addition to \eqref{boot}, we assume for the moment that
\begin{equation}\label{ass}
              |a-1|+U\int_0^\lambda|\beta|\,\dd\lambda'\le U^{-3}.
\end{equation}
Both bounds are strict at $\lambda=0$. We improve them in Section~\ref{sec:7.3} on any interval starting at zero on which they hold.

{\emergencystretch=1.5em
For fixed $\lambda$, the center curve is given by $q(t)=F_\lambda(t)p$. By \eqref{boot}, $|q'(t)|_{\gamma(t)}=|V|_g(p,t)\le C/\sqrt{s}$ and $sR(q(t),t)\le C$. Since $\gamma(-T)=a^{-1}Tk_\lambda$, the scale invariance of $\nu$ implies $\nu(\gamma(-T))\ge-A$. The nonnegativity of the curvature operator is preserved along the Ricci flow. The elapsed time in Lemma~\ref{finitecur} is $t+T$.\par}

We first estimate the initial values for an arbitrary $z$. We use the original coordinates for \eqref{initial} and $N(U)$, and the pullback coordinates for the three Gaussian moments. Put $\sigma=b/8$ with $b$ chosen below. By \eqref{ass} and the translation formula at $-T$, $d_{k_\lambda}(q(-T),p)\le CU^{-3}$. Since $1/2\le a\le2$ and $\gamma(-T)=Ta^{-1}k_\lambda$, we have
\begin{equation}\label{gaussbudget}
 e^{-b r_T(y)^2/(2T)}\le C e^{-\sigma d_{k_\lambda}(p,y)^2}.
\end{equation}
Here we used the reverse triangle inequality and $(u-v)^2\ge u^2/2-v^2$ with $u=d_{k_\lambda}(p,y)$ and $v=d_{k_\lambda}(p,q(-T))$. Thus the first line of \eqref{initial} follows with $B_{\rm in}=B_{\rm ext}+2$. More precisely, \eqref{budget} gives the upper bound $CKU^{B_{\rm ext}} d_0$ for the path term, while the Bishop--Gromov volume comparison theorem gives $\int e^{-\sigma d_{k_\lambda}(p,y)^2}\dd\mu_{k_\lambda}\le C_\sigma$ for the scale term.

The translations are supported on the cylinder $|x|\le4D_U$, whose volume is at most $C_D\log U$, and contribute at most $C_DU(1+\log U)|z|$ by the cutoff bound. All three terms are absorbed by $U^{B_{\rm ext}+2}(d_0+|z|)$ for large $U$. The factors from the rescaling by $a^{-1}$ are uniform.

On $|x|\le3D_U$, by \eqref{budget} the inhomogeneous term has $C^2$ norm at most $C(K)U^{-J}d_0$. By the leading expansion and \eqref{reparam}, the remaining terms through order two are bounded by $C(1+|x|^2)|z|$ since $U\partial_iG=-x_i g_S/2+o_{C^2}(1)$ initially.

On the support of the cutoff function for the moments, $|x|\le40\sqrt{\log U}$. Since $D>100$, the initial map on this support is a translation by $b_\lambda$, where $|b_\lambda|\le U^{-3}$ by \eqref{ass}. The rescaled columns are $-a^{-1}k_\lambda(x+b_\lambda)$ and $a^{-1}U\partial_i k_\lambda(x+b_\lambda)$, $i=1,2$. The calculation preceding \eqref{symshot} is uniform in $\lambda$ since $a=1+O(U^{-3})$, translation changes the leading terms by $O(|b_\lambda|)$, and their discarded Gaussian tails tend to zero. This gives \eqref{init2} with $D_0=\operatorname{diag}(-1,-1/2,-1/2)$ and $\epsilon_U\to0$ uniformly in the parameter. Take $J_{\rm in}=M_0+2$ in \eqref{initial}. With $D,J$ chosen below, $C(K)U^{-J}\le U^{-J_{\rm in}}$ and \eqref{inexplicit} gives \eqref{init1} with $E=U^{-M_0}d_0$.

On any such fixed background take $d_0=0$ and $z\in\ker M$. The terminal moments vanish and $E=0$, so Proposition~\ref{shoot} gives $z=0$. At $\lambda=0$ the reference flow, $a=1$ and $F(t)=\id$ supply this background before the parameter equation is solved. Hence $M$ is invertible there and the parameter curve exists locally. Along this curve set $d_0=1$ and $z=M^{-1}\mathbf d$. Equations \eqref{normal} and \eqref{linear} with $E=U^{-M_0}$ give
\begin{equation}\label{actual}
 |z|\le C U^{-M_0},\qquad N(L)\le C U^{-M_0}(U/L)^P.
\end{equation}
Here we apply \eqref{linear} to the sum of the variations, since we do not have an a priori bound on $\mathbf d$.

\subsubsection*{The choice of the constants}
The constants $D,J,\sigma$ must be independent of the choice of coordinates and of the paths in \eqref{budget}. Given $A$ and $B_{\rm ext}$, set $B_{\rm in}=B_{\rm ext}+2$. The following choices give $B_2=1$ in \eqref{regular}.

We use the bounds $\bs/2\le a^{-1}k_\lambda\le2\bs$ and fixed unit-scale $C^4$ bounds in the initial chart. These follow from the reference expansion and \eqref{reparam} for $U$ large. Fix $\theta$ by Section~\ref{sec:initial}. In the early interval $t+T\le\theta T$, metric equivalence, the radius factor $50$ in \eqref{boot} and the center speed bound determine $A_{\rm in}$ in the first exit argument below. In the later interval choose $c$ with $8c^2<\theta/2$. The distance estimates in Section~\ref{sec:7.3} give, on the balls used there,
\[
 r_{s'}^2/s'\le C_{\rm late}(1+\log L).
\]
On the initial balls used in Section~\ref{sec:initial} the analogous bound is $C_{\rm early}(1+\log U)$. These distance bounds use only \eqref{boot}, \eqref{ass}, the local curvature bounds and the initial metric equivalence. In particular, they do not require a bound for $H$.

For the weight of Lemma~\ref{weight} choose
\[
 0<b\le\min\{b_*,10^{-3},(2C_{\rm early})^{-1},(2C_{\rm late})^{-1}\},
 \qquad \sigma=b/8 .
\]
The weight $w$ is bounded below by a positive constant on these balls. The reciprocal of the Gaussian factor is at most $CU^{1/2}$ or $CL^{1/2}$, respectively. The logarithmic factors in the initial estimate are bounded by $U^{1/2}$ for large $U$, so we may take $B_3=B_2=1$.

Next fix $P$ by Lemma~\ref{momfinite} and Proposition~\ref{shoot}. The choice of $P$ uses only the uniform estimates of Section~\ref{sec:moments}. The bound $L\|E\|_{C^4}\to0$ ensures these estimates after increasing $L_0$, whatever the eventual $D,J$. Put
\[
 p_*=\max\{P,B_2+2,4\},\qquad M_0>p_*+3.
\]
Choose $D>\max\{100,2A_{\rm in}+10\}$ so that $c_{\rm tail}bD^2>B_{\rm in}+M_0$, where $c_{\rm tail}$ is the constant $c$ in \eqref{inexplicit}. Take $J\ge M_0+4$. The constant $K$ in \eqref{budget} enters only in how large $U$ must be.

For these $D$ and $J$, fix the coordinates, the point $p$ and the sequence in Proposition~\ref{criterion}. Finally, choose $L_0$ sufficiently large so that the above estimates hold and
\begin{equation}\label{volumeordering}
             \vol_{g_1(-e^{L_0})}M_1>\vol_{g_2(0)}M_2.
\end{equation}
This is possible by the volume lower bound on a fixed cylinder in the rescaled first solution. In the following, we fix $L_0$ and let $U\ge2L_0$ tend to infinity along the given sequence.

\subsection{Local estimates for the variation}\label{sec:7.3}
We claim that on the whole cylinder in \eqref{boot},
\begin{equation}\label{regular}
 \sum_{j=0}^2 s^{j/2}|\nabla^j H|_g
 \le C L^{B_2}U^{-M_0}(U/L)^P,
\end{equation}
where $B_2=1$ and $\nabla$ is the connection of the pullback metric $g(t)$. To estimate $H$ at $(y,t)$, put $\widehat y=F_\lambda(t)y$. At time $t$ we have
\[
 |\nabla_g^j H|_g(y,t)=|\nabla_\gamma^j\mathfrak h|_\gamma(\widehat y,t)
\]
by invariance under pullback. For the interior estimate at earlier times we keep $\widehat y$ fixed on the original manifold, even though $F_\lambda(t')y$ may differ from $\widehat y$ for $t'<t$.

We first consider the case $t+T\ge\theta T$. For $y$ in the cylinder we have $sR(\widehat y,t)\le C$. Use $8c^2<\theta/2$ as above and put $\mathcal P=B_{\gamma(t)}(\widehat y,2c\sqrt s)\times[t-4c^2s,t]$. Since $t+T\ge\theta s$, \eqref{minvol} gives a volume lower bound at scale $\sqrt s$ about $\widehat y$. By \eqref{terminalcurv}, $R\le C/s$ on $B_{\gamma(t)}(\widehat y,4c\sqrt s)$. For $y'$ in this ball, \eqref{traceh} gives
\begin{equation}\label{harnacklocal}
 R(y',t')\le \frac{t+T}{t'+T}R(y',t)\le 2R(y',t)
\end{equation}
for $t-8c^2s\le t'\le t$. The metrics are uniformly equivalent there. Local derivative and injectivity radius estimates give bounded geometry on a smaller rescaled neighborhood. The parabolic neighborhood $\mathcal P$ need not lie in the moving coordinate cylinder.

Write $x$ for the axial coordinate of $\Phi_s(y)$ and $s'=-t'$. At time $t$, we can join $\widehat y$ to $q(t)$ by an axial segment and a spherical arc of total length at most $C\sqrt s(1+|x|)$. Along this curve, we have $sR\le C$. Applying \eqref{traceh} along this fixed curve as in \eqref{harnacklocal} and integrating the metric evolution equation, we get the same length estimate at $t'$ up to a constant. At each fixed spatial point $q(u)$, $t'\le u\le t$, apply \eqref{traceh} with final time $u$. The bound $R(q(u),u)\le C/s$ gives $\gamma(t')\le C\gamma(u)$ at that point. Consequently $|q'(u)|_{\gamma(t')}\le C|q'(u)|_{\gamma(u)}\le C/\sqrt s$. Hence, on $\mathcal P$, we have
\[
 d_{\gamma(t')}(q(t'),y')\le C\sqrt s(1+|x|),\qquad
 w e^{-b r_{s'}^2/s'}\ge c'e^{-Cb(1+|x|)^2}\ge c''L^{-1/2},
\]
by the choice of $b$ and $|x|\le50\sqrt{\log L}$. Here the last segment from $\widehat y$ to $y'$ can be taken in the final ball and its length at $t'$ increases by at most a bounded factor. Rescaling the metric, the tensor and time by $s^{-1}$ and applying the local estimates, we obtain
\begin{align}
 &\sum_{j=0}^2 s^{j/2}|\nabla^j\mathfrak h|_\gamma(\widehat y,t)\notag\\
 &\quad\le C s^{-3}\int_{t-4c^2s}^t\int_{B_{\gamma(t)}(\widehat y,2c\sqrt s)}
 |\mathfrak h|_\gamma\,\dd\mu_{\gamma(t')}\dd t' \notag\\
 &\quad\le C L^{B_2}\sup_{s\le s'\le (1+4c^2)s} N(\log s').\label{localrecover}
\end{align}
The factor $s^{-3}$ accounts for volume and time. In normal coordinates at $t$, curvature derivative bounds and connection evolution give uniform coefficient bounds on smaller rescaled balls. By \eqref{lich}, $|\mathfrak h|$ satisfies a scalar differential inequality as in the proof of Proposition~\ref{tail}. We apply the mean value inequality and then the interior estimates of Section~\ref{sec:initial} with time cutoffs. Since $\log s'\ge L$, \eqref{actual} and \eqref{localrecover} give \eqref{regular} by invariance of covariant norms under pullback.

Next suppose $t+T\le\theta T$. Write $\mathcal C^0(r)$ for the cylinder of radius $r$ in the \emph{initial} chart at $-T$. The metrics $\gamma(u)/T$ are uniformly equivalent to $\bs$ on $\mathcal C^0(3D_U)$ for $-T\le u\le t$ by Section~\ref{sec:initial}. Up to the first exit of $q$ from that cylinder, its speed in the initial product coordinates is bounded by $C/\sqrt{Ts}\le C'/T$. By \eqref{ass} it starts at uniformly bounded coordinates. Thus $q$ cannot exit and its initial axial coordinate at time $t$ has norm at most a constant $C_q$.

At time $t$, join $p$ to $y$ by a product path in the \emph{current} reference cylinder and apply $F_\lambda(t)$ to it. Its length in $\gamma(t)/T$ is at most $C_3\sqrt{\log U}$ by \eqref{boot}. If it exits $\mathcal C^0(A_{\rm in}\sqrt{\log U})$, the portion up to its first exit has length at least
\[
 c_3(A_{\rm in}\sqrt{\log U}-C_q).
\]
Here $c_3,C_3$ depend only on the fixed equivalence bounds and the radius factor in \eqref{boot}. Taking $A_{\rm in}>2C_3/c_3+1$ as in Section~\ref{sec:7.2} prevents this exit for large $U$. Thus \eqref{initialstrong} applies at $\widehat y$. With \eqref{actual} and $L=U+O(1)$ this gives \eqref{regular} also in the initial interval.

For fixed $s$ the chart $\Phi_s$ is independent of $\lambda$. In it \eqref{Vlambda} reads $\partial_\lambda G=h$ and $\partial_\lambda(s(\Phi_s)_*V)=\cB_G h$. The covariant bounds for $j=0,1,2$ in \eqref{regular} control the coordinate $C^2$ norm of $h$, since $\Gamma(G)$ and its first derivatives are bounded by \eqref{boot}. The first derivative of $\cB_Gh$ also uses at most these derivatives. This gives
\[
 \|\partial_\lambda G\|_{C^2}
 +\|\partial_\lambda(s(\Phi_s)_*V)\|_{C^1}
 \le C L^{B_2}U^{-M_0}(U/L)^P.
\]
Since $1\le L\le U$,
\[
 L^{B_2+2}U^{-M_0}(U/L)^P\le U^{\max\{P,B_2+2\}-M_0}.
\]
For the choice $z=M^{-1}\mathbf d$, write $G_\lambda=s^{-1}(\Phi_s)_*g$ in the cylinder coordinates and $V_\lambda=(\dd F_\lambda)^{-1}\partial_t F_\lambda$ on $M_1$. Set
\[
 \begin{aligned}
 \mathcal E_U(\lambda)={}&
 \sup_{L_0\le L\le U}L^2\big(\|G_\lambda-G_*\|_{C^2}
                 +\|s(\Phi_s)_*V_\lambda\|_{C^1}\big)\\
 &+U^3\left(|a-1|+U\int_0^\lambda|\beta|\,\dd\lambda'\right).
 \end{aligned}
\]
Since $\partial_\lambda\log a=\alpha$, it follows from \eqref{actual} that the expression in the last pair of parentheses is bounded by $CU^{1-M_0}$. Integrating with respect to $\lambda$, for any interval $[0,\lambda_1]$ on which \eqref{boot} and \eqref{ass} hold, we obtain
\begin{equation}\label{closeparam}
 \sup_{0\le\lambda\le\lambda_1}\mathcal E_U(\lambda)
 \le C U^{p_*-M_0},
\end{equation}
where $C$ is independent of $\lambda_1$. Since $M_0>p_*+3$, the right-hand side is less than $1/2$ for all sufficiently large $U$.

\subsection{Estimates at the terminal time and continuation in \texorpdfstring{$\lambda$}{lambda}}\label{sec:7.4}

\subsubsection*{Comparison on the whole manifold}
Let $g^*=g_1(t_*)$. For $s_*^{-1}g(t_*)$ on the domain $|x|\le1$, the assumed expansion, \eqref{boot} and \eqref{tubecurv} give $\beta=1/(8L_0)$ in Lemma~\ref{tube}. Thus the rescaled diameter is at most $C+16L_0$. By \eqref{boot}, $B_{s_*^{-1}g(t_*)}(p,1)$ contains the inverse image of the $\bs$-ball of radius $1/3$ about $\Phi_{s_*}(p)$ in $|x|<2$, so its volume is bounded below by a positive constant. By the isometry $F_\lambda(t_*)$, both estimates hold for $\gamma(t_*)$. Since $T-s_*\ge s_*$, \eqref{terminalcurv} at $q(t_*)$ with radius $\sqrt{s_*}$ and $D_*>C+16L_0+1$ bounds curvature globally.

For $T\ge4s_*$, \eqref{traceh} gives the same bound up to a factor of two on $[-2s_*,-s_*]$. There $\gamma(t)$ is uniformly equivalent to $\gamma(t_*)$, so the diameter is at most $C_{L_0}\sqrt{s_*}$ and the weight in \eqref{norm} is at least $c_{L_0}>0$. By \eqref{actual}, we have
\[
 \sup_{-2s_*\le t\le-s_*}s_*^{-2}\int_{M_1}
 |\mathfrak h(t)|_\gamma\,\dd\mu_{\gamma(t)}
 \le C_{L_0}U^{P-M_0}.
\]
Volume comparison and the central volume lower bound give lower bounds on the volumes of all balls of fixed small rescaled radius at $t_*$. Applying the local mean value inequality as in \eqref{localrecover} at each point and pulling back, we obtain
\begin{equation}\label{allcurv}
 \sup_{M_1}R_{\gamma(t_*)}\le C_*/s_*,\qquad
 \sup_{M_1}|H(t_*)|_{g(t_*)}\le\delta_U,\qquad
 \delta_U=C_{L_0}U^{P-M_0}.
\end{equation}
Integrating $\partial_\lambda g=H$ on fixed tangent vectors along the part of the path already constructed yields
\begin{equation}\label{distcl}
 e^{-\delta_U}g^*\le g(t_*)\le e^{\delta_U}g^*.
\end{equation}

\subsubsection*{Continuation in the parameter}
Fix $U$. Let $\bar\lambda$ be the right endpoint of the maximal interval starting at zero on which the parameter equations have a solution satisfying \eqref{boot} and \eqref{ass}. By \eqref{actual}, $\log a$ is Lipschitz, so $a$ has a positive limit $\bar a$. Let $\bar\gamma$ be the maximal flow with initial value $T\bar a^{-1}k_{\bar\lambda}$ at $-T$, and denote its maximal time by $\bar t$.

We claim that $\bar t>t_*$. Otherwise fix $t_0\in(-T,\bar t)$. For every $t_0\le t<\bar t$, smooth dependence on the initial data up to $t$, the trace Harnack inequality and \eqref{allcurv} give
\begin{equation}\label{agecontrol}
 \max_{M_1}R_{\bar\gamma(t)}
 =\lim_{\lambda\uparrow\bar\lambda}\max_{M_1}R_{\gamma(t)}
 \le\frac{T-s_*}{t_0+T}\frac{C_*}{s_*}.
\end{equation}
The right side may depend on $U$ and $t_0$, but is independent of $t$. Since $|\Rm|\le CR$, this contradicts the curvature extension criterion at $\bar t$.

Nearby normalized flows now exist slightly beyond $t_*$. For fixed $U$, smooth dependence in \eqref{native} and the bound on $z$ in \eqref{actual} control all space and time derivatives of $X$ up to the one-sided endpoint. On $[-T,t_*]\times M_1$ the maps
\[
 (t,y)\longmapsto (t,F_\lambda(t)y)
\]
solve the parameter flow equation for $(0,X_\lambda)$. Gronwall's inequality bounds their differentials and inverse differentials. Differentiating the equation inductively bounds the $\lambda$-derivative of every spatial and temporal derivative, so these derivatives are Cauchy at $\bar\lambda$. The inverse identity gives smooth convergence of the inverses as well. In particular $V$ converges smoothly. These bounds may depend on $U$.

The reference cylinder is fixed as $\lambda$ varies. Thus \eqref{closeparam} gives strict inequalities in \eqref{boot} and \eqref{ass} at $\bar\lambda$. To check invertibility at the endpoint, apply Section~\ref{sec:7.2} on this limiting background with $d_0=0$. The homogeneous estimates \eqref{init1}--\eqref{init2} hold with $E=0$, so Proposition~\ref{shoot} again gives $\ker M=0$. At a junction the columns of $M$ are unchanged, while $H^0,X^0$ and $\mathbf d$ are recomputed with the right derivative.

If $\bar\lambda<1$, restart the local system from $\bar a$ and the entire limiting family $F_{\bar\lambda}(t)$. Uniqueness at $t_*$ and continuity preserve the strict bounds for a short interval, contradicting maximality. Thus the parameter curve reaches $\lambda=1$.

\subsubsection*{The time translation}
Let $F_U=I_U\circ F_1(t_*)$, $a_U=a(1)$ and $t_U=-T+a_U(T-s_*)$. Extend $g_2$ to its maximal forward time if necessary. At $\lambda=1$, uniqueness identifies $\widetilde g_1$ with $I_U^*g_2$ from $-T$ through $t_U$. Thus \eqref{distcl} gives
\begin{equation}\label{endmetric}
 e^{-\delta_U}g_1(t_*)\le F_U^*(a_U^{-1}g_2(t_U))\le e^{\delta_U}g_1(t_*),
 \qquad a_U\to1.
\end{equation}
Since $t_U-t_*=(T-s_*)(a_U-1)$ and $T=e^U$, the bound $a_U-1=O(U^{-M_0})$ alone does not control $t_U$. For $V_i(t)=\vol_{g_i(t)}M_i$, \eqref{endmetric} gives $|\log(a_U^{-2}V_2(t_U)/V_1(t_*))|\le2\delta_U$. The scalar curvature stays positive on any such extension. By \eqref{volumeordering} and $a_U\to1$, $V_2(t_U)>V_2(0)$ for large $U$, so strict volume decrease forces $t_U<0$.

By \eqref{reparam}, $k_1$ converges on a fixed unit cylinder to the standard cylinder, so $V_2(-T)\ge cT^2$ along our sequence. It follows from the monotonicity of the volume that $V_2(-\infty)=\infty$. Thus $t_U\to t_2$, where $t_2$ is the unique negative time such that $V_2(t_2)=V_1(t_*)$.

Put $h_U=a_U^{-1}g_2(t_U)$. For $x,y\in M_1$, \eqref{endmetric} gives
\begin{equation}\label{enddistance}
 e^{-\delta_U/2}d_{g^*}(x,y)\le d_{h_U}(F_Ux,F_Uy)
             \le e^{\delta_U/2}d_{g^*}(x,y).
\end{equation}
Since $h_U\to g_2(t_2)$ smoothly, $F_U$ and $F_U^{-1}$ are uniformly Lipschitz in the fixed metrics $g^*$ and $g_2(t_2)$. By compactness, a common subsequence converges uniformly to mutually inverse maps. Passing to the limit in \eqref{enddistance} shows that the limit $F$ preserves distances. By the Myers--Steenrod theorem, $F$ is a smooth diffeomorphism and $g_1(t_*)=F^*g_2(t_2)$.

Set $b_0=t_2-t_*$. On every compact time interval ending at $t_*$, the flows $g_1(t)$ and $F^*g_2(t+b_0)$ are complete with bounded curvature. Kotschwar's backward uniqueness theorem \cite[Theorem~1]{Ko} and forward uniqueness for Ricci flow on closed manifolds give the assertion on the common time interval.\qed

\begin{proof}[Proof of Theorem~\ref{main}]
By Corollary~\ref{compactness} both manifolds are compact and simply connected. Take the uniform entropy constant $A$ of Proposition~\ref{path} and set $B_{\rm ext}=2$. For the resulting $D,J,\sigma$ in Proposition~\ref{criterion}, choose the harmonic map heat flow coordinates as in Section~\ref{sec:match}, with a fixed axial alignment. The first coordinate family and its center $p$ are fixed for all $U$. The equivariant charts enter only in the path construction, and the $C^6$ estimate holds in the original chart. Since $\mathcal I_\sigma(k,B)\le\|B\|_{L^1(k)}$, the two terms in \eqref{budget} are each at most one. Proposition~\ref{criterion} now gives the required fixed diffeomorphism and time translation.
\end{proof}

\section{Asymptotic shrinkers and the case of rank one}\label{sec:8}

\subsection{Asymptotic shrinkers}\label{sec:shrinker}
There are two separate convergence statements to check. To classify the shrinkers we take base points of bounded reduced distance, which may move with the scale. To use the cylindrical expansion and the Gaussian estimates we need a single point of $M$ that stays in the central region for all sufficiently negative times. We first obtain subsequential convergence at moving centers and then establish the required control along a fixed worldline.

\begin{lemma}\label{pifinite}
Let $(M,g(t))$, $-\infty<t\le 0$, be a four-dimensional $\kappa$-solution. Then $\pi_1(M)$ is finite and the lifted flow on the universal cover is also a $\kappa$-solution.
\end{lemma}
\begin{proof}
A ball in the cover projects onto the ball of the same radius. Thus a curvature bound on the ball in the cover holds on its image, and the volume of the ball in the cover is at least that of its image. Applying \eqref{volinput} as in the ancient case, we obtain the noncollapsing estimate on the cover.

Fix a pole $(p_0,0)$. For any $s_j\to\infty$ take $p_j$ with $\ell_{p_0}(p_j,s_j)\le2$. As in \cite[(25.5) and the proof of Proposition~39.1]{KL}, we have $s_jR(p_j,-s_j)\le C$. Lemma~\ref{finitecur} now gives a positive volume ratio at scale $\sqrt{s_j}$ and curvature bounds on all fixed rescaled balls. The trace Harnack inequality extends the bounds to the same sets at earlier times. These contain the corresponding earlier balls since the metric decreases. Local derivative estimates, starting at rescaled time $-3$, and the injectivity radius bound at time $-1$ give a subsequence of $s_j^{-1}g(s_jt)$ converging smoothly on $[-2,-1]$ to a complete pointed flow. This order of argument verifies Assumption~B of \cite{CMZ} for a subsequence of \emph{every} sequence of scales.

By \cite[Theorem~1.1(1),(2)]{CMZ} the limit is a shrinking soliton and its entropy is the limiting pointed Nash entropy. It is nonflat. Indeed a complete flat shrinker is Gaussian, with entropy zero, whereas the reduced volume based at $(p_0,0)$ starts at one and decreases strictly below one on a nonflat flow smooth at the pole, by Perelman's rigidity theorem \cite{Per}. Apply \cite[Corollary~1.2]{CMZ} to identify the logarithm of its limit with the same entropy. This entropy is finite, so \cite[Theorem~1.1]{Ba} gives finiteness of the fundamental group.
\end{proof}

Assume that $M$ is compact and simply connected. For a compact limit, the convergence embeddings are eventually onto. Nonnegative curvature operator implies nonnegative isotropic curvature, so the limit is locally symmetric by \cite[Corollary~3.1]{LNW}. At time $-1$, $\Delta f=2-R$ is constant, hence zero by integration. Thus $f$ is constant, $\Ric=g/2$ and the diameter is at most $\pi\sqrt6$ by Myers' theorem. If $\diam_{g(-s)}M/\sqrt s$ were unbounded, continuity would give a sequence tending to infinity with this ratio equal to $\pi\sqrt6+1$. The limit would be compact with this diameter, a contradiction.

With rescaled diameters bounded, smooth convergence on the whole manifold along subsequences also bounds $s\max_M R(\cdot,-s)$. The curvature operator is nonnegative, so this scalar curvature bound makes the flow Type~I. Since $\Rm\ge0$ implies the weak $\mathrm{PIC}2$ condition, Theorem~1.3 and Corollary~1.4 in \cite{LR} apply.

By \cite[Corollary~3.1]{LNW} and nonflatness, a noncompact limit is $(\IR^k\times S^{4-k})/\Gamma$, $k=1,2$. Tracing the shrinker equation along the round factor as above gives $\Ric_{S^{4-k}}=g_{S^{4-k}}/2$ at time $-1$ and shows that the lifted potential is constant on each sphere. Its Euclidean Hessian is $g_{\IR^k}/2$, so after translation it is $|x|^2/4$ plus a constant. Thus $\Gamma$ preserves the central sphere and acts freely and faithfully on it. In particular, $\Gamma$ is finite.

A tubular neighborhood of the image of the central sphere is orientable, since it embeds in $M$. If $k=1$, every fixed-point-free isometry of $S^3$ preserves orientation. Hence the action on the line is trivial and the limit is $\IR\times (S^3/\Gamma)$.

Suppose $k=2$ and $\Gamma\ne1$. Every nonidentity element reverses orientation on $S^2$, so $\Gamma$ has order two and its generator acts by the antipodal map. Orientability forces its axial action to be a reflection. The quotient has no nonzero parallel two-form. Indeed, the lift of such a form is a constant linear combination of the two area forms, since the sphere admits no parallel one-forms. The generator negates both area forms.

If $b_2(M)>0$, choose a nonzero harmonic two-form on each rescaled slice in the convergent sequence. By the formula in Section~\ref{sec:5}, each form is parallel and can be normalized to have pointwise norm one. In the convergence charts, the parallel equation bounds every derivative on compact subsets. A diagonal subsequence would give a unit parallel two-form on the quotient. This contradiction gives $b_2(M)=0$ and simple connectivity gives $H^2(M;\F)=0$ as before. But the convergence embeddings carry the central $\mathbb{RP}^2$ and its normal bundle $\mathbf 1\oplus\gamma$ into $M$, contrary to Lemma~\ref{rp}.

To study convergence along a fixed worldline we now allow noncompact solutions as well. By \cite[Theorem~1.1(3)]{CMZ} the smooth limit at reduced distance centers and the metric flow limit along the same subsequence agree on $[-2,-1]$. Thus a prescribed cylindrical tangent occurs among these smooth limits. Self-similarity extends the identification of the two limiting shrinkers to all negative times.

Take $z_s$ with $\ell(z_s,s)\le2$. If $\ell(q,s)\le3$, then $d_{-s}(q,z_s)\le C\sqrt s$ by \cite[(39.6)]{KL}. Along any sequence $s\to\infty$, first take a limit at $z_s$ by Lemma~\ref{pifinite}, then pass to a limit of $q$ in a bounded rescaled ball. By \cite[Corollary~3.1]{LNW} and the trace argument above, the scalar curvature of the shrinker is $d/(2|t|)$ for $-2<t<-1$, where $d\in\{2,3,4\}$ is the dimension of its compact factor upstairs. Hence at $-1$ it belongs to $\{1,3/2,2\}$ by continuity. Consequently, for all sufficiently large $s$,
\[
 \ell(q,s)\le3\quad\Longrightarrow\quad sR(q,-s)\le5/2 .
\]
Choose $s_0$ beyond this threshold and fix $p=z_{s_0}$. Until a first time at which $\ell(p,s)$ reaches three, extending a minimizing curve by the constant path at $p$ gives
\[
 2\sqrt s\,\ell(p,s)\le 4\sqrt{s_0}
     +\int_{s_0}^s\sqrt u\,R(p,-u)\,\dd u
     \le 5\sqrt s-\sqrt{s_0}.
\]
Continuity rules out a first hit. Thus $\ell(p,s)\le5/2$ for every $s\ge s_0$.

Now $sR(p,-s)$ is continuous and bounded with only the three possible cluster values above, so it converges. If one limit is a standard cylinder, all have the same Euclidean dimension $k$. For $R+|\nabla f|^2=f$ at $-1$ one has $e^\mu=(4\pi)^{-2}\int e^{-f}\,\dd\mu_g$. Lifting $f$ preserves this normalization, so a finite quotient lowers the entropy by $\log|\Gamma|$. Equality of the entropies at the centers excludes nontrivial quotients. Homogeneity of the standard cylinder now gives the same pointed limit at $p$ along every subsequence, hence smooth convergence of the rescaled slices at all scales.

For the remaining quotient case $k=1$, assume now that $M$ is orientable, as it is on the universal cover. A neighborhood of the central sphere quotient embeds in $M$. The orientation argument above therefore gives a product $\IR\times Y$, $Y=S^3/\Gamma$, for each subsequential limit. The entropy fixes $|\Gamma|$. There are only finitely many possible unpointed products. Indeed, there are finitely many groups of a given order and each has only finitely many real orthogonal representations of dimension four up to conjugacy, by decomposition into irreducibles. For each product the set of pointed isometry classes is compact, since the line acts by translations and $Y$ is compact. Different products give disjoint sets. The cluster set of the continuous family of pointed rescaled slices is connected, being the intersection of the nested compact closures of its tails. Hence only one product occurs. In particular $p$ is a neck center for this product at every sufficiently large scale, with any prescribed accuracy. Otherwise a sequence of exceptions would have a pointed subsequential limit on the same product.

To apply \cite[Definition~2.4]{BL}, use \cite[Theorem~1.2]{Lu} with $r_0=r/\sqrt{10}$ and $v_0=\omega_4/20$ by volume comparison, decreasing the dimensional pseudolocality constant if necessary. The metric decreases, so the smaller initial ball is contained in the later ball of the same radius. This verifies the coordinate hypotheses also on truncated time intervals.

When $Y$ is inhomogeneous, the unpointed limit does not determine the marked point. To establish pointed convergence before applying \cite[Proposition~6.49]{BL}, we use \cite[Theorem~5.1]{BL} with spatial order at least ten and a fixed sufficiently negative spectral cutoff. This requires only the necks just obtained and pseudolocality. Write $A$ for the retained modes and $b$ for the high-mode error including the exponential cutoff term. On the backward half-line,
\[
             \|A\|=O(L^{-1}),\qquad b+\|A_{<0}\|=O(L^{-2}).
\]
These bounds follow from \cite[Theorem~5.1, (5.7) and (5.9)--(5.11)]{BL}. In case (a), forward exponential decay from arbitrarily early times forces vanishing on the initial half-line. In (5.10) a positive maximum $a$ would satisfy $(1/a)'\ge\sqrt2-\beta$ in time $\tau$, which is impossible on a backward half-line. In (5.11) the magnitude $a$ of the negative minimum satisfies $a'\ge(\sqrt2-\beta)a^2$. Backward integration and (5.9) give the first bound. If only part (e) occurs, there is exponential decay backwards. The second bound follows from (5.7).

Since $Y$ is inhomogeneous, $\Gamma\ne1$. Every mode of nonnegative eigenvalue is rotationally invariant on the spherical cover. Indeed, a first spherical harmonic on the quotient would give a nonzero fixed vector for $\Gamma$, and all higher nonconstant spherical modes have negative eigenvalue. This follows from the trace spectrum $1-l(l+2)/4-j/2$ and the nonpositive curvature action on the other blocks, with $l,j$ the spherical and Hermite degrees.

The cutoff radius tends to infinity by the bound on $b$. On fixed cylinders the perturbation therefore differs from a rotational block tensor of size $O(L^{-1})$ by $O(L^{-2})$ in $L^2$. Interpolation with the uniform $C^{10}$ bound gives $O(L^{-3/2})$ in $C^1$ on smaller cylinders, using $a^9+a^{-3}L^{-2}$ at scale $a=L^{-1/6}$. The spherical component of the tension vanishes on rotational blocks. Thus for the bounded coordinates $(x,y)$ of $p$,
\[
          \partial_\tau x=x/2+O(L^{-1}),\qquad
          |\partial_\tau y|=O(L^{-3/2}).
\]
Integrating backwards gives $x\to0$ and a limit for $y$, hence pointed convergence on the quotient. For any two cylindrical worldlines, the curvature bounds on the two end balls of radius $\sqrt{s}$ and \cite[Lemma~8.3(b)]{Per} bound the backward distance derivative by $C/\sqrt{s}$ when the distance exceeds $2\sqrt{s}$. Integration gives the $O(\sqrt{s})$ bound required in \cite[Definition~2.7]{BL}.

\subsection{The case of one axial variable}\label{sec:oneaxis}
Let $k=1$ and suppose that $M$ is compact and simply connected. We first rule out a quotient $Y=S^3/\Gamma$ with $\Gamma\ne1$. For this we need a strictly convex cross-section of the neck. The quadratic matrix in Appendix~\ref{app:comparison} is nonzero, since otherwise the heat equation argument at the end of Section~\ref{sec:null} would rule out compactness. That argument requires only the cylindrical estimates and Sections~\ref{sec:2} and~\ref{sec:3}, and applies before we identify $Y$.

Let $z$ be the axial coordinate and $g_Y$ the metric on $Y$. By \eqref{eq:blspace}, \eqref{eq:blsecond} and \eqref{eq:blleading}, near $z=1$ we have
\[
 G=\left(1+\frac{3}{4L}\right)\dd z^2
 +\left(1-\frac{z^2-2}{4L}\right)g_Y
 +O_{C^2}((1+\log L)L^{-2}).
\]
The two-sided hypersurface $\{z=1\}$ separates the simply connected manifold $M$. Let $A$ be the closure of the component locally on the side $z>1$. For the outward unit normal $\nu$, we have $\langle\nabla_{\cdot}\nu,\cdot\rangle=g_Y/(4L)+O((1+\log L)L^{-2})$ on $\partial A$, so the boundary is strictly convex for large $L$.

We show that any connected compact four-dimensional domain $A$ with nonnegative sectional curvature and nonempty strictly convex boundary has simply connected boundary. Write $d$ for the intrinsic distance to $\partial A$. At an interior point $x$ let $n$ be the terminal velocity of a unit-speed minimizing geodesic from $\partial A$ and write a unit vector as $v=v^\perp+\ip{v}{n}n$.

Extend $v^\perp$ back by parallel translation and vary the tangential component along the geodesic linearly from zero to $\ip{v}{n}$. Vary the initial point on $\partial A$ and the endpoint along the geodesic through $x$ with velocity $v$. The lengths give a smooth upper support for $d$ along the latter geodesic, with first derivative $\ip{v}{n}$ and second derivative at most $-c|v^\perp|^2$, where $c>0$ bounds the principal curvatures below. Indeed, the perpendicular field is parallel, the curvature term is nonpositive and the initial boundary term is minus the second fundamental form.

Thus along any unit-speed minimizing geodesic the upper supports for $1-e^{-d}$ have second derivative at most $-c_0=-e^{-\diam A}\min\{c,1\}$. This gives strict concavity even at the cut locus. After adding $c_0r^2/4$ in arc length $r$, a negative interior minimum relative to a chord would contradict the upper support inequality. Strict convexity keeps minimizing geodesics between interior points in the interior. Hence $d$ has a unique maximum point $o$.

For $x\ne o$ in the interior, strict concavity implies that the initial direction towards $o$ has positive inner product with every minimizing normal $n$ at $x$. Upper semicontinuity of the set of normals and a partition of unity give a smooth vector field on $A\setminus\{o\}$ with this property. Take the inward unit normal in a boundary collar and bound the speed near $o$ by the distance to $o$ so the flow cannot reach it in finite time.

By first variation the right derivative of $d$ along this field is the minimum of its inner products with the minimizing normals. It has a positive lower bound on compact sets away from $o$. The reverse flow therefore retracts $A\setminus\{o\}$ onto $\partial A$, with continuous hitting time by transversality in the collar.

A small coordinate ball about $o$ contains $\{d\ge a\}$ for some $0<a<d(o)$. The forward flow carries the whole boundary into this punctured ball in finite time by the uniform increase on $\{d\le a\}$. The punctured ball is connected and simply connected, so the retraction shows that $\partial A$ is also connected and simply connected.

Here $\partial A=S^3/\Gamma$, so $\Gamma$ is trivial. We can now prove the pinching required in \cite[Theorem~1.4]{BDNS} using the standard cylinder.

The next argument applies to any four-dimensional $\kappa$-solution with standard asymptotic shrinker $\IR\times S^3$ at reduced distance centers, including a noncompact solution. For an orthonormal frame $e$ put $\omega_1=e_1\wedge e_3-e_2\wedge e_4$ and $\omega_2=e_1\wedge e_4+e_2\wedge e_3$. Write
\[
 \Phi=\min_e\sum_{\alpha=1}^2
          \ip{\Rm\,\omega_\alpha}{\omega_\alpha}.
\]
We claim that $\Phi\ge cR$ for some $c>0$ at all sufficiently negative times. Otherwise there are $t_j\to-\infty$ and $p_j\in M$ with $\Phi(p_j,t_j)/R(p_j,t_j)\to0$. Set $\Lambda_j=R(p_j,t_j)$ and $g_j(u)=\Lambda_jg(t_j+u/\Lambda_j)$ for $u\le0$. For each fixed $j$ the original base time $0$ of the asymptotic shrinker becomes $-\Lambda_jt_j>0$ in the extended rescaled flow. Thus Assumption~A of \cite{LZ} holds separately for every $j$. No uniform lower bound for $-\Lambda_jt_j$ is needed. The trace Harnack inequality bounds curvature on each past half-line by the bound at its final time, up to a dimensional factor. By \cite[Theorem~1.3]{LZ} a subsequence converges smoothly in the pointed sense to a $\kappa$-solution with
\[
                  R(p_\infty,0)=1,\qquad \Phi(p_\infty,0)=0.
\]
The same theorem gives two possibilities for the limit. It is a shrinking round sphere or has the standard round cylinder as an asymptotic shrinker. Both round models satisfy $\Phi=R/3$ in dimension four. Indeed, they are conformally flat, so $R_{1234}=0$ and the sum of the four mixed sectional curvatures is $R/3$ in every orthonormal frame. Consequently the limit has $\Phi>0$ somewhere at an earlier time $u_0<0$, by smooth convergence to the shrinker in the second case.

In an orthonormal frame evolving by $\partial_u e_i=\Ric^\sharp e_i$, the reaction term of the curvature operator is $2(\Rm^2+\Rm^\#)\ge0$. Indeed, in an eigenbasis the quadratic form of $\Rm^\#$ is a sum of squares weighted by products of nonnegative eigenvalues. At any point extend a minimizing frame by radial parallel translation on the time slice and then by the stated time evolution. At the point the first spatial covariant derivatives and the rough Laplacians of the frame vanish. The resulting smooth upper support $F$ of $\Phi$ satisfies $(\partial_u-\Delta)F\ge0$ there.

Choose a connected relatively compact smooth domain containing both the earlier point and $p_\infty$. Let $w$ solve the heat equation with zero boundary data and nonzero smooth initial data $0\le w(\cdot,u_0)\le\Phi(\cdot,u_0)$ supported in the interior. Then $w\le\Phi$ through time zero. Indeed, at a first zero of $\Phi-w+\eps(1+u-u_0)$, replacing $\Phi$ by $F\ge\Phi$ preserves the zero and the minimum over all preceding times. The heat operator there is at most zero, whereas the support inequality makes it at least $\eps$. Letting $\eps\downarrow0$ gives the comparison. The strong maximum principle yields $\Phi(p_\infty,0)\ge w(p_\infty,0)>0$, a contradiction. Since $|\omega_1+i\omega_2|^2=4$ and $|\Rm|\le CR$, this is the uniform PIC estimate for both the compact and the noncompact cases.

We return to the compact simply connected case. The mixed sectional curvatures of the leading warped product at $z=1$ are $1/(4L)+O(L^{-2})$ and the tangential ones tend to $1/4$. The $C^2$ remainder changes the curvature operator by $o(L^{-1})$. Thus it is positive there and, by \cite[Theorem~A.7]{KL}, on the entire slice. As $M$ is simply connected, Hamilton's theorem \cite{Ham86} gives $M\cong S^4$.

Here $\Rm\ge0$ gives weak $\mathrm{PIC}2$ and $|\Rm|\le C R$. On an early half-line the trace Harnack inequality bounds $R$ by its maximum on the last slice. With the pinching just proved and the given noncollapsing, this verifies \cite[Definition~1.1]{BDNS}. The cylindrical shrinker excludes shrinking spheres. By \cite[Theorem~1.4]{BDNS}, the flow is Perelman's four-dimensional ancient oval up to scaling, a fixed diffeomorphism and time translation. Forward uniqueness extends the identification, since a round extinction of the model cannot precede a smooth time of the given flow.

\subsection{The case of rank one}\label{sec:null}
For $Q=(0,q)$ with $q>0$ we use the axial coordinate in the kernel of the quadratic mode. The construction works on compact and noncompact solutions alike.

\begin{proof}[Proof of Theorem~\ref{rank}]
\noindent\textit{Step 1. Initial data.} Put $s_*=e^{L_*}$, $t_*=-s_*$ and $T=e^U$ with $U\ge2L_*$. Choose the $x_1$-axis in the kernel of the exact matrix in Section~\ref{sect:gauge}. For any fixed $D,J,m\ge10$, the projection argument in Appendix~\ref{app:comparison} gives
\[
 \|G_s-(\dd x_1^2+G'_s(x_2,\omega))\|_{C^m(|x|\le5D\sqrt{\log L})}
       \le C L^{-J},\qquad L\ge L_* .
\]
Fix these coordinates and the point $p$ of Section~\ref{sect:gauge} independently of $T$. Put $f_T=x_1$ at $-T$. Since $\dd x_1$ is a parallel unit covector for the product metric, comparison of the inverse metrics and connections gives
\[
 \big\||\dd f_T|_{G_T}-1\big\|_{C^0}+
 \|\nabla^2_{G_T}f_T\|_{C^{m-2}}\le C U^{-J}.
\]
Only spatial derivatives enter here.

Let $D_U=D\sqrt{\log U}$ and $F_T=\chi(x/D_U)f_T$ for a smooth cutoff supported in $|x|\le2$ and equal to one on $|x|\le1$. On the transition annulus $|f_T|\le2D_U$, and the cutoff derivatives of orders $j=1,2$ are $O(D_U^{-j})$. Hence
\[
 \sup\left(|\dd F_T|_{G_T}+|\nabla^2_{G_T}F_T|_{G_T}\right)\le C .
\]
We shall recover the unit normalization at the single point $p$.

Let $u_T$ solve the heat equation on $[-T,t_*]$ with initial value $\sqrt T F_T\circ\Phi_T$, extended by zero. By bounded geometry for fixed $T$, the argument in Step~1 of the proof of Proposition~\ref{tail} gives a bounded solution with bounded first and second derivatives. The bounds may depend on $T$. From
\[
             (\partial_t-\Delta)|\dd u_T|^2=-2|\nabla^2 u_T|^2
\]
and the maximum principle, it follows that
\begin{equation}\label{clipgrad}
       \sup_{M\times[-T,t_*]}|\dd u_T|\le C,\qquad
       |\dd u_T|(p,-T)=1+O(U^{-J}).
\end{equation}
Denote $A_T=\nabla^2u_T$. By \eqref{hessevol}, $(\partial_t-\Delta_L)A_T=0$.

\medskip
\noindent\textit{Step 2. An estimate for the Hessian.} We claim that for any given $M_0>0$, we can choose $D$ and $J$ sufficiently large such that
\begin{equation}\label{in}
 \hatN_b(A_T,U)\le C U^{-M_0},\qquad
 \hatN_b(\Ric,U)\le C e^{-U/2}.
\end{equation}
The rescaled initial Hessian $\nabla^2_{G_T}F_T$ is $O(U^{-J})$ on $|x|\le D_U$ and bounded on the transition annulus. Any curve from $p$ to the annulus has length at least $cD\sqrt{T\log U}$ before it first leaves the inner cylinder. Thus by volume comparison, the contribution from the annulus is at most $Ce^{-cbD^2\log U}$, proving the first bound.

For the Ricci term we use a spacetime estimate (cf.\ \cite[Theorem~1.1]{Pet}). Evolve $r_{2T}$ by heat on $[-2T,-T]$ as in \eqref{vheat}. For $Z=\exp[-b(v^2+2(t+2T))/(4T)]$,
\[
 Z^{-1}(\partial_t-\Delta)Z
 =-\frac b{2T}(1-|\nabla v|^2)-\frac{b^2v^2}{4T^2}|\nabla v|^2\le0 .
\]
Since $v-r_{2T}$ is bounded for fixed $T$, $(Z-\epsilon)_+$ is a compactly supported subsolution. Integrating against the evolving volume form and letting $\epsilon\downarrow0$ gives $\int_T^{2T}\!\int_M RZ\,\dd\mu_{-s}\dd s\le\int_M Z(-2T)\,\dd\mu_{-2T}\le C_bT^2$. By \eqref{vheat} and $sR(p,-s)\le C$, we have $0\le v\le C\sqrt T+r_s$, hence $Z\ge c_b e^{-br_s^2/s}$. Thus \eqref{dyad} for $\Ric$ with $D=0$ and $w\le1$ gives
\[
 T^{5/2}\hatN_b(\Ric,U)
 \le C_b\int_T^{2T}s^{3/2}\hatN_b(\Ric,\log s)\,\dd s
 \le C_b\int_T^{2T}\!\int_M RZ\,\dd\mu_{-s}\dd s\le C_b T^2 .
\]

For a tensor $H$, write $a_0(H,L)$ for the $g_S$-moment of $s^{-1/2}(\Phi_s)_*H$. It is the only moment with positive eigenvalue in this normalization. To make it vanish at $L_*$, set
\[
 c_T=\frac{a_0(A_T,L_*)}{a_0(\Ric,L_*)},\qquad H_T=A_T-c_T\Ric.
\]
The denominator is $s_*^{-1/2}(1/2+o(1))$ as $L_*\to\infty$. At the fixed time $t_*$ the numerator pairs the Hessian with a fixed smooth compactly supported tensor density. One integration by parts transfers a derivative to that density, so \eqref{clipgrad} gives $|c_T|\le C_{L_*}$ uniformly in $T$. Thus \eqref{in} gives
\begin{equation}\label{initial2}
 a_0(H_T,L_*)=0,\qquad
\hatN_b(H_T,U)\le C_{L_*}U^{-M_0}.
\end{equation}

We first choose $b$ as in Section~\ref{sec:3} and $P$ as in Lemma~\ref{momfinite}. We then take $M_0>P+2$ and choose $D,J,m$ sufficiently large with $J\ge M_0+2$ and $m\ge10$. Finally, we increase $L_*$. This order is possible by the uniform leading coefficient bounds used to choose $P$. For $h_T=s^{-1/2}(\Phi_s)_*H_T$, \eqref{initial2} and \eqref{zeroterm} give
\begin{equation}\label{small}
 \hatN_b(H_T,L)\le C_{L_*}U^{-M_0}(U/L)^P,\qquad L_*\le L\le U.
\end{equation}

\medskip
\noindent\textit{Step 3. The limiting function.} On the fixed cylinder of radius twelve, \eqref{small} and the initial condition give
\[
 \sup_{L_*\le L\le U}\|U^{M_0-P}h_T(L)\|_{L^1}\le C_{L_*},\qquad
 h_T(U)=\nabla^2_{G_T} f_T-c_T T^{-1/2}\Ric_{G_T}.
\]
By Step~1, the $C^1$ norm of $U^{M_0-P}h_T(U)$ is bounded. The shift adds the zeroth-order term $-h_T/2$ in time $\tau$. The fixed-cylinder estimate in Section~\ref{sec:initial} with $j=1$ gives
\begin{equation}\label{dH}
 \sup_{s_*\le s\le T} s|\nabla H_T|(p,-s)\le C_{L_*}U^{P-M_0}.
\end{equation}

We compare the vector $V_T=\nabla u_T$ and the covector $\dd u_T$ at the same fixed point $p$. By the contracted Bianchi identity, we have
\[
 \partial_t V_T=2\Ric^\sharp V_T+\nabla\Delta u_T=2\cB_g H_T,\qquad
 \partial_t(\dd u_T)=\dd\tr_g H_T+c_T\dd R .
\]
As $\partial_t g\le0$ and $\partial_tg^{-1}\ge0$, the vector norm gives the upper bound and the covector norm the lower bound in
\[
 -C|\nabla H_T|-|c_T|\,|\nabla R|
 \le \partial_t|\nabla u_T|\le C|\nabla H_T|.
\]
These inequalities hold almost everywhere by local Lipschitz continuity of the norm. The expansion at $p$ gives $|\nabla R|(p,-s)\le C s^{-3/2}$. Integrating from $-T$ to $-s$ and using \eqref{clipgrad} and \eqref{dH}, we obtain
\begin{equation}\label{nonzero}
 \big||\nabla u_T|(p,-s)-1\big|
 \le C_{L_*}\left(U^{-J}+U^{P+1-M_0}+s^{-1/2}\right).
\end{equation}

We normalize the solution by subtracting $u_T(p,t_*)$. Interior estimates for $\dd u_T$ and \eqref{clipgrad} bound the Hessian on compact subsets. Integrating $\partial_t u_T=\Delta u_T$ at $p$ and then using the gradient estimate, we obtain a bound for $u_T$ on compact subsets. By higher order estimates and a diagonal argument, we obtain a subsequence converging smoothly on compact subsets of $M\times(-\infty,t_*]$ to a solution $u$ of the heat equation, with $c_T\to c$. For each fixed $L$ the right side of \eqref{small} tends to zero, and its weight has a positive lower bound on every compact subset. Thus $\nabla^2u=c\Ric$. Taking the trace and divergence, we obtain
\[
 u_t=cR,\qquad
 \Ric(\nabla u,\cdot)=-\tfrac c2\dd R,\qquad
 \partial_t\nabla u=2\Ric^\sharp\nabla u+c\nabla R=0.
\]
Thus $I=|\nabla u|^2+c^2R$ is spatially constant. It is also constant in time. For $c=0$, this is immediate from $\Ric(\nabla u,\cdot)=0$. For $c\ne0$, $c\partial_t g=-\cL_{\nabla u}g$ gives $c\partial_t R=-\nabla u(R)$, and $\partial_t|\nabla u|^2=-2\Ric(\nabla u,\nabla u)=c\nabla u(R)$. In \eqref{nonzero}, we first let $U\to\infty$ with $s$ fixed and then let $s\to\infty$. Since $R(p,-s)\to0$, we get
\begin{equation}\label{rankunit}
                     |\nabla u|^2+c^2R\equiv1.
\end{equation}
If $u$ were constant on a time slice, $\nabla^2u=c\Ric$ and $R>0$ would give $c=0$, contradicting \eqref{rankunit}.

If $M$ is compact, integrating $\Delta u=cR$ yields $c=0$. Then $u$ is harmonic on each time slice and $|\nabla u|=1$, a contradiction. If $c=0$ and $M$ is noncompact, $\nabla u$ is a time-independent parallel unit vector field and $u_t=0$. Each integral curve of $\nabla u$ meets $\{u=0\}$ exactly once, giving a global product decomposition. If $c\ne0$, setting $F=u/c$, we obtain
\[
 \nabla^2F=\Ric,\qquad \partial_t\nabla F=0,\qquad
 |\nabla F|^2+R=c^{-2},\qquad \partial_tg=-\cL_{\nabla F}g.
\]
Since $\nabla F$ is bounded, it is complete. By the uniqueness theorem of Chen and Zhu \cite{CZ}, the conclusion extends forward in time. Indeed, we compare the solution with the self-similar flow if $c\ne0$, and with the product of the static line and the short-time flow on the other factor if $c=0$. The fixed splitting persists at any putative last time by smooth convergence and continues past it since the other factor remains complete with bounded curvature.
\end{proof}

The argument extends to the cylinders in Section~\ref{sec:oneaxis} and Appendix~\ref{sec:A}. Write the cylinder as $\IR^k\times Y$, with $k=2$, $Y=S^2$, or $k=1$, $Y=S^3/\Gamma$. Suppose the exact quadratic matrix vanishes. Take $\Pi=0$ in Appendix~\ref{app:comparison}. With the order chosen there for radius factor $5D$, the metric differs from the cylinder by $O_{C^m}(L^{-J})$ on $|x|\le5D\sqrt{\log L}$ for any prescribed $J,m$. This argument includes a shrinking cylinder.

Take $f_T=\langle a,x\rangle$ for a unit axial vector $a$. The estimates in Step~1 follow from this approximation. For $k=1$ we check the only spectral change in Step~2. The shifted eigenvalues in the spherical trace block on $S^3(2)$ are
\[
             \tfrac12-l(l+2)/4-j/2,\qquad l,j\ge0 ,
\]
where $j$ is the Hermite degree. Passing to the quotient can only remove modes. The axial and mixed blocks have nonpositive unshifted spectrum, and the curvature term on the spherical trace-free block is $-1/2$. Hence the shifted positive space is spanned by $g_Y$, with eigenvalue $1/2$, and every other eigenvalue is at most zero. The mode $(l,j)=(1,0)$ on the cover has shifted eigenvalue $-1/4$. For all modes other than $g_Y$, the proof of Lemma~\ref{momfinite} uses only $\mu_\psi\le0$. The Gaussian argument works with one axial variable and compact fiber $Y$, and $\Ric_{g_Y}=g_Y/2$ gives the same denominator in Step~2. Step~3 is unchanged. In particular a zero matrix precludes compactness, for either $k$.

For $k=2$ use the same cutoff and terminal test tensor for both basis vectors and pass to one subsequence. The heat equation, the terminal correction and subtraction of the base value are linear in $a$. For every fixed unit linear combination the same subsequence converges by linearity. Applying \eqref{nonzero}, first letting $U\to\infty$ and then $s\to\infty$ as in Step~3, gives \eqref{rankunit} for that combination. Homogeneity and polarization give
\[
 \nabla^2u_a=c_a\Ric,\qquad
 \langle\nabla u_a,\nabla u_b\rangle+c_a c_b R=\langle a,b\rangle .
\]
The linear functional $a\mapsto c_a$ has a unit kernel vector $a_1$. As above $u_{a_1}$ splits off a line. For a perpendicular unit vector $a_2$, the displayed identity implies that $u_{a_2}$ descends to the three-dimensional factor. This factor is noncompact by the same trace argument. It is simply connected by the covering argument after \eqref{tubecurv} and noncollapsed by the product ball estimate in Appendix~\ref{sec:cover}. The three-dimensional classification \cite{Br} leaves precisely $\cyl$ and $\IR\times\mathrm{Bry}^3$ for the original flow. For solutions with dominant linear mode this recovers \cite[Theorem~1.4]{BL} when $(n,k)=(4,2)$.

\section{Classification of the solutions}\label{sec:9}
For each pair $0<q_1\le q_2$, Bamler and Lai \cite[Theorem~8.40]{BL} construct a solution on $S^4$. Two pairs have the same ratio if and only if $Q'=aQ$ with $a=q'_2/q_2$. By the scaling law and Theorem~\ref{main}, $\rho=q_1/q_2\in(0,1]$ is therefore a complete invariant in full rank up to scaling, time translation and diffeomorphism. Every such solution inherits the axial reflections of its model. By Propositions~\ref{sym} and~\ref{axgap}, it admits continuous axial symmetry precisely when $\rho=1$.

\subsection{Two normalizations of the ellipsoids}\label{sec:normalization}
The issue here is the behavior near extinction. Smooth convergence at each fixed negative time does not directly control the reduced distance based at the extinction point, since the defining action uses the whole interval up to time zero. We truncate that interval and estimate the omitted action uniformly before comparing the normalizations.

The invariant $Q$ fixes a scale, whereas Haslhofer \cite[Theorem~1.2]{H} normalizes the flows by their reduced volume. To compare these choices, fix a compact model constructed in the proof of \cite[Theorem~8.40]{BL}. It is a limit of a single sequence $g_j(t)$ of rescaled flows with extinction time zero and initial ellipsoids
\[
       (b_{1,j}x_1)^2+(b_{2,j}x_2)^2+x_3^2+x_4^2+x_5^2=1,
                    \qquad b_{i,j}\longrightarrow0 .
\]
The construction following \cite[Claim~8.43]{BL} first takes a limit as the dilation tends to infinity, then a limit as the covering parameter tends to zero. For each $j$, take a marked neighborhood of the final model on which the $C^j$ error is less than $1/j$ on $[-j,-1/j]$. Choose an intermediate limit in this neighborhood and then an approximating ellipsoid flow in the same neighborhood. By \cite[Claim~8.41]{BL} its two coefficients can be taken below $1/j$.

Since the limiting manifold is compact, $g_j\to g_\infty$ smoothly on the whole manifold on every compact subinterval of negative times. Both $b_{i,j}$ are eventually positive and we retain the marked reflections. Setting $L'_j=(b_{1,j}+b_{2,j})^{-1}$ and $a_j=b_{1,j}L'_j$ gives (2.1) of \cite{H}.

Write $\mathcal V_j(\sigma)$ for the singular reduced volume at backward time $\sigma$, normalized by $(4\pi\sigma)^{-2}$. To pass to the limit we first remove the part of the action near the extinction time. For $0<\delta<\sigma$ define
\[
 A_j^\delta(y,\sigma)=\inf_{\gamma(\sigma)=y}
 \int_\delta^\sigma\sqrt r\,(R+|\dot\gamma|^2)_{g_j(-r)}\,\dd r
\]
with starting point free. At fixed $\delta$ these actions converge uniformly for $y$ and for $\sigma$ in compact subintervals of $(\delta,\infty)$. The kinetic forms are multiplicatively close, the curvature terms additively close, and constant paths bound the infima.

All the flows, including the limit, shrink to round points by \cite{Ham86} and \cite[Theorem~8.40(c)]{BL}. For small $\delta$ the limit and then all $j\ge j(\delta)$ satisfy
\begin{equation}\label{extinct}
 \diam_{g_j(-\delta)}M\le C\sqrt\delta,\qquad
 \sup_{\delta/2\le r\le\delta}\max_M R_{g_j(-r)}\le C/\delta
\end{equation}
by convergence at fixed scales. Each individual flow also satisfies these estimates for all sufficiently small $\delta$. Let $A_{j,p,\epsilon}$ denote the action based at $(p,-\epsilon)$ with weight $\sqrt{r-\epsilon}$, $0<\epsilon<\delta/2$. Restriction gives the lower bound in
\begin{equation}\label{freeaction}
 \sqrt{1-\epsilon/\delta}\,A_j^\delta\le A_{j,p,\epsilon}
                      \le A_j^\delta+C'\sqrt\delta .
\end{equation}
For the upper bound, the estimate following \cite[(7.15)]{Per} gives a path to time $-\delta/2$ with action at most $4\sqrt{\delta/2-\epsilon}$. Join this endpoint to the free starting point on $[\delta/2,\delta]$ by a constant-speed $g_j(-\delta)$-geodesic. By \eqref{extinct} and $\Ric\ge0$ the action of this segment is $O(\sqrt\delta)$. The remaining weight is at most $\sqrt r$.

As $\delta\downarrow0$ the free actions increase, and \eqref{freeaction} at one fixed cutoff bounds the limsup of the based actions. Thus \eqref{freeaction} identifies their limit as $\epsilon\downarrow0$ with $A_j^0=\sup_\delta A_j^\delta$, independently of $p$. The uniform $O(\sqrt\delta)$ error for $j\ge j(\delta)$ yields locally uniform convergence of the singular reduced distances $A_j^0/(2\sqrt\sigma)$ and hence of the volumes.

At round extinction $rR_\infty\to2$ uniformly. Dropping the kinetic energy and testing constant paths give limiting reduced distance two. Since $\sigma^{-2}\vol_{g_\infty(-\sigma)}M\to96\pi^2$, we obtain $\mathcal V_\infty(0+)=v_4=6e^{-2}$.

To estimate the singular reduced volume at large scales, start a path at $(p,-1)$ and join it to the original path over $[1,2]$. The extra action is bounded uniformly. We obtain, for $\sigma\ge2$ and $\alpha=\sqrt{1-1/\sigma}$,
\[
 \ell_{\rm sing}(y,\sigma)\ge\alpha\,\ell_{p,-1}(y,\sigma-1)-C/\sqrt\sigma .
\]
H\"older's inequality gives
\[
 \mathcal V_\infty(\sigma)\le e^{C/\sqrt\sigma}
 \mathcal V_{p,-1}(\sigma-1)^\alpha
 \left(\frac{\vol_{g_\infty(-\sigma)}M}{(4\pi\sigma)^2}\right)^{1-\alpha}.
\]
By \eqref{tubecurv} and Lemma~\ref{tube} the rescaled diameter is $O(\log\sigma)$, so the last factor has limsup at most one by volume comparison. The reduced volume based at $(p,-1)$ tends to $v_2=2/e$ by \cite[Corollary~1.2]{CMZ}. It follows that $\limsup_{\sigma\to\infty}\mathcal V_\infty(\sigma)\le v_2$.

Put $v_3=2\sqrt{\pi/e^3}$. Since $v_2<(v_2+v_3)/2<v_4$, there are two fixed positive scales at which $\mathcal V_\infty$ lies strictly above and strictly below $(v_2+v_3)/2$, respectively. By local uniform convergence the same holds for $\mathcal V_j$ for large $j$. Choose $\sigma_j$ between these scales with $\mathcal V_j(\sigma_j)=(v_2+v_3)/2$ and pass to a subsequence with $\sigma_j\to\sigma_\infty>0$. The flows $\sigma_j^{-1}g_j(\sigma_j t)$ now have normalization (2.8) of \cite{H}, starting times tending to $-\infty$ and limit $\sigma_\infty^{-1}g_\infty(\sigma_\infty t)$.

At time $-1$ let $w_{1,j}$ and $w_{2,j}$ be the intrinsic diameters of the fixed hypersurfaces $\{x_2=0\}$ and $\{x_1=0\}$, respectively, as in \cite[(2.10)]{H}. They are bounded above and away from zero. Indeed, smooth convergence gives a uniform lower bound $i>0$ for the ambient injectivity radius. Each hypersurface is connected and totally geodesic, so any intrinsic geodesic segment of length $i/2$ minimizes in the ambient manifold. Conversely, if two points on the hypersurface are at ambient distance less than $i$, the unique minimizing segment between them is fixed by the reflection. Their intrinsic and ambient distances therefore agree. Points spaced $i/2$ apart along an intrinsic minimizing geodesic form an ambient $i/2$-separated set, whose cardinality is uniformly bounded by smooth compact convergence.

Passing to a subsequence, we obtain
\[
 \mu_j=\frac{w_{1,j}^{-1}}{w_{1,j}^{-1}+w_{2,j}^{-1}}
       \longrightarrow\mu\in(0,1).
\]
Interchanging the axes replaces $\mu$ by $1-\mu$. The construction following \cite[Claim~2.1]{H} allows $\mu_j\to\mu$, so the rescaled model is one of its limits. This argument leaves open whether $\mu$ determines $\rho$ (Remark~\ref{paramremark}).

\subsection{The product of two round spheres}

\begin{proposition}\label{product}
The flows \eqref{introproduct} are Type~I $\kappa$-solutions. They are shrinking solitons precisely when $a=b$.
\end{proposition}
\begin{proof}
For $A=a-2t$ and $B=b-2t$, $\Ric=g_1\oplus g_2$ and the nonzero curvature operator eigenvalues are $A^{-1},B^{-1}$. This gives the flow equation and the Type~I bound. If $r^2|\Rm|\le1$ then $r\le\min(\sqrt A,\sqrt B)$. Each factor ball of radius $r/2$ has area at least $cr^2$ by the round area formula, and their product lies in the radius $r$ ball. If $a=b$, the flow is homothetic. For $a\ne b$ the ratio $\max\{A/B,B/A\}$ of the nonzero curvature eigenvalues varies with time. Since this ratio is invariant under scaling and pullback, the flow cannot be a soliton.
\end{proof}

\subsection{The classification}
\begin{proof}[Proof of Theorem~\ref{classification}]
By Lemma~\ref{pifinite}, it suffices to consider the universal cover. Suppose first that the solution is compact. For a compact asymptotic shrinker, Section~\ref{sec:shrinker} gives (i). With one axial variable, Section~\ref{sec:oneaxis} gives the first solution in (ii). If the asymptotic shrinker is $\cyl$, Corollary~\ref{compactness} gives $q_1>0$. The model of \cite[Theorem~8.40]{BL} with that $Q$ lies on $S^4$ and has the same backward cylinder. By Theorem~\ref{main} the given solution agrees with this model up to a time translation and a fixed diffeomorphism.

If the cover is noncompact and reducible, Appendix~\ref{sec:cover} gives (iii). Otherwise, in the noncompact case Lemma~\ref{rays} rules out full rank. With two axes the zero matrix would force a splitting. Thus the matrix has rank zero for one axis and rank one for two axes, and Section~\ref{sec:null} gives a steady potential in either case.

As shown in Appendix~\ref{sec:rays}, for one axis the level sets of the potential exclude nontrivial spherical quotients and \cite[Corollary~1.6]{BN} gives the Bryant soliton. For two axes the curvature operator is positive and the backward cylinder excludes Bryant. Deng's theorem \cite[Theorem~1.4]{De} then gives (iv).
\end{proof}

The standard $\SO(2)\times\SO(3)$-action on Buttsworth's oval \cite{But} has no common fixed point. On a nonround slice of Perelman's oval the connected isometry group fixes each tip. Indeed, the tangent space to the orbit of a tip is $\SO(4)$-invariant. A positive-dimensional orbit would be open and closed, forcing transitivity and hence constant sectional curvature by isotropy. Thus Buttsworth's oval belongs to the full-rank family in (ii). Its common isometry group has dimension at least four, so $q_1=q_2$ by Proposition~\ref{axgap}.

\appendix

\section{Noncompact solutions and the Tits cone of a time slice}\label{sec:A}

\subsection{The universal cover}\label{sec:cover}
Let $M$ be noncompact. By Lemma~\ref{pifinite} we may pass to its universal cover. Suppose that at some time the tangent bundle admits a parallel orthogonal decomposition $E\oplus F$. By \cite[Theorem~A.7]{KL}, at each earlier time the image of the curvature operator is contained in $\Lambda^2E^*\oplus\Lambda^2F^*$, where the covectors in each summand vanish on the other distribution. The curvature tensor thus vanishes if the first or last pair is mixed. The first Bianchi identity then gives $\Rm(E,E,F,F)=0$. Consequently $\Ric(E,F)=0$ independently of the metric used for the contraction.

For fixed $v\in E$ and $w\in F$ we have $\partial_t g(v,w)=-2\Ric(v,w)=0$. Thus $E$ and $F$ remain orthogonal at all earlier times.

Let $P$ be the projection onto $E$ along $F$, held fixed in time. At each earlier time, both $\Ric^\sharp$ and every curvature endomorphism commute with $P$. In fact, by the variation formula for the connection, we have
\[
 \ip{(\partial_t\Gamma)_i e_j}{e_k}
 =-\nabla_i\Ric_{jk}+\nabla_k\Ric_{ij}-\nabla_j\Ric_{ik}
\]
in an orthonormal frame at the given time. By the contracted second Bianchi identity, the last two terms are the divergence of the curvature two-form, with $j,k$ as endomorphism indices. Differentiating $[S,P]=0$ gives $[\nabla S,P]=-[S,\nabla P]$ for these two tensors. Thus, pointwise in any fixed frame,
\[
 \partial_t(\nabla_i P)=[(\partial_t\Gamma)_i,P],\qquad
           |\partial_t(\nabla P)|\le C|\Rm|\,|\nabla P|.
\]
Backward uniqueness for this linear system gives $\nabla P=0$ at earlier times. By the de Rham decomposition theorem, we obtain the same product decomposition at all earlier times. As in the proof of Theorem~\ref{rank}, applying the uniqueness theorem in \cite{CZ} to the short-time product flow, we see that the splitting also persists forward in time.

If a line splits off, the three-dimensional factor is $(\kappa/2)$-noncollapsed. A curvature bound on a factor ball holds on the corresponding product ball, whose volume is at most $2r$ times that of the factor ball of radius $r$. A compact factor is diffeomorphic to $S^3$ by the Poincar\'e theorem. The four products in Theorem~\ref{classification}(iii) follow from \cite[Theorem~1.3]{Br} and \cite[Theorem~1.5]{BDS}.

A reducible cover without a line would be a product of two surfaces. Their oriented conformal structures are preserved, so the flow is K\"ahler. By Theorem~1.1 in \cite{Li}, this noncompact simply connected product has a flat factor, a contradiction.

In the irreducible case, we apply Theorem~2.3 in \cite{Ni} on a compact time interval on which the curvature is bounded, after translating the initial time to zero. Then $\widetilde M$ is diffeomorphic to $\IR^4$, so Lemma~\ref{rp} applies in $S^4$ to compact tubular neighborhoods in the cover. At a positive time in the translated interval, Ni's theorem gives a strictly convex exhaustion. Summing this function over the finite group of deck transformations, we obtain a strictly convex exhaustion whose unique minimum point is fixed by every element of the group. The group is therefore trivial.

A compact shrinker limit would embed as an open and closed subset of $\widetilde M$. The nontrivial two-axis quotient in Section~\ref{sec:shrinker} is also impossible, since a compact tubular neighborhood of its central $\mathbb{RP}^2$ with normal bundle $\mathbf1\oplus\gamma$ would embed in $\IR^4\subset S^4$, contrary to Lemma~\ref{rp}. This leaves $\IR\times(S^3/\Gamma)$ and $\cyl$. The fixed-worldline argument of Section~\ref{sec:shrinker} applies to the orientable cover in both cases.

\subsection{Directions of rays}\label{sec:rays}
Let $k=1,2$, and let $Y$ be the spherical factor or its quotient. When the quadratic mode is dominant, it follows from Section~\ref{sect:gauge} that
\begin{equation}\label{rayexp}
 G_s=I+g_Y+\frac1L\left(\frac{4-k}{4}\Proj_{ab}\dd x^a\dd x^b
             -\frac{|\Proj x|^2-2\tr\Proj}{4}g_Y\right)+o_{C^2}(L^{-1}),
\end{equation}
where $\Proj$ is a nonzero orthogonal projection on $\IR^k$. We only use \eqref{rayexp} on fixed cylinders.

\begin{lemma}\label{rays}
Suppose that $M$ is noncompact. For any sequence $s_j\to\infty$, let $\gamma_j$ be a unit-speed ray in $(M,s_j^{-1}g(-s_j))$ starting from the point $o_j$ with coordinates $(0,\omega_0)$. If the rays converge on compact intervals to $(rv,\omega_0)$, then $\Proj v=0$.
\end{lemma}
\begin{proof}
Work in the rescaled metrics. A ray in $\IR^k\times Y$ is constant in the compact factor, so $|v|=1$. Put $L_j=\log s_j$, $R_j=L_j^2$ and $b_j=\gamma_j(R_j)$. Let $x_j\to v$ be the axial coordinate of $\gamma_j(1)$ and set $Y_j=\{x_j\}\times Y$. Take a unit-speed minimizing geodesic $\alpha_j$ of length $\ell_j$ from $Y_j$ to $b_j$. Since $\gamma_j(1)\in Y_j$ and $Y_j$ stays within bounded distance of $o_j$, the triangle inequality gives
\[
 R_j-C\le\ell_j\le R_j-1,\qquad
 d(o_j,\alpha_j(a))\ge R_j-\ell_j+a\ge 1+a
\]
for $0\le a\le\ell_j$.

By the first variation formula, $\dot\alpha_j(0)$ is normal to $Y_j$. Passing to a subsequence, we may assume that $\alpha_j(a)$ converges on compact intervals to $(v+aw,\omega_*)$, where $|w|=1$. Indeed, applying \eqref{rayexp} up to the first exit time of a minimizing geodesic, we see that any ball of fixed radius centered at $o_j$ lies in a sufficiently large fixed cylinder for large $j$. Hence for any fixed $a\ge0$, we have
\[
 (1+a)^2\le |v+aw|^2+d_{g_Y}(\omega_0,\omega_*)^2.
\]
Letting $a\to\infty$, we get $\ip{v}{w}\ge1$. Thus $w=v$, although $\omega_*$ may differ from $\omega_0$.

Parallel translate a unit tangent vector $E_j$ to $Y_j$ along $\alpha_j$. With $V(r)=(1-r/\ell_j)E_j(r)$ and $\II_j(E,E)=(\nabla_E E)^\perp$, second variation with the initial point free on $Y_j$ gives
\begin{align*}
 0&\le\int_0^{\ell_j}\bigl(|\nabla_r V|^2-\Rm(V,\dot\alpha_j,\dot\alpha_j,V)\bigr)\dd r
 -\ip{\dot\alpha_j(0)}{\II_j(E_j,E_j)}\\
 &\le \ell_j^{-1}-\ip{\dot\alpha_j(0)}{\II_j(E_j,E_j)}.
\end{align*}
By \eqref{rayexp}, the mixed metric components are $o(L_j^{-1})$ in $C^1$. Multiplying the axial derivatives of the spherical block by $-1/2$, we get
\[
 \II_j(E_j,E_j)=\frac{1}{4L_j}(\Proj x_j,0)+o(L_j^{-1}).
\]
Substituting this into the second variation inequality, multiplying by $4L_j$ and letting $j\to\infty$, we obtain $|\Proj v|^2\le0$ since $\ell_j\ge L_j^2-C$.
\end{proof}

For any sequence of rays starting from $o_j$, smooth convergence and compactness give a subsequence converging to a ray. By Lemma~\ref{rays}, $\ker\Proj$ contains a unit vector. Hence the quadratic case cannot occur for $k=1$, and only rank one is possible for $k=2$.

Suppose the noncompact cover is irreducible. For $k=1$ the exact quadratic matrix vanishes by the ray argument. For $k=2$ that matrix must have rank one, since the zero case splits by Section~\ref{sec:null}. In either case the heat construction gives a steady potential $F$ satisfying $\nabla^2F=\Ric$ and $|\nabla F|^2+R=c^{-2}$ with $c\ne0$.

The Ricci tensor is positive definite. Indeed, nonnegative curvature operator identifies its kernel with the common nullity of the curvature endomorphisms, which is parallel by \cite[Theorem~A.7]{KL}. A nonzero kernel would contradict irreducibility or nonflatness.

Suppose first that $k=1$. We show that $Y=S^3/\Gamma$ is a sphere. In the rescaled charts put
\[
 f_s=s^{-1/2}\big(F(\cdot,-s)-F(p,-s)\big)\circ\Phi_s^{-1}.
\]
Then $\nabla^2_{G_s}f_s=s^{-1/2}\Ric_{G_s}$ and $|\dd f_s|_{G_s}^2=c^{-2}-s^{-1}R_{G_s}$. On fixed cylinders a subsequence converges in $C^1$ to an affine function of slope $\pm|c|^{-1}$, since the limiting gradient is parallel and the round space form has no nonzero parallel field. The axial coordinate of $p$ stays in the unit interval. Thus on $[-3,3]\times Y$ the zero set is a graph over $Y$ in the interior for large $s$, by the opposite signs at the ends and strict axial monotonicity.

This embedded hypersurface bounds a compact domain since the cover is diffeomorphic to $\IR^4$ by Appendix~\ref{sec:cover}. On its boundary $F$ is constant and regular. Strict subharmonicity puts all interior values below this constant. Hence the outward normal is $\nabla F/|\nabla F|$, and the second fundamental form is the tangential restriction of $\Ric/|\nabla F|>0$. The convex boundary argument of Section~\ref{sec:oneaxis} gives $\pi_1(Y)=0$.

The pinching argument of Section~\ref{sec:oneaxis} now applies to the standard cylinder. On the resulting early half-line the flow satisfies \cite[Definition~1.1]{BN}, including bounded curvature by the trace Harnack inequality. Corollary~1.6 of \cite{BN} gives the Bryant soliton, since a cylinder or its quotient has reducible universal cover. The isometry of the soliton metrics identifies their potential gradients, as the difference is parallel and $\Ric>0$. It therefore identifies the canonical flows, and forward uniqueness extends the identification.

Suppose now that $k=2$. We need only the positive curvature operator case of Deng's theorem. To check positivity, orient the simply connected cover. Choose the axes in \eqref{rayexp} so that $\Proj$ projects onto the second axis. At the center orthonormalize the two axial vectors followed by a spherical frame. Write $e_{ij}=e_i\wedge e_j$. In this frame the curvature endomorphism satisfies
\[
 \Rm_G e_{34}=\tfrac12 e_{34}+o(1),\qquad
 L\,\Rm_G e_{2a}=\tfrac14 e_{2a}+o(1)\quad (a=3,4).
\]
Indeed the leading warped product has squared radius $2+(2-x_2^2)/(2L)$, and the error in its curvature is $o(L^{-1})$. The projections of these three images span each of $\Lambda^2_+$ and $\Lambda^2_-$ for all sufficiently large $L$.

By \cite[Theorem~A.7]{KL}, the curvature image is parallel and is a Lie algebra. It equals the holonomy algebra by Ambrose--Singer, since parallel translates of curvature endomorphisms span that algebra.

A subalgebra of $\mathfrak{so}(3)\oplus\mathfrak{so}(3)$ surjecting onto each factor is either the whole algebra or the graph of an isomorphism. This follows by projecting the two kernels, which give ideals in the opposite factors. Every such graph is conjugate to the stabilizer algebra of a unit vector. Indeed this stabilizer projects isomorphically to both factors, all automorphisms of $\mathfrak{so}(3)$ are inner, and the adjoint action of $\SO(4)$ surjects onto $\SO(3)\times\SO(3)$. Simple connectivity would then give a parallel line, contrary to irreducibility. Thus the curvature operator is positive at the center and hence everywhere by parallelism and steadiness.

The steady metric is complete. Its canonical flow is noncollapsed at all scales by \eqref{volinput} and invariance under the soliton diffeomorphisms and rescaling. The four-dimensional Bryant soliton has a Ricci eigenvalue of multiplicity at least three at every point. The same would be true of any smooth limit of rescalings, whereas the two distinct Ricci eigenvalues of $\cyl$ both have multiplicity two. This excludes the Bryant soliton.

Rescaling the metric by $c^{-2}$ gives $R+|\nabla F|^2=1$. Since the curvature operator is positive, Deng's theorem \cite[Theorem~1.4]{De} identifies the metric, up to scaling, with a member of Lai's family. The isometry identifies the normalized potential gradients because their difference is parallel and $\Ric>0$. It therefore intertwines the canonical flows by a fixed map.

\subsection{The Tits cone of a time slice}\label{sec:tits}
We consider the pointed limit obtained by rescaling the distance on a fixed time slice by factors tending to zero.

\begin{proof}[Proof of Theorem~\ref{maincone}]
On each fixed time interval $[t_1,t_2]$, we have $0\le d_{t_1}(x,y)-d_{t_2}(x,y)\le C(t_1,t_2)$. Indeed, using end segments of length one in the proof of Corollary~\ref{compactness} bounds the Ricci integral by $6+2\sup|\Ric|$ along minimizing segments of length at least two. For shorter segments use the curvature bound directly, then integrate the length variation in time.

On a fixed slice, volume doubling gives pointed subsequential limits of $(M,\rho_i^{-1}d,p)$ for $\rho_i\to\infty$. Each point of the limit other than the vertex is represented by a fixed ray. Indeed, minimizing segments to its representatives have lengths $r_i=O(\rho_i)$ tending to infinity. Passing to a subsequence, we may assume that the initial directions satisfy $u_i\to u$, where $u$ is the initial direction of a ray. By Toponogov's comparison theorem, the distance between the two endpoints at radius $r_i$ is at most $r_i|u_i-u|=o(\rho_i)$. For rays $\gamma,\sigma$ and $a,b>0$, $r^{-1}d(\gamma(ar),\sigma(br))$ is nonincreasing in $r$ by the triangle comparison theorem. Thus limiting distances are unique. A diagonal argument on a countable dense set of initial directions of rays and rational radii gives the same cone for every sequence. Changing the base point or the fixed time slice has no effect, by the bounded distance error above.

By Section~\ref{sec:shrinker}, the standard cylindrical tangent flow gives smooth asymptotics at all sufficiently large backward scales. Suppose first that $Q\ne0$. If there were three points on the unit sphere of the cone at pairwise distances at least $\delta>0$, then for each $j$ we could choose three rays from $o_j$ in $(M,s_j^{-1}g(-s_j))$ whose points at radius one have pairwise distances at least $\delta$, by the monotonicity just proved. Here the spatial limit defining the cone is taken with $j$ fixed. Letting $j\to\infty$ and applying Lemma~\ref{rays}, we would get three distinct unit vectors in $\ker\Proj$. This is impossible since $\Proj\ne0$ on $\IR^2$.

By homogeneity, a single direction gives a ray. Two directions give two closed rays meeting only at the vertex, hence a line since the cone is a length space. For the corresponding rays on the original slice, $r^{-1}d(\gamma(r),\sigma(r))\to2$. By monotonicity and the triangle inequality this ratio equals two for all $r>0$. Thus the rays form a line, and the slice splits by the Cheeger--Gromoll theorem \cite{CG}.

For $Q=0$ the line factor from Section~\ref{sec:null} persists under spatial rescaling and hence in the cone.
\end{proof}

\begin{remark}
The assumption on the tangent flow in Theorem~\ref{maincone} is necessary. Consider
\[
 \big(\IR^2\times S^2,\ \dd x^2+(a-2t)\sph\big)/\langle\iota\rangle,
 \qquad \iota(x,\omega)=(-x,-\omega),\quad a>0,\quad t\le0.
\]
The free quotient is complete with $\Rm\ge0$ and $R=2/(a-2t)$. If $r^2|\Rm|\le1$, then $r\le\sqrt{a-2t}$. As in Proposition~\ref{product}, using balls of radius $r/2$ in the two factors, we obtain a volume lower bound of $cr^4$ for the ball of radius $r$ in the cover. Since the projection has multiplicity at most two, the quotient is noncollapsed. For fixed $t$, the projection onto $\IR^2/\{\pm I\}$ changes distances by at most $\pi\sqrt{a-2t}$. Thus the Tits cone is a flat cone of angle $\pi$. Since its space of directions is a circle of diameter $\pi/2$, no line passes through the vertex. The tangent flow at $-\infty$ is a cylinder quotient.
\end{remark}

\subsection*{A diameter estimate in the case of full rank}
For a solution asymptotic to $\cyl$ with $Q$ of full rank, we have
\[
 \frac{\diam_{g(-s)}M}{\sqrt{s}}=o\!\left(\frac{L}{\sqrt{\log L}}\right).
\]
Fix $K\ge1$ and set $r=K\sqrt{\log L}$. By \eqref{exp} on the cylinder of radius $2r$ and \eqref{tubecurv}, the rescaled diameter of $A_r$ is at most $C(1+r)$ and the normal curvature of $\partial A_r$ in spherical unit directions is at least $r/(8L)$. Lemma~\ref{tube} gives $\diam_{g(-s)}M/\sqrt s\le C(1+r)+16L/r$. Multiply by $\sqrt{\log L}/L$ and let $L\to\infty$, then $K\to\infty$.

\section{Cylindrical coefficients and null directions}\label{app:comparison}

We derive \eqref{introagree} and the estimates for the axial covectors in Section~\ref{sec:null} from the same coefficient equation. In the first application we subtract the expansions of two flows. In the second we project a single expansion onto the terms that preserve a flat factor and estimate the discarded terms. In both cases the exact quadratic matrix cancels. The third-order error in the quadratic coefficient then suffices to start an induction on the order of decay.

\subsection{The polynomial approximation}
Write $h=4-k$, $Y_0=S^h/\Gamma$, $\Ric_{g_S}=g_S/2$ and
$\mathcal C_r=B^k_r\times Y_0$. Use $s=t_0-t$, $L=\log s$ and
$\tau=-L$. Section~\ref{sec:shrinker} verifies the neck and
pseudolocality hypotheses. Fix $D>0$, $m\ge10$ and an integer
$N>\max\{12,D^2\}$. Fix $0<\eta\le1/10$ and choose $\delta$ small enough for both \cite[Propositions~6.49 and~8.1]{BL}, with orders $N$ and $J=N-2$, respectively. Choose a common reference time and then a common sufficiently large terminal scale $r_0$. On a backward half-line these propositions give harmonic map heat flow coordinates and a locally Lipschitz tensor $B=U^+$. It is a sum of modes with eigenvalue at least $-N$ that are invariant under rotations of the spherical cover. With the Gaussian norm on coefficients we have
\begin{equation}\label{eq:blspace}
 \|B\|=O(L^{-1}),\qquad
 \|G-\bs-B\|_{C^m(\mathcal C_{D\sqrt{\log L}})}=O(L^{-N-1}).
\end{equation}
By \cite[Proposition~6.49(c),(d)]{BL}, the squared radius is at least $-N\log\|B\|\ge N\log L-O(1)$, which exceeds $D^2\log L$ for large $L$. For a round cylinder we use fixed product coordinates and retain the exponentially small constant correction to the spherical metric due to the choice of extinction time.
The marked point has $|x|\le\eta$. In the rescaled metric
the inverse image of $\mathcal C_r$ contains the ball about this
point of radius $(1-o(1))(r-\eta)$ for $\eta<r\le D\sqrt{\log L}$,
by stopping a minimizing path at its first exit.

The cutoff in \cite[Claim~6.56]{BL} equals one on the ball of radius $2R$. Indeed, in the notation of that proof, (6.51) and the definition following (5.4) give $\eta' e^{-((1-\epsilon')R')^2/8}\le C\|U^{++}\|^{J'-1}\le C e^{-(J'-1)R^2/J}$. Since $J'-1\ge4J$, this gives $(1-\epsilon')R'\ge2R$ for large $R$.

Let $\mathcal Q_N^+$ be the nonlinear Taylor polynomial through
degree $N$ followed by projection to these modes. By \cite[Proposition~6.49(e)]{BL}, we have
almost everywhere
\begin{equation}\label{eq:blode}
 \partial_\tau B=\cA B+\mathcal Q_N^+(B)+O(L^{-N-1}).
\end{equation}
Write
\[
 B=D_0+p_Cg_S+B_\perp,\qquad
 p_C=\frac{x^{\mathsf T}Cx-2\tr C}{2\sqrt2},
\]
where $D_0,C$ are symmetric matrices and $B_\perp$ contains
the modes of nonzero eigenvalue. By \cite[Proposition~8.1]{BL}, we have $C=A+O(L^{-3})$ with
$A(L)=\mathcal U(-L)\le0$ satisfying
\[
 A'=\sqrt2 A^2-\tr(A^2)A-kA^3 .
\]
For $A\ne0$, let $\|A(L_c)\|_{\rm op}=\eps_0$ as in \cite[Lemma~8.13]{BL}. This level is unique since the positive eigenvalues of $-A$ satisfy $u_i'\le-\sqrt2 u_i^2$. By \cite[Definition~8.15 and Proposition~8.16]{BL}, $Q$ is the intrinsic ordered spectrum of $Q_k=-e^{L_c/2}A(L_c)/\eps_0$, with $Q_k=0$ for $A=0$. For nonzero $Q$ its largest entry $e^{L_c/2}$ determines $L_c$. Uniqueness for the matrix equation therefore determines $A$ up to fixed orthogonal conjugacy. The kernel of $A(L)$ equals that of $Q_k$ for every $L$. With $\Proj$ the range projection, the reciprocal equation in Section~\ref{sect:gauge} gives
\begin{equation}\label{eq:blleading}
 C=-\frac{\Proj}{\sqrt2 L}+O((1+\log L)L^{-2}).
\end{equation}

The forcing in \eqref{eq:blode} is $O(L^{-2})$. Integrate the
negative modes from $\tau=-\infty$ and the positive ones backwards
from a fixed terminal time. The spectral gap $1/2$ gives
$B_\perp=O(L^{-2})$. To compute the quadratic terms on the neutral
space, set $H=I+D_0$, $w=p_C$. On $H+(1+w)g_S$ the tension field
is $\tfrac h2\nabla_H\log(1+w)$. The warped product formula gives
the horizontal and spherical blocks of $-2\Ric+G-\cL_{Y+W}G$ as
\[
 \frac{h\,\dd w\otimes\dd w}{2(1+w)^2},\qquad
 \left(\Delta_H w-Yw+w-\frac{|\nabla_H w|^2}{1+w}\right)g_S.
\]
Since $\nabla_I w=Cx/\sqrt2$ and the Gaussian covariance is $2I$,
the mean of $\dd w\otimes\dd w$ is $C^2$ and the centered part
of $-|\nabla_I w|^2$ is $p_{-\sqrt2 C^2}$. The Hessian of $w$
is constant. With dots denoting $\partial_\tau$,
\begin{equation}\label{eq:blsecond}
 \dot C=-\sqrt2 C^2+O(L^{-3}),\qquad
 \dot D_0=\tfrac h2 C^2+O(L^{-3}),\qquad
 D_0=-\tfrac h{2\sqrt2}C+O(L^{-2}).
\end{equation}
The last relation follows by integrating the cancelling combination
from $-\infty$. At quadratic order the only negative component is
the axial tensor $E=\tfrac h4((Cx)\otimes(Cx)-2C^2)$.
Since $\cA E=-E$ and $\dot E=O(L^{-3})$, the negative component
of $B$ is $E+O(L^{-3})$ by the same integration.

\subsection{Comparison and null directions}\label{app:blmatch}
The three cases of interest are the comparison of two solutions with equal $Q$, the comparison of a solution with its average under axial rotations when $q_1=q_2$, and the removal of all terms involving a null direction. The latter two are instances of the same projection argument.

For two flows with equal $Q$, align the matrices $A$ by a fixed axial rotation. Denote the second approximation by $\widetilde B$ and set $P=I$ on symmetric matrices.

For a single flow let $\Pi$ be an orthogonal projection commuting with $\cA$ and acting by the same orthogonal projection $\pi$ on both neutral matrices, with the Frobenius inner product. Assume
\[
 \pi A=A,\qquad
 \mathcal Q_N^+(\operatorname{im}\Pi)\subset\operatorname{im}\Pi .
\]
Put $\widetilde B=\Pi B$ and $P=I-\pi$. In this case we apply $I-\Pi$ to the equation for $B$ and use $(I-\Pi)\mathcal Q_N^+(\widetilde B)=0$. The projected tensor $\widetilde B$ need not itself solve the coefficient equation.

In both cases write
\[
 V_C=C-\widetilde C,\qquad
 V_D=D_0-\widetilde D_0+hV_C/(2\sqrt2),\qquad
 V_\perp=B_\perp-\widetilde B_\perp .
\]
Set $X=|V_C|+|V_D|$, $Z=\|V_\perp\|$ and $M=(C+\widetilde C)/2$. Constants below may depend on $N$ and the chosen charts. Subtracting in the two-flow case and projecting in the one-flow case gives
\begin{align*}
 |\partial_\tau V_C+\sqrt2 P(MV_C+V_C M)|
      +|\partial_\tau V_D|
 &\le C_*(L^{-2}X+L^{-1}Z+L^{-N-1}),\\
 \|\partial_\tau V_\perp-\cA V_\perp\|
 &\le C_*(L^{-1}(X+Z)+L^{-N-1}).
\end{align*}
Indeed, expanding both products gives $C^2-\widetilde C^2=M V_C+V_C M$ without any commutativity assumption. The pure neutral quadratic terms cancel in the $V_D$ equation. Other quadratic differences contain either a nonzero mode of size $O(L^{-2})$ or a factor $V_\perp$. All higher terms have Lipschitz constant $O(L^{-2})$ on the segment between the two tensors.

Initially $X+Z=O(L^{-2})$ and $V_C=O(L^{-3})$. Suppose $X+Z=O(L^{-p})$ for an integer $2\le p<N$. Integration on the negative modes from $-\infty$, and backwards on the positive modes from a fixed time $-L_b$, gives $Z=O(L^{-p-1})$. In the latter integral, the portion $L_b\le l\le L/2$ has exponential factor at most $e^{-L/4}$, and on $L/2\le l\le L$ one uses $l^{-p-1}\le 2^{p+1}L^{-p-1}$. Thus the first right hand side above is $O(L^{-p-2})$. Since $V_D$ tends to zero, $V_D=O(L^{-p-1})$ by integration.

For the remaining matrix difference, the map $H\mapsto P(MH+HM)$ is defined on the whole space of symmetric matrices. Its norm, multiplied by $\sqrt2$, is at most
\[
 \sqrt2(\|C\|_{\rm op}+\|\widetilde C\|_{\rm op})
 \le 2/L+C_*(1+\log L)L^{-2}
\]
by $C,\widetilde C=A+O(L^{-3})$ and the expansion of $A$. Apply Gronwall's inequality to the Frobenius norm on the finite interval $[-l,-L]$. The remainder in the last bound is integrable, so
\[
 |V_C(-L)|\le C_*(l/L)^2|V_C(-l)|
       +C_*\int_L^l(r/L)^2r^{-p-2}\,\dd r .
\]
The endpoint term tends to zero as $l\to\infty$ because $V_C(-l)=O(l^{-3})$. The integral is at most $L^{-p-1}/(p-1)$. This completes the induction without a simultaneous diagonalization of the two approximate matrices.

An $O(L^{-2})$ bound for $V_C$ would not suffice. A nonzero diagonal entry $a(L)$ in a fixed eigenbasis of $A$ satisfies $a'(L)=1/(\sqrt2 L^2)+o(L^{-2})$ by Section~\ref{sect:gauge}, so a fixed translation changes it by $a(L+c)-a(L)=c/(\sqrt2 L^2)+o(L^{-2})$.

On $|x|\le D\sqrt{\log L}$ the basis tensors grow at most polynomially in $\sqrt{\log L}$ in $C^m$. Thus \eqref{eq:blspace} and $X+Z=O(L^{-N})$ give an $O_{C^m}(L^{-J})$ error for $N>\max\{D^2,J+2,12\}$.

When $A$ is scalar, take the average over axial rotations. The fixed subspace is preserved by the nonlinear polynomial by equivariance, and its neutral projection fixes $A$.

For $k=2$ in rank one, align $\operatorname{im}A$ with the $x_2$-axis. Retain only the $22$ and spherical blocks of Hermite degree zero in $x_1$, equivalently their Gaussian averages in $x_1$. This projection commutes with $\cA$ and keeps only the $22$ entry of both neutral matrices. Its image consists of perturbations of the form
\[
             a(x_2)\,\dd x_2^2+w(x_2)g_S .
\]
Adding such a tensor to $\bs$ leaves a flat line factor. The Ricci tensor and the tension field split over the product, and axial dilation cancels the normalization on the line. The normalized equation, its Taylor expansion and Hermite truncation therefore preserve this form. For large $L$, $\bs+\Pi B$ is a positive product metric on the stated cylinder with $\dd x_1$ a parallel unit covector.

For $A=0$ take $\Pi=0$ in either dimension. The estimate $\|B\|=O(L^{-N})$ then gives approximation by the exact cylinder to any prescribed algebraic order.

\textbf{Acknowledgements} The authors gratefully acknowledge the guidance and support of their advisor, Professor Meng Zhu. This work was supported by the National Key Research and Development Program of China [grant numbers 2022YFA1005502, 2024YFA1013203]; the National Natural Science Foundation of China [grant numbers 12225105, 12601097]; the Natural Science Foundation of Shanghai [grant number 25ZR1401110]; the Science and Technology Commission of Shanghai Municipality [grant number 22DZ2229014]; the China Postdoctoral Science Foundation [grant numbers 2025M773091, T2026T190818]; and the Yancheng Fundamental Research Program [grant number YCBK2026125].

\end{document}